\documentclass[11pt]{article}
\usepackage[T1]{fontenc}
\usepackage[utf8]{inputenc}
\usepackage{lmodern}
\usepackage{amsmath, amssymb, amsthm}
\usepackage{aliascnt}
\usepackage{geometry}
\usepackage{enumitem}
\usepackage[hidelinks]{hyperref}
\usepackage{cite}
\usepackage[capitalise, noabbrev]{cleveref}

\newcommand{\Hn}{\mathbb{H}^n}
\newcommand{\R}{\mathbb{R}}
\newcommand{\N}{\mathbb{N}}
\newcommand{\eps}{\varepsilon}
\newcommand{\res}{\mathop{\llcorner}}

\newcommand{\Mass}{\mathbf{M}}
\newcommand{\Leb}{\mathcal{L}}
\newcommand{\G}{\mathcal{G}}
\newcommand{\m}{\mathfrak{m}}
\newcommand{\Prob}{\mathcal{P}}
\newcommand{\curr}[1]{[\![#1]\!]}

\DeclareMathOperator{\Geo}{Geo}
\DeclareMathOperator{\Lip}{Lip}
\DeclareMathOperator{\diam}{diam}
\DeclareMathOperator{\spt}{spt}
\DeclareMathOperator{\diver}{div}
\DeclareMathOperator{\MCP}{\mathsf{MCP}}

\newtheorem{theorem}{Theorem}[section]
\newaliascnt{proposition}{theorem}
\newtheorem{proposition}[proposition]{Proposition}
\aliascntresetthe{proposition}
\newaliascnt{lemma}{theorem}
\newtheorem{lemma}[lemma]{Lemma}
\aliascntresetthe{lemma}
\newaliascnt{corollary}{theorem}
\newtheorem{corollary}[corollary]{Corollary}
\aliascntresetthe{corollary}
\theoremstyle{definition}
\newaliascnt{definition}{theorem}

\aliascntresetthe{definition}
\newaliascnt{example}{theorem}
\newtheorem{example}[example]{Example}
\aliascntresetthe{example}
\newaliascnt{remark}{theorem}
\newtheorem{remark}[remark]{Remark}
\aliascntresetthe{remark}
\numberwithin{equation}{section}

\makeatletter
\renewcommand*{\l@section}{\@dottedtocline{1}{0em}{1.5em}}
\renewcommand*{\@maketitle}{%
    \begin{center}%
        \let\footnote\thanks
        {\LARGE\@title\par}%
        \vskip 1em
        {\large\begin{tabular}[t]{c}\@author\end{tabular}\par}%
    \end{center}%
    \par}
\makeatother

\crefformat{equation}{#2(#1)#3}
\crefmultiformat{equation}{#2(#1)#3}{ and #2(#1)#3}{, #2(#1)#3}{ and #2(#1)#3}
\Crefformat{equation}{Equation~#2(#1)#3}
\crefformat{enumi}{#2#1#3}
\crefmultiformat{enumi}{#2#1#3}{ and #2#1#3}{, #2#1#3}{ and #2#1#3}

\title{Uniqueness for the Beckmann problem with metric currents}
\author{Michele Circelli\\{\small\texttt{michele.circelli@outlook.com}}}
\date{}
\hypersetup{
    pdftitle={Uniqueness for the Beckmann problem with metric currents},
    pdfauthor={Michele Circelli}
}

\begin{document}
\maketitle

\begin{abstract}
\noindent
Let $\mu$ and $\nu$ be probability measures with compact support in a proper geodesic metric space. We consider the Beckmann problem of minimising the mass among the metric $1$-currents, in the sense of Ambrosio and Kirchheim, whose boundary is $\nu-\mu$. Given a Kantorovich potential, let $A_+$ be the set of the points from which two different transport rays start, and $A_-$ the set of the points at which two different transport rays end. We prove that if $\mu(A_+)=0$ or $\nu(A_-)=0$ for at least one Kantorovich potential, then the Beckmann problem has a unique solution, and the transport density and the transport current do not depend on the optimal plan nor on the choice of the geodesics. No reference measure, curvature condition or non-branching assumption is needed. We show by examples that the hypothesis cannot be dropped, even for absolutely continuous measures, that it depends on the potential, and that it is not necessary. It holds in essentially non-branching spaces with the measure contraction property when one of the measures is absolutely continuous, and in $\R^n$ and in the Heisenberg group also for some singular measures. As applications, we discuss the secondary variational problem, the summability of the transport density in spaces with the measure contraction property, and the Beckmann problem for horizontal measures in the Heisenberg group.
\end{abstract}

\begin{quotation}
\footnotesize\noindent
\emph{Keywords:} Beckmann problem, optimal transport, metric currents, transport density, measure contraction property, Heisenberg group.

\smallskip\noindent
\emph{2020 Mathematics Subject Classification:} 49Q22 (Primary); 49Q15, 53C17, 53C23 (Secondary).
\end{quotation}

\setcounter{tocdepth}{2}
\tableofcontents

\section{Introduction}\label{sec:intro}
Let $(X,d)$ be a metric space which is \emph{proper}, that is, its closed balls are compact, and \emph{geodesic}, that is, any two points are joined by a curve whose length is their distance. Let $\mu$ and $\nu$ be Borel probability measures on $X$ with compact support, let $\Pi(\mu,\nu)$ be the set of the transport plans between them, and let
\begin{equation}\label{eq:MK}
    W_1:=\min_{\gamma\in\Pi(\mu,\nu)}\int d(x,y)\,d\gamma(x,y).
\end{equation}
We denote by $\Pi_1(\mu,\nu)$ the set of the solutions of \cref{eq:MK}, which we call \emph{optimal plans}. The \emph{Beckmann problem} associated with $\mu$ and $\nu$ is
\begin{equation}\label{eq:BP}
    \min\bigl\{\Mass(T): T \text{ is a metric $1$-current on } X,\ \partial T=\nu-\mu\bigr\},
\end{equation}
where currents and their mass $\Mass$ are those of Ambrosio and Kirchheim \cite{AmbrosioKirchheim2000}, see \cref{sec:currents}. In $\R^n$ the vector measures $w$ with $\diver w=\mu-\nu$ take the place of the currents, and the problem is the minimal flow problem with the total variation norm, see \cite[Chapter 4]{Santambrogio2015}.

It is well known that the value of \cref{eq:BP} is $W_1$, and that solutions are obtained by transporting the mass along geodesics. To state this precisely, we call \emph{geodesic} a map $\sigma:[0,1]\to X$ such that $d(\sigma(s),\sigma(t))=|s-t|\,d(\sigma(0),\sigma(1))$ for all $s,t\in[0,1]$; any two points of $X$ are joined by such a map, see \cref{sec:curves}. We denote by $\Geo(X)$ the space of the geodesics with the uniform distance, and we set $e_t(\sigma):=\sigma(t)$. Let
\begin{equation}\label{eq:G}
    \G(\mu,\nu):=\bigl\{\eta\in\Prob(\Geo(X)): (e_0,e_1)_\#\eta\in\Pi_1(\mu,\nu)\bigr\}.
\end{equation}
This set is not empty, see \cref{sec:curves}. For $\eta\in\G(\mu,\nu)$ we define the \emph{transport density} $a_\eta$ and the \emph{transport current} $T_\eta$ by
\begin{align}
    \int\varphi\,da_\eta&:=\int\int_0^1\varphi(\sigma(s))\,d(\sigma(0),\sigma(1))\,ds\,d\eta(\sigma),\label{eq:aeta}\\
    T_\eta(f,\pi)&:=\int\int_0^1f(\sigma(s))\,(\pi\circ\sigma)'(s)\,ds\,d\eta(\sigma),\label{eq:Teta}
\end{align}
for $\varphi:X\to\R$ bounded and Borel, $f:X\to\R$ bounded and Lipschitz, and $\pi:X\to\R$ Lipschitz. Every $T_\eta$ is a solution of \cref{eq:BP}, and every solution has this form, see \cref{prop:value,prop:representation} and the references below. In general there are many solutions, and the question is when the solution is unique.

A \emph{Kantorovich potential} is a $1$-Lipschitz function $u:X\to\R$ such that $\int u\,d(\mu-\nu)=W_1$. Given such a function, we write
\begin{equation}\label{eq:arrow}
    x\to y\qquad\text{if}\qquad u(x)-u(y)=d(x,y),
\end{equation}
and we say that $y$ is a \emph{target} of $x$. A \emph{transport ray} of $u$ is a curve $\theta:I\to X$, defined on an interval $I\subset\R$ which is not a single point, such that $\theta(s)\to\theta(t)$ and $d(\theta(s),\theta(t))=t-s$ for all $s\le t$ in $I$, and which cannot be extended to a larger interval with these properties. By the transport rays which start from a point $x$ we mean the curves $\theta:I\to X$, with $I$ as above, which satisfy the same two relations for all $s\le t$ in $I$ and $x=\theta(\min I)$, and which have no extension of this kind to a larger interval with the same minimum; they need not be maximal in the previous sense, because an extension to smaller values of the parameter may exist. The transport rays which end at $x$ are defined in the same way, with $x=\theta(\max I)$ and with the same maximum. Curves which differ by a translation of the parameter are identified. Two targets $y_1,y_2$ of $x$ are \emph{aligned} if $d(y_1,y_2)=|d(x,y_1)-d(x,y_2)|$. The \emph{branching sets} of $u$ are
\begin{equation}\label{eq:Apm}
\begin{aligned}
    A_+(u)&:=\{x\in X: x \text{ has two targets which are not aligned}\},\\
    A_-(u)&:=A_+(-u).
\end{aligned}
\end{equation}
Since $-u$ reverses the arrows, $A_-(u)$ is the set of the points $y$ such that $x_1\to y$ and $x_2\to y$ for two points $x_1,x_2$ with $d(x_1,x_2)\ne|d(x_1,y)-d(x_2,y)|$. These are the sets considered by Cavalletti and Mondino in \cite[Section 3A]{CavallettiMondino2020}, where they are attributed to \cite{Cavalletti2014}, see Section 4 there; compare \cref{rem:sameA}. They are countable unions of compact sets, and hence Borel, see \cref{lem:borel}. A point belongs to $A_+(u)$ if and only if two different transport rays start from it, and to $A_-(u)$ if and only if two different transport rays end at it; this is proved in \cref{sec:rays}, after \cref{rem:sameA}. Our main result is the following.

\begin{theorem}\label{thm:main}
Let $(X,d)$ be a proper geodesic metric space, and let $\mu,\nu$ be probability measures on $X$ with compact support. Assume that for at least one Kantorovich potential $u$
\begin{equation}\label{eq:H}
    \mu(A_+(u))=0\qquad\text{or}\qquad\nu(A_-(u))=0.
\end{equation}
Then:
\begin{enumerate}[label=(\arabic*), ref=(\arabic*), beginpenalty=10000, midpenalty=10000]
    \item\label{it:indep} the measure $a_\eta$ and the current $T_\eta$ are the same for all $\eta\in\G(\mu,\nu)$; in particular they do not depend on the optimal plan $(e_0,e_1)_\#\eta$;
    \item\label{it:unique} $T_\eta$ is the unique solution of the Beckmann problem \cref{eq:BP}, and its mass measure is $a_\eta$.
\end{enumerate}
\end{theorem}

The theorem requires no reference measure on $X$, no lower bound on the curvature, and no assumption on the branching of geodesics. The measures $\mu$ and $\nu$ may have atoms and a common part. We have not found in the literature a uniqueness result for the Beckmann problem in this generality; what was known is recalled below. The theorem also gives an affirmative answer to a question of Berry \cite[Question 7.1]{BerryU1} (preprint): on complete connected sub-Riemannian manifolds, if $\mu$ is absolutely continuous and two hypotheses on the transport rays of a Kantorovich potential hold, then the transport density does not depend on the optimal plan, for every $\nu$; see \cref{rem:rays}.

\begin{remark}\label{rem:common}
The conclusions \cref{it:indep,it:unique} of \cref{thm:main} also hold if \cref{eq:H} is replaced by the following hypothesis: for at least one Kantorovich potential $u$
\begin{equation}\label{eq:Hcommon}
    (\mu-\nu)^+(A_+(u))=0\qquad\text{or}\qquad(\nu-\mu)^+(A_-(u))=0,
\end{equation}
where $(\cdot)^+$ is the positive part of a signed measure. Since $(\mu-\nu)^+\le\mu$ and $(\nu-\mu)^+\le\nu$, \cref{eq:H} implies \cref{eq:Hcommon}. The hypothesis \cref{eq:Hcommon} is strictly weaker: there are probability measures $\mu$ and $\nu$ with compact support on $\R^2$, with the Euclidean distance, for which it holds for every Kantorovich potential, while \cref{eq:H} does not hold for any of them. The proofs are given in \cref{sec:beckmann}, after that of \cref{thm:main}.
\end{remark}

\begin{remark}\label{rem:rays}
Let $X$ be a complete connected sub-Riemannian manifold, with smooth distribution and smooth metric, and let $d$ be its distance. Then $(X,d)$ is proper and geodesic, see \cite[Section 2.1]{Berry1}. In this remark \emph{negligible} and \emph{absolutely continuous} refer to a smooth positive measure on $X$; they do not depend on its choice. Given a $1$-Lipschitz function $u:X\to\R$, a \emph{$u$-segment} is a map $\theta:I\to X$, where $I\subset\R$ is an interval, such that
\begin{equation*}
    d(\theta(s),\theta(t))=u(\theta(s))-u(\theta(t))=t-s\qquad\text{for all }s\le t\text{ in }I.
\end{equation*}
A point $x$ is an \emph{interior point} if $x=\theta(0)$ for a $u$-segment $\theta$ defined in a neighbourhood of $0$; it is an \emph{end} if it is not an interior point, but it belongs to the image of a $u$-segment whose domain is not a single point. Berry \cite[Definition 3.4]{Berry1}, \cite[Section 2]{BerryU1} (preprints) considers the following properties of $u$:
\begin{itemize}[leftmargin=3em]
    \item[(NE)] the set of the ends is negligible;
    \item[(RU)] there is a negligible Borel set, the \emph{exceptional set}, such that, if $x$ is an interior point which does not belong to it, any two $u$-segments $\theta_1,\theta_2$ with $\theta_1(0)=\theta_2(0)=x$ coincide on the intersection of their domains.
\end{itemize}
If $\mu$ is absolutely continuous, and (NE) and (RU) hold for at least one Kantorovich potential $u$, then $\mu(A_+(u))=0$. Hence \cref{eq:H} is satisfied and the conclusions of \cref{thm:main} hold, with no further assumption on $\nu$.

Indeed, let $x\in A_+(u)$, and let $y_1,y_2$ be two targets of $x$ which are not aligned. Both are different from $x$, because $x$ is aligned with each of its targets. Let $r_i:=d(x,y_i)$, where we may assume $r_1\le r_2$, let $\sigma_i$ be a geodesic from $x$ to $y_i$, and let $\theta_i(s):=\sigma_i(s/r_i)$ for $s\in[0,r_i]$. Since $u$ is $1$-Lipschitz and $u(x)-u(y_i)=r_i$, the curves $\theta_1$ and $\theta_2$ are $u$-segments, so that $x$ is an end or an interior point. They do not coincide on $[0,r_1]$: otherwise $y_1=\theta_2(r_1)$ and $d(y_1,y_2)=r_2-r_1$, and $y_1,y_2$ would be aligned. Therefore $x$ is an end or belongs to the exceptional set. Thus the set $A_+(u)$, which is Borel by \cref{lem:borel}, is negligible. On ideal structures, that is, if no non-constant minimising geodesic admits an abnormal lift \cite[Definition 2.1]{Berry1}, the exceptional set can be taken empty, and the inclusion of $A_+(u)$ in the set of the ends is \cite[Lemma 6.1(b)]{Berry1}; see also Lemma 7.2 there.

Let $\mu$ be absolutely continuous. Under (NE) and (RU), \cite[Theorem 4.1]{BerryU1} states that the transport density and the corresponding vector measure do not depend on the optimal plan, if in addition the exceptional set is empty, or if $\nu$ charges neither the ends nor the interior points which belong to the exceptional set. Whether the transport density is unique under (NE) and (RU) alone, for every $\nu$, is \cite[Question 7.1]{BerryU1}. There it is observed that, where several rays merge, the flux does not depend on how the mass of $\nu$ is allotted to them, and that what is missing is the measurable structure of the common parts of the rays. The proof of \cref{thm:main} does not need it, and the answer is affirmative. Indeed, let $\gamma$ be an optimal plan. By \cref{lem:potential} and \cref{lem:rays}\cref{ray2}, since $\mu(A_+(u))=0$, the geodesic from $x$ to $y$ is unique for $\gamma$-a.e.\ $(x,y)$. Hence the transport density of $\gamma$ defined in \cite{BerryU1} is $a_\eta$ for every $\eta\in\G(\mu,\nu)$ with $(e_0,e_1)_\#\eta=\gamma$; such an $\eta$ exists, see \cref{sec:curves}. By \cref{thm:main}\cref{it:indep} it does not depend on $\gamma$.
\end{remark}

The proof of \cref{thm:main} has two ingredients. The first is the representation of an arbitrary solution as $T_\eta$, which follows from the decomposition of acyclic normal currents of Paolini and Stepanov \cite{PaoliniStepanov2012}. The second is a formula for $T_\eta$ which does not contain $\eta$. Let $f$ be Lipschitz with compact support; these functions determine $T_\eta$, see \cref{lem:determined}. If $x\notin A_+(u)$, the targets of $x$ form a single curve, and we denote by $V(x)$ the integral of $f\,d\pi$ along this curve; on $A_+(u)$ we set $V:=0$. If $x\notin A_+(u)$ and $x\to y$, then $y\notin A_+(u)$, and $V(x)-V(y)$ is the integral of $f\,d\pi$ along the geodesic from $x$ to $y$, which is unique. Let now $\mu(A_+(u))=0$ and $\eta\in\G(\mu,\nu)$. Then $\sigma(0)\to\sigma(1)$ and $\sigma(0)\notin A_+(u)$ for $\eta$-a.e.\ $\sigma$, and by integration
\begin{equation*}
    T_\eta(f,\pi)=\int V\,d\mu-\int V\,d\nu.
\end{equation*}
For given $\mu$ and $\nu$ the right-hand side depends only on $u$, $f$ and $\pi$. If $\nu(A_-(u))=0$, one exchanges the two measures and replaces $u$ with $-u$. This argument needs neither a disintegration of the measures along the rays nor a differentiable structure.

\subsection*{What was known}

\emph{The value of the minimum.} In complete separable geodesic metric spaces the equality between $W_1$ and the minimum in \cref{eq:BP}, and the fact that the currents $T_\eta$ are solutions, are contained in \cite[Theorem A.1 and its proof, and Remark A.2]{PaoliniStepanov2012}; for the equality of the values see also \cite[p.~6]{ArroyoRabasaBouchitte2025}. On compact Riemannian manifolds without boundary see \cite[Proposition 3.2 and Remark 3.4]{Granieri2007}, where the equivalence is described as already known, and \cite[Section 3]{Granieri2009}. In the Heisenberg group, with horizontal vector measures, see \cite[Theorem 4.4]{CircelliClop2025} and, on complete connected sub-Riemannian manifolds, which include the complete connected Riemannian ones, the recent preprint \cite[Theorem A(1) and (2)]{BerryU10}.

\emph{The form of the solutions.} If $\mu$ and $\nu$ are mutually singular, the fact that every solution of \cref{eq:BP} is of the form $T_\eta$ is also contained in \cite[Theorems 5.1 and A.1]{PaoliniStepanov2012}. For vector measures on compact convex domains of $\R^n$ see \cite[Remark 4.4]{Ambrosio2003}, \cite[Theorem 2.2]{Santambrogio2014}, \cite[Theorem 4.13]{Santambrogio2015}, and, for strictly convex norms, \cite[Proposition 2.3]{DweikSantambrogio2019}; in the last three results $\mu$ and $\nu$ may have a common part. For Riemannian metrics on $\R^2$ which are conformal to the Euclidean one, with a positive factor of class $C^{1,1}$, and for bounded domains with Lipschitz boundary which are geodesically convex and in which geodesics are unique, see \cite[Section 4]{DweikGorny2023}, where the proof is sketched. On complete connected sub-Riemannian manifolds, which include the complete connected Riemannian ones, for horizontal vector measures, see the recent preprint \cite[Theorem A(2)]{BerryU10}, where $\mu$ and $\nu$ may have a common part. For the scalar measure $\|T\|$ on compact Riemannian manifolds see \cite[Theorem B and Remark 4.8]{Pratelli2005}.

\emph{Independence and uniqueness.} In $\R^n$ with the Euclidean norm, if one of the measures is absolutely continuous, the transport density does not depend on the optimal plan by \cite[Theorem 7.3]{Ambrosio2003}. For the optimal maps between absolutely continuous measures see \cite[Theorem 4.1]{FeldmanMcCann2002a} in $\R^n$ and \cite[Theorem 29]{FeldmanMcCann2002b} on complete connected Riemannian manifolds. If $\mu$ is absolutely continuous, the independence of the vector measure corresponding to $T_\eta$ and the uniqueness of the solution of the Beckmann problem on compact convex domains of $\R^n$, with the Euclidean norm, are \cite[Theorem 4.14 and Corollary 4.15]{Santambrogio2015}.

We do not claim as new the uniqueness of the solution of the Beckmann problem for a conformal Riemannian cost, with a positive factor of class $C^{1,1}$, on a compact geodesically convex domain of $\R^n$ in which geodesics are unique, if one of the measures is absolutely continuous. Indeed it follows at once from the following facts, recalled in \cite[Section 2.1]{Dweik2025}: every solution is the vector measure associated with an optimal plan, this vector measure is determined by the transport density and by a Kantorovich potential, and the transport density does not depend on the plan. For the last fact \cite{Dweik2025} refers to \cite[Section 7]{FeldmanMcCann2002b}, where both measures are assumed to be absolutely continuous. On compact Riemannian manifolds without boundary, if one of the measures is absolutely continuous, the uniqueness of the transport density, as part of the solution of the Monge--Kantorovich equations, is stated in \cite[Lemma 3.1]{FaccaBertiFassoPutti2022}, without proof and as a summary of earlier results.

Two recent preprints treat complete connected sub-Riemannian manifolds with smooth metrics; the Riemannian manifolds are the particular case in which all the directions are horizontal. If $\mu$ is absolutely continuous, then, under hypotheses on the transport rays which are satisfied, for every $\nu$, on complete Riemannian manifolds and in the Heisenberg group $\Hn$, the transport density and the corresponding vector measure do not depend on the optimal plan by \cite[Theorem 4.1 and Corollary 4.2(a)]{BerryU1}, and the Beckmann problem for horizontal vector measures has a unique solution by \cite[Corollary B]{BerryU10}. In $\Hn$, if one of the measures is absolutely continuous, this independence and this uniqueness are also stated in the manuscript \cite[Theorems 1.2 and 1.3]{CircelliHn} by the author of the present paper. Apart from the Euclidean case and from \cite{BerryU1}, we have not found in the literature a proof that the transport density of a Riemannian cost does not depend on the plan when only one of the measures is absolutely continuous.

Now let the cost be the distance associated with a Riemannian metric on $\R^2$ which is conformal to the Euclidean one, with a positive factor of class $C^{1,1}$, and let the measures be mutually singular and concentrated on the boundary of a bounded domain with Lipschitz boundary. If one of the measures is non-atomic and the domain is geodesically strictly convex, that is, the geodesic between two points of its closure is unique and, except possibly for its end-points, is contained in the domain, then the optimal plan itself is unique, and hence so is the solution of the Beckmann problem on the closure of the domain, see \cite[Sections 4 and 6]{DweikGorny2023}.

In a different direction, Sun and Sun \cite[Theorem 2.12]{SunSun2026} prove the uniqueness of the optimal current in separable Banach spaces for the boundaries which belong to a decomposition-closed subspace of the Lipschitz-free space isometric to an $L^1$ space.

\emph{The hypothesis.} The idea that the points which belong to several rays are negligible for $\mu$ is used inside the proofs of some known results: see the proof of \cite[Theorem 4.14]{Santambrogio2015} and, for measures concentrated on the boundary of a planar domain, the proofs of \cite[Proposition 2.5]{DweikSantambrogio2019}, for strictly convex norms and compact strictly convex domains, and of \cite[Proposition 4.2]{DweikGorny2023}, under the hypotheses stated above. In both cases we refer to mutually singular measures. Since they are concentrated on the boundary, they are singular also with respect to the Lebesgue measure; the first of them is non-atomic, and the authors argue that the set of the points of the boundary which belong to different rays is at most countable, and hence negligible for the first measure. Among the uniqueness results for Riemannian costs that we have found and that do not require an absolutely continuous measure, the closest to \cref{eq:H} is that of \cite{DweikGorny2023}, whose proof is an adaptation of that of \cite[Proposition 2.5]{DweikSantambrogio2019}. If $\mu$ is absolutely continuous, hypotheses on the rays of one Kantorovich potential are also in the recent preprint \cite[Theorem 4.1]{BerryU1}; they are recalled in \cref{rem:rays}, where it is shown that they imply \cref{eq:H}.

\emph{The formula for $T_\eta$.} In $\R^n$, for two absolutely continuous measures and a uniformly convex and smooth norm, the mass which an optimal map moves through a Borel subset of a level set of $u$ consisting of interior points of the rays is written in terms of $\mu$, $\nu$ and $u$ alone in \cite[formula (42)]{FeldmanMcCann2002a}; the cost of the transport through a Borel set is obtained by integrating over the levels, see \cite[p.~98]{FeldmanMcCann2002a}. The same formulas on complete connected Riemannian manifolds, for two absolutely continuous measures, are in \cite[Section 7, formula (103), p.~1695]{FeldmanMcCann2002b}. In non-branching geodesic spaces, under an assumption on $\mu$, Bianchini and Cavalletti \cite[Proposition 7.4]{BianchiniCavalletti2013} construct a current $U$ with $\partial U=\mu-\nu$ (note the opposite sign: here $\partial T_\eta=\nu-\mu$), which is written on each ray by means of the distribution functions of two families of measures: the conditional measures of $\mu$, and the second marginals of the conditional plans of an optimal plan. They also remark that in general the solution of this equation is not unique; the minimality of the mass is not considered there. On complete connected sub-Riemannian manifolds, if $\mu$ is absolutely continuous and (NE) and (RU) of \cref{rem:rays} hold for one Kantorovich potential, the recent preprint \cite[Proposition 3.3]{BerryU1} writes the transport density of an optimal plan in the same way on each ray, by means of the distribution functions of the corresponding two families: the conditional measures of $\mu$, and the second marginals of the conditional plans; under the further assumption on $\nu$ or on the exceptional set recalled in \cref{rem:rays}, these marginals, and hence this expression, do not depend on the plan, see Theorem 4.1 there and its proof. In $\Hn$, if $\mu$ is absolutely continuous, the second formula in \cref{eq:formula}, which concerns the transport density, is also stated in the manuscript \cite[formula (5.3)]{CircelliHn} by the author of the present paper.

We have not found in the literature a uniqueness result for \cref{eq:BP} in general geodesic spaces, nor one whose only hypothesis is \cref{eq:H}.

\subsection*{Contents of the paper}

In \cref{sec:prelim} we recall the facts on currents and on measures on curves that we use. In \cref{sec:rays} we study the rays which start outside $A_+(u)$ and prove the formula for $T_\eta$. \Cref{sec:beckmann} contains the proofs of \cref{thm:main} and of \cref{rem:common}, a characterisation of the solutions of \cref{eq:BP} by the Monge--Kantorovich system (\cref{prop:MKsystem}), and the Lagrangian formulation of the problem (\cref{prop:lagrangian}). In \cref{sec:hypothesis} we discuss the hypothesis \cref{eq:H}. It holds for every potential in essentially non-branching spaces with the measure contraction property if one of the measures is absolutely continuous, and in $\R^n$ and in $\Hn$ if one of the measures does not charge Euclidean Lipschitz graphs (\cref{cor:MCP,cor:Rn,cor:Hn}). The examples of \cref{sec:examples} show that it cannot be dropped, even for absolutely continuous measures, that it depends on the potential, and that it is not necessary. In \cref{sec:mcp} we give applications in spaces with the measure contraction property: the secondary variational problem, the absolute continuity and the summability of the transport density, and the convergence of the minimisers for the costs $d+\eps d^2$. Only the results on the transport density use \cref{thm:main}; the others use the structure of the rays. The proofs are short consequences of the disintegration along rays of \cite{CavallettiMondino2020}. In \cref{sec:Hn} we deduce from \cref{thm:main} a uniqueness result for the Beckmann problem with horizontal vector measures in $\Hn$.

\section{Preliminaries}\label{sec:prelim}

Throughout the paper $(X,d)$ is a proper geodesic metric space; in particular it is complete and separable. Measures are Borel measures, $\Prob(Y)$ is the set of the probability measures on $Y$, and $\mu,\nu\in\Prob(X)$ have compact support. If $\lambda$ and $\lambda'$ are measures on $X$, we write $\lambda\le\lambda'$ if $\lambda(B)\le\lambda'(B)$ for every Borel set $B$. We denote by $\Lip(X)$ the space of the real-valued Lipschitz functions on $X$, by $\Lip_b(X)$ and $\Lip_c(X)$ the subspaces of the bounded functions and of the functions with compact support, and by $\Lip(\pi)$ the Lipschitz constant of $\pi$; the latter notation is also used for Lipschitz maps between any two metric spaces. The set $\N$ consists of the integers $k\ge1$.

\subsection{Kantorovich potentials}\label{sec:potentials}

\begin{lemma}\label{lem:potential}
A Kantorovich potential exists. If $u$ is a Kantorovich potential and $\gamma\in\Pi(\mu,\nu)$, then $\gamma\in\Pi_1(\mu,\nu)$ if and only if $u(x)-u(y)=d(x,y)$ for $\gamma$-a.e.\ $(x,y)$.
\end{lemma}

\begin{proof}
Let $K:=\spt\mu\cup\spt\nu$, which is compact. Since $X$ is separable, $\mu$ and $\nu$ are concentrated on $K$, and every $\gamma\in\Pi(\mu,\nu)$ is concentrated on $K\times K$. Therefore the minimum in \cref{eq:MK} does not change if $X$ is replaced with $K$, and all the integrals below are finite, because continuous functions are bounded on $K$ and on $K\times K$.

By the duality formula on $K$ and the description of the $d$-concave functions, see \cite[Theorem 1.39, Proposition 3.1 and formula (3.1)]{Santambrogio2015}, there is a $1$-Lipschitz function $\varphi:K\to\R$ such that $\int\varphi\,d(\mu-\nu)=W_1$. More precisely, the first of these results gives a continuous function $\varphi_0:K\to\R$ such that, with $\varphi_0^c(y):=\min_{x\in K}\bigl(d(x,y)-\varphi_0(x)\bigr)$,
\begin{equation*}
    \int\varphi_0\,d\mu+\int\varphi_0^c\,d\nu=W_1.
\end{equation*}
The function $\varphi:=-\varphi_0^c$ is $1$-Lipschitz, and $\varphi_0\le\varphi$ because $\varphi_0(x)+\varphi_0^c(x)\le d(x,x)=0$. Hence $W_1\le\int\varphi\,d(\mu-\nu)$. The opposite inequality holds since $\int\varphi\,d(\mu-\nu)=\int\bigl(\varphi(x)-\varphi(y)\bigr)d\gamma(x,y)\le\int d\,d\gamma$ for every $\gamma\in\Pi(\mu,\nu)$.

The function $u(x):=\min_{y\in K}\bigl(\varphi(y)+d(x,y)\bigr)$ is $1$-Lipschitz on $X$ and coincides with $\varphi$ on $K$, so that it is a Kantorovich potential. For the second statement, let $u$ be any Kantorovich potential, and note that $\int\bigl(d(x,y)-u(x)+u(y)\bigr)d\gamma=\int d\,d\gamma-W_1$, and that the integrand is non-negative. In the Euclidean case see also \cite[formula (3.2)]{Santambrogio2015}.
\end{proof}

\subsection{Metric currents}\label{sec:currents}

We recall the definitions of \cite[Sections 2 and 3]{AmbrosioKirchheim2000} for currents of dimension one. A \emph{metric $1$-current} on $X$ is a map $T:\Lip_b(X)\times\Lip(X)\to\R$ such that:
\begin{enumerate}[label=(C\arabic*), ref=(C\arabic*)]
    \item\label{C1} $T$ is bilinear;
    \item\label{C2} $T(f,\pi_k)\to T(f,\pi)$ whenever $\pi_k\to\pi$ pointwise and $\sup_k\Lip(\pi_k)<\infty$;
    \item\label{C3} $T(f,\pi)=0$ if $\pi$ is constant on a neighbourhood of $\{f\ne0\}$;
    \item\label{C4} there is a finite measure $\lambda$ on $X$ such that
    \begin{equation}\label{eq:mass}
        |T(f,\pi)|\le\Lip(\pi)\int|f|\,d\lambda\qquad\text{for all }(f,\pi)\in\Lip_b(X)\times\Lip(X).
    \end{equation}
\end{enumerate}
There is a least measure $\lambda$ for which \cref{eq:mass} holds, see \cite[Definition 2.6 and Proposition 2.7]{AmbrosioKirchheim2000}. It is denoted by $\|T\|$ and is called the \emph{mass measure} of $T$; the \emph{mass} of $T$ is $\Mass(T):=\|T\|(X)$. The boundary of $T$ is defined by $\partial T(f):=T(1,f)$ for $f\in\Lip_b(X)$, so that the condition $\partial T=\nu-\mu$ means
\begin{equation}\label{eq:boundary}
    T(1,f)=\int f\,d(\nu-\mu)\qquad\text{for all }f\in\Lip_b(X).
\end{equation}

\begin{lemma}\label{lem:determined}
Let $T,T'$ be metric $1$-currents on $X$ such that $T(f,\pi)=T'(f,\pi)$ for all $f\in\Lip_c(X)$ and $\pi\in\Lip(X)$. Then $T=T'$.
\end{lemma}

\begin{proof}
Let $f\in\Lip_b(X)$, let $\pi\in\Lip(X)$, let $o\in X$, and let $\psi_k(x):=\max\{0,1-\operatorname{dist}(x,B(o,k))\}$ for $k\in\N$. The function $\psi_kf$ is Lipschitz because $f$ is bounded. It vanishes outside the closed ball of centre $o$ and radius $k+1$, which is compact since $X$ is proper. Hence $\psi_kf\in\Lip_c(X)$. By \cref{eq:mass} applied to $(1-\psi_k)f$,
\begin{equation*}
    |T(f,\pi)-T(\psi_kf,\pi)|\le\Lip(\pi)\int(1-\psi_k)|f|\,d\|T\|\to0\qquad\text{as }k\to\infty,
\end{equation*}
and the same holds for $T'$. Since $T(\psi_kf,\pi)=T'(\psi_kf,\pi)$ for every $k$, we conclude that $T(f,\pi)=T'(f,\pi)$.
\end{proof}

\subsection{Measures on curves}\label{sec:curves}

Let $C([0,1];X)$ be endowed with the uniform distance; it is complete and separable, because $X$ is. The space $\Geo(X)$ is a closed subset of it, hence it is complete and separable. We denote by $\ell(\theta)\in[0,\infty]$ the length of a curve $\theta$, that is, the supremum of the sums $\sum_{i=1}^nd(\theta(t_{i-1}),\theta(t_i))$ over the partitions $0=t_0<\dots<t_n=1$. Each of these sums is a continuous function of $\theta$; hence the function $\ell$ is lower semicontinuous. Moreover $\ell(\sigma)=d(\sigma(0),\sigma(1))$ if $\sigma\in\Geo(X)$. For a Lipschitz curve $\theta$ and $(f,\pi)\in\Lip_b(X)\times\Lip(X)$ we set
\begin{equation}\label{eq:J}
    \curr{\theta}(f,\pi):=\int_0^1f(\theta(s))\,(\pi\circ\theta)'(s)\,ds.
\end{equation}
This quantity does not change if $\theta$ is composed with a non-decreasing surjective Lipschitz reparametrisation $s:[0,1]\to[0,1]$. To see this, let $H(r):=\int_0^rf(\theta(\rho))\,(\pi\circ\theta)'(\rho)\,d\rho$. Since $f\circ\theta$ is continuous and $\pi\circ\theta$ is Lipschitz, for every $r\in[0,1]$
\begin{equation*}
    H(r')-H(r)=f(\theta(r))\,\bigl(\pi(\theta(r'))-\pi(\theta(r))\bigr)+o(|r'-r|)\qquad\text{as }r'\to r.
\end{equation*}
We take $r=s(t)$ and $r'=s(t')$, where $|s(t')-s(t)|\le\Lip(s)\,|t'-t|$. It follows that $H\circ s$ is differentiable at every point $t$ at which $\pi\circ\theta\circ s$ is differentiable, that is, at almost every $t$, and that its derivative is $f(\theta(s(t)))\,(\pi\circ\theta\circ s)'(t)$. Since $H\circ s$ is Lipschitz, $\curr{\theta\circ s}(f,\pi)=H(s(1))-H(s(0))=H(1)=\curr{\theta}(f,\pi)$.

The next lemma is essentially known. Let $\Theta(X)$ be the space of the Lipschitz curves up to reparametrisation; it is defined after \cref{lem:R}, where it is also shown that $\curr{\theta}$, $e_0$ and $e_1$ are well defined on it. Every $\curr{\theta}$ is a metric $1$-current, see the beginning of \cite[Section 4]{PaoliniStepanov2012}. If $\eta$ is a finite measure on $\Theta(X)$ with $\int\Mass(\curr{\theta})\,d\eta(\theta)<\infty$, then \cite[Theorem 4.2]{PaoliniStepanov2012} states that $T_\eta(f,\pi):=\int\curr{\theta}(f,\pi)\,d\eta(\theta)$ is a metric $1$-current, that its boundary is $(e_1)_\#\eta-(e_0)_\#\eta$, and that $\|T_\eta\|\le\int\|\curr{\theta}\|\,d\eta(\theta)$. We give a direct proof for finite measures $\eta$ on $\Geo(X)$ with $\int\ell\,d\eta<\infty$. For them $T_\eta$ is given by \cref{eq:Teta}, and $\int\|\curr{\sigma}\|\,d\eta(\sigma)\le a_\eta$, with $a_\eta$ given by \cref{eq:aeta}, because $|\curr{\sigma}(f,\pi)|\le\Lip(\pi)\,\ell(\sigma)\int_0^1|f(\sigma(s))|\,ds$.

\begin{lemma}\label{lem:Teta}
Let $\eta$ be a finite measure on $\Geo(X)$ with $\int\ell\,d\eta<\infty$, and let $a_\eta$ and $T_\eta$ be defined by \cref{eq:aeta,eq:Teta}. Then $T_\eta$ is a metric $1$-current, $\|T_\eta\|\le a_\eta$, and $\partial T_\eta=(e_1)_\#\eta-(e_0)_\#\eta$.
\end{lemma}

\begin{proof}
The map $(\sigma,s)\mapsto\sigma(s)$ is continuous on $\Geo(X)\times[0,1]$, and $a_\eta$ is the image under this map of the measure with density $\ell(\sigma)$ with respect to $\eta\otimes(\Leb^1\res[0,1])$. Hence $a_\eta$ is a finite measure, of total mass $\int\ell\,d\eta$.

Let $\sigma_k\to\sigma$ in $\Geo(X)$, and let $\pi_k\to\pi$ pointwise with $\Lip(\pi_k)\le C$. We claim that
\begin{equation}\label{eq:Jcont}
    \curr{\sigma_k}(f,\pi_k)\to\curr{\sigma}(f,\pi)\qquad\text{for all }f\in\Lip_b(X).
\end{equation}
Indeed $|\pi_k(\sigma_k(s))-\pi(\sigma(s))|\le C\,d(\sigma_k(s),\sigma(s))+|\pi_k(\sigma(s))-\pi(\sigma(s))|\to0$ for every $s$, and the functions $\pi_k\circ\sigma_k$ are Lipschitz with constants $C\ell(\sigma_k)$, which are bounded because $\ell(\sigma_k)=d(\sigma_k(0),\sigma_k(1))\to\ell(\sigma)$. Thus the derivatives $(\pi_k\circ\sigma_k)'$ are uniformly bounded, and their integrals over every subinterval of $[0,1]$ converge to those of $(\pi\circ\sigma)'$. Hence $(\pi_k\circ\sigma_k)'\to(\pi\circ\sigma)'$ weakly* in $L^\infty(0,1)$, while $f\circ\sigma_k\to f\circ\sigma$ uniformly.

By \cref{eq:Jcont} with $\pi_k=\pi$, the function $\sigma\mapsto\curr{\sigma}(f,\pi)$ is continuous on $\Geo(X)$. Moreover $|\curr{\sigma}(f,\pi)|\le\Lip(\pi)\,\ell(\sigma)\int_0^1|f(\sigma(s))|\,ds$. Therefore $T_\eta$ is well defined, bilinear, and satisfies \cref{eq:mass} with $\lambda=a_\eta$. Property \cref{C2} follows from \cref{eq:Jcont} with $\sigma_k=\sigma$ and from dominated convergence. If $\pi$ is constant on an open set $U$ containing $\{f\ne0\}$, then $(\pi\circ\sigma)'=0$ on the open set $\sigma^{-1}(U)$, which contains $\{f\circ\sigma\ne0\}$; this gives \cref{C3}. Thus $T_\eta$ is a metric $1$-current, and $\|T_\eta\|\le a_\eta$ because $\|T_\eta\|$ is the least measure for which \cref{eq:mass} holds. Finally $\curr{\sigma}(1,f)=f(\sigma(1))-f(\sigma(0))$, which gives the boundary.
\end{proof}

\Cref{lem:R} below allows us to pass from curves whose length equals the distance between their end-points to geodesics in a measurable way. Let
\begin{equation*}
    G:=\bigl\{\theta\in C([0,1];X): \ell(\theta)=d(\theta(0),\theta(1))\bigr\},
\end{equation*}
which is a closed set, because $\ell$ is lower semicontinuous and $\ell(\theta)\ge d(\theta(0),\theta(1))$ for every $\theta$. Let $\theta\in G$ and $0\le t\le t'\le1$. Since the lengths of the restrictions of $\theta$ to $[0,t]$, $[t,t']$ and $[t',1]$ add up to $\ell(\theta)$,
\begin{equation*}
    d(\theta(0),\theta(t))+d(\theta(t),\theta(t'))+d(\theta(t'),\theta(1))\le\ell(\theta)=d(\theta(0),\theta(1)).
\end{equation*}
By the triangle inequality this is an equality, and therefore
\begin{equation*}
    d(\theta(t),\theta(t'))=\ell(\theta|_{[t,t']}),\qquad d(\theta(0),\theta(t'))=d(\theta(0),\theta(t))+d(\theta(t),\theta(t')).
\end{equation*}
If $\ell(\theta)=0$, then $\theta$ is constant, and we set $R(\theta):=\theta$. If $\ell(\theta)>0$, there is a unique $\sigma\in\Geo(X)$ with $\theta(t)=\sigma(s(t))$ and $s(t)\,\ell(\theta)=d(\theta(0),\theta(t))$, namely the parametrisation of $\theta$ with constant speed. Indeed the second condition determines $s$, which is continuous, non-decreasing and surjective onto $[0,1]$, and satisfies
\begin{equation*}
    d(\theta(t),\theta(t'))=\ell(\theta)\,|s(t)-s(t')|\qquad\text{for all }t,t'\in[0,1].
\end{equation*}
Hence $\theta=\sigma\circ s$ for a unique map $\sigma:[0,1]\to X$, and $d(\sigma(\tau),\sigma(\tau'))=\ell(\theta)\,|\tau-\tau'|$ for all $\tau,\tau'\in[0,1]$, so that $\sigma\in\Geo(X)$. We set $R(\theta):=\sigma$.

In both cases $R(\theta)$ has the same end-points, the same image and the same length as $\theta$. If $\theta$ is Lipschitz, then so is $s$, and hence $\curr{R(\theta)}=\curr{\theta}$. If $\theta\in\Geo(X)$, then $R(\theta)=\theta$. Since $X$ is geodesic, any two points $x,y\in X$ are joined by a curve $\theta\in G$, and $R(\theta)$ is an element of $\Geo(X)$ from $x$ to $y$.

\begin{lemma}\label{lem:R}
For all $\theta,\theta'\in G$
\begin{equation*}
    \sup_{t\in[0,1]}d\bigl(R(\theta)(t),R(\theta')(t)\bigr)\le5\sup_{t\in[0,1]}d(\theta(t),\theta'(t)).
\end{equation*}
In particular $R:G\to\Geo(X)$ is continuous.
\end{lemma}

\begin{proof}
Let $\eps:=\sup_td(\theta(t),\theta'(t))$, $\sigma:=R(\theta)$, $\sigma':=R(\theta')$, $D:=\ell(\theta)$ and $D':=\ell(\theta')$. Since $D$ and $D'$ are the distances of the end-points, $|D-D'|\le2\eps$. Let $t\in[0,1]$. There is $r\in[0,1]$ with $\sigma'(t)=\theta'(r)$, and the point $\theta(r)$ can be written as $\sigma(t_0)$ with $t_0\in[0,1]$. Hence $d(\sigma'(t),\sigma(t_0))\le\eps$, and
\begin{equation*}
    |t_0D-tD'|=\bigl|d(\sigma(0),\sigma(t_0))-d(\sigma'(0),\sigma'(t))\bigr|\le2\eps.
\end{equation*}
Therefore $d(\sigma'(t),\sigma(t))\le\eps+|t_0-t|D\le\eps+|t_0D-tD'|+t|D'-D|\le5\eps$.
\end{proof}

Let $\Theta(X)$ be the set of the Lipschitz curves $[0,1]\to X$, where two curves are identified if their distance
\begin{equation*}
    d_\Theta(\theta,\theta'):=\inf\Bigl\{\max_{t\in[0,1]}d\bigl(\theta(t),\theta'(\phi(t))\bigr):\ \phi:[0,1]\to[0,1]\text{ bijective and increasing}\Bigr\}
\end{equation*}
vanishes, as in \cite[Section 2.1]{PaoliniStepanov2012}. The maps $\phi$ are homeomorphisms and form a group under composition, so that $d_\Theta$ is symmetric and satisfies the triangle inequality. We use the same symbol for a curve and for its class. The end-points, the length, the current \cref{eq:J}, the condition $\theta\in G$ and the geodesic $R(\theta)$ do not depend on the parametrisation, that is, they are the same for two Lipschitz curves $\theta,\theta'$ with $d_\Theta(\theta,\theta')=0$. Since the infimum may not be attained, this requires a proof.

\emph{End-points.} Since $\phi(0)=0$ and $\phi(1)=1$, we have $d(\theta(i),\theta'(i))\le d_\Theta(\theta,\theta')$ for $i=0,1$. Hence $e_0$ and $e_1$ are well defined and continuous on $\Theta(X)$.

\emph{Length.} Let $d_\Theta(\theta_k,\theta)\to0$. There are maps $\phi_k$ as above such that $\theta_k\circ\phi_k\to\theta$ uniformly. The curves $\theta_k\circ\phi_k$ and $\theta_k$ have the same length, and $\ell$ is lower semicontinuous on $C([0,1];X)$; hence $\ell(\theta)\le\liminf_k\ell(\theta_k)$. If $d_\Theta(\theta,\theta')=0$, we apply this inequality with $\theta_k=\theta'$ for every $k$, and then exchange the two curves, and we get $\ell(\theta)=\ell(\theta')$. Thus $\ell$ is well defined and lower semicontinuous on $\Theta(X)$. Consequently the condition $\theta\in G$ depends only on the class of $\theta$, and the classes which satisfy it form a closed subset of $\Theta(X)$, which we still denote by $G$.

\emph{The geodesic $R(\theta)$.} Let $\theta,\theta'\in G$ be Lipschitz, and let $\phi$ be as above. The curve $\theta'\circ\phi$ belongs to $G$, although it may fail to be Lipschitz, and $R(\theta'\circ\phi)=R(\theta')$, because the composition with $\phi$ replaces the function $s$ with $s\circ\phi$. We apply \cref{lem:R} to $\theta$ and $\theta'\circ\phi$, and take the infimum over $\phi$. This gives
\begin{equation*}
    \sup_{t\in[0,1]}d\bigl(R(\theta)(t),R(\theta')(t)\bigr)\le5\,d_\Theta(\theta,\theta').
\end{equation*}
Hence $R(\theta)$ depends only on the class of $\theta$, and \cref{lem:R} holds in $\Theta(X)$ too, with $d_\Theta(\theta,\theta')$ on the right-hand side.

\emph{The current.} Let $(f,\pi)\in\Lip_b(X)\times\Lip(X)$, let $\zeta$ be a Lipschitz curve, and let $0=\tau_0<\dots<\tau_n=1$. If $f\circ\zeta$ oscillates by at most $\omega$ on each interval $[\tau_{i-1},\tau_i]$, then
\begin{equation*}
    \Bigl|\curr{\zeta}(f,\pi)-\sum_{i=1}^nf(\zeta(\tau_{i-1}))\bigl(\pi(\zeta(\tau_i))-\pi(\zeta(\tau_{i-1}))\bigr)\Bigr|\le\omega\Lip(\pi)\,\ell(\zeta),
\end{equation*}
because the integral of $|(\pi\circ\zeta)'|$ over $[\tau_{i-1},\tau_i]$ is at most $\Lip(\pi)\,\ell(\zeta|_{[\tau_{i-1},\tau_i]})$. Now let $d_\Theta(\theta,\theta')=0$, and choose maps $\phi_k$ such that $\eps_k:=\max_td\bigl(\theta(t),\theta'(\phi_k(t))\bigr)\to0$. Let $0=t_0<\dots<t_n=1$ be a partition such that $f\circ\theta$ oscillates by at most $\omega$ on each $[t_{i-1},t_i]$. Then $f\circ\theta'$ oscillates by at most $\omega+2\Lip(f)\,\eps_k$ on each $[\phi_k(t_{i-1}),\phi_k(t_i)]$. We use the previous estimate for $\theta$ with the points $t_i$, and for $\theta'$ with the points $\phi_k(t_i)$. As $k\to\infty$ the sum for $\theta'$ converges to the sum for $\theta$, because $\theta'(\phi_k(t_i))\to\theta(t_i)$ for every $i$. Since $\ell(\theta)=\ell(\theta')$, we get $|\curr{\theta}(f,\pi)-\curr{\theta'}(f,\pi)|\le2\omega\Lip(\pi)\,\ell(\theta)$, and $\omega$ can be taken arbitrarily small. Hence $\curr{\theta}=\curr{\theta'}$; this is also observed at the beginning of \cite[Section 4]{PaoliniStepanov2012}. By \cite[Lemma 4.1]{PaoliniStepanov2012}, for every $n\in\N$ the function $\theta\mapsto\curr{\theta}(f,\pi)$ is continuous on the set $\{\ell\le n\}\subset\Theta(X)$, which is closed because $\ell$ is lower semicontinuous. Since these sets cover $\Theta(X)$, the function is Borel on $\Theta(X)$.

Since $X$ is separable and geodesic, there is a Borel map $q:\spt\mu\times\spt\nu\to\Theta(X)$ such that $q(x,y)$ is a curve from $x$ to $y$ of length $d(x,y)$, see \cite[Remark A.2(i)]{PaoliniStepanov2012}. As $X$ is proper, such a map can be obtained directly, in the following way. Let
\begin{equation*}
    \mathcal Z:=\bigl\{\sigma\in\Geo(X):\sigma(0)\in\spt\mu,\ \sigma(1)\in\spt\nu\bigr\},\qquad F(x,y):=\bigl\{\sigma\in\mathcal Z:\sigma(0)=x,\ \sigma(1)=y\bigr\}
\end{equation*}
for $(x,y)\in\spt\mu\times\spt\nu$. The curves in $\mathcal Z$ are equi-Lipschitz and take values in one closed ball, which is compact. Since $\mathcal Z$ is closed in $C([0,1];X)$, it is compact by the Ascoli--Arzel\`a theorem. The sets $F(x,y)$ are therefore compact, and they are not empty, as we have seen before \cref{lem:R}. Let $(\zeta_j)_{j\in\N}$ be a dense sequence in $\mathcal Z$, and let $h_j(\sigma):=\sup_td(\sigma(t),\zeta_j(t))$. These functions are continuous, and they separate the points of $\mathcal Z$. We set $F_0:=F$ and, for $j\in\N$,
\begin{equation*}
    m_j(x,y):=\min_{F_{j-1}(x,y)}h_j,\qquad F_j(x,y):=\bigl\{\sigma\in F_{j-1}(x,y):h_j(\sigma)=m_j(x,y)\bigr\}.
\end{equation*}
The sets $F_j(x,y)$ are compact, non-empty and decreasing in $j$. Every function $h_j$ is constant on their intersection, which consists therefore of exactly one geodesic, denoted by $\tilde q(x,y)$.

We show that the functions $m_j$ are Borel. For $r_1,\dots,r_j\in\R$ let $A(r_1,\dots,r_j)$ be the set of the pairs $(x,y)$ for which there is $\sigma\in F(x,y)$ with $h_i(\sigma)\le r_i$ for all $i\le j$. It is the image of a compact subset of $\mathcal Z$ under the continuous map $(e_0,e_1)$, and hence it is compact. For every $c\in\R$ we have
\begin{equation*}
    \{m_j\le c\}=\bigcap_{r_1,\dots,r_{j-1}\in\mathbb{Q}}\Bigl(A(r_1,\dots,r_{j-1},c)\cup\bigcup_{i<j}\{m_i\ge r_i\}\Bigr),
\end{equation*}
where for $j=1$ the right-hand side is $A(c)$. Indeed, if $m_j(x,y)\le c$ and $m_i(x,y)<r_i$ for all $i<j$, then any element of $F_j(x,y)$ shows that $(x,y)\in A(r_1,\dots,r_{j-1},c)$. Conversely, let $(x,y)$ belong to the right-hand side. Letting rational numbers $r_i>m_i(x,y)$ tend to $m_i(x,y)$ for $i<j$, we find geodesics in $F(x,y)$ which have a limit point $\sigma\in F(x,y)$ with $h_i(\sigma)\le m_i(x,y)$ for all $i<j$ and $h_j(\sigma)\le c$. By induction on $i$ we get $\sigma\in F_i(x,y)$ for all $i<j$, and hence $m_j(x,y)\le h_j(\sigma)\le c$. The formula shows, by induction on $j$, that every $m_j$ is Borel. Finally, the map $(h_j)_j:\mathcal Z\to\R^\N$ is continuous and injective on a compact space, so that it is a homeomorphism onto its image, and it maps $\tilde q(x,y)$ to $(m_j(x,y))_j$. Therefore $\tilde q:\spt\mu\times\spt\nu\to\Geo(X)$ is Borel. We can take as $q(x,y)$ the class of $\tilde q(x,y)$ in $\Theta(X)$: this map is Borel, because $d_\Theta(\theta,\theta')\le\sup_td(\theta(t),\theta'(t))$.

Let $q$ be any map with the properties above. It takes values in $G$, and by \cref{lem:R} the map $R\circ q$ is Borel. Every $\gamma\in\Pi_1(\mu,\nu)$ is concentrated on $\spt\mu\times\spt\nu$, and $R$ preserves the end-points. Hence, if $\gamma\in\Pi_1(\mu,\nu)$, then $(e_0,e_1)_\#(R\circ q)_\#\gamma=\gamma$ and $(R\circ q)_\#\gamma\in\G(\mu,\nu)$. The set $\Pi_1(\mu,\nu)$ is not empty, that is, the minimum in \cref{eq:MK} is attained, see \cite[Theorem 1.7]{Santambrogio2015}. In particular $\G(\mu,\nu)$ is not empty, and every optimal plan is of the form $(e_0,e_1)_\#\eta$ with $\eta\in\G(\mu,\nu)$.

\subsection{The value of the minimum and the form of the solutions}\label{sec:value}

The next two propositions are essentially known, see the introduction and, for the equality $\|T_\eta\|=a_\eta$, compare \cite[Lemma 4.17]{PaoliniStepanov2012}. We give the proofs because in \cref{prop:representation} we need to allow a common part of $\mu$ and $\nu$.

\begin{proposition}\label{prop:value}
If $T$ is a metric $1$-current with $\partial T=\nu-\mu$, then $\Mass(T)\ge W_1$. If $\eta\in\G(\mu,\nu)$, then $T_\eta$ is a solution of \cref{eq:BP}, $\Mass(T_\eta)=W_1$ and $\|T_\eta\|=a_\eta$. In particular the minimum in \cref{eq:BP} is attained and equals $W_1$.
\end{proposition}

\begin{proof}
Let $u$ be a Kantorovich potential, let $N\ge\max\{|u(x)|: x\in\spt\mu\cup\spt\nu\}$, and let $u_N:=\max\{-N,\min\{u,N\}\}$. This function is bounded and $1$-Lipschitz, and it coincides with $u$ on $\spt\mu\cup\spt\nu$. Since $u_N\in\Lip_b(X)$, we can use it in \cref{eq:boundary}. Therefore, by \cref{eq:mass,eq:boundary},
\begin{equation}\label{eq:lower}
    \Mass(T)\ge|T(1,u_N)|=\Bigl|\int u_N\,d(\nu-\mu)\Bigr|=W_1.
\end{equation}
Let $\eta\in\G(\mu,\nu)$. Since $(e_0,e_1)_\#\eta$ is an optimal plan, $\int\ell\,d\eta=\int d(\sigma(0),\sigma(1))\,d\eta(\sigma)=W_1<\infty$. Hence \cref{lem:Teta} applies and gives $\partial T_\eta=\nu-\mu$ and $\|T_\eta\|\le a_\eta$, while $a_\eta(X)=\int\ell\,d\eta=W_1$ by \cref{eq:aeta} with $\varphi=1$. By the first part $\|T_\eta\|(X)\ge W_1=a_\eta(X)$. Hence $\Mass(T_\eta)=W_1$, and the two finite measures $\|T_\eta\|\le a_\eta$, having the same total mass, coincide. By \cref{eq:lower}, $T_\eta$ is a solution of \cref{eq:BP}. Since $\G(\mu,\nu)$ is not empty, the minimum is attained and equals $W_1$.
\end{proof}

\begin{proposition}\label{prop:representation}
Every solution $T$ of \cref{eq:BP} is of the form $T=T_\eta$ with $\eta\in\G(\mu,\nu)$.
\end{proposition}

\begin{proof}
By \cref{prop:value}, $\Mass(T)=W_1$. A \emph{cycle} of $T$ is a current $C$ with $\partial C=0$ and $\Mass(T-C)+\Mass(C)=\Mass(T)$, and $T$ is \emph{acyclic} if its only cycle is $C=0$, see \cite[Definitions 3.1 and 3.7]{PaoliniStepanov2012}. If $C$ is a cycle of the solution $T$, then $T-C$ is a metric $1$-current with $\partial(T-C)=\nu-\mu$, so that $\Mass(T-C)\ge\Mass(T)$ and $\Mass(C)=0$, that is, $C=0$ by \cref{eq:mass}. Hence $T$ is acyclic. It is also normal, since $\Mass(T)=W_1$ and $\partial T=\nu-\mu$ have finite mass. As $X$ is complete and separable, we can apply \cite[Theorem 5.1]{PaoliniStepanov2012}, together with (4.3), (4.4) and Remark 5.2 there. It gives a finite measure $\eta_0$ on $\Theta(X)$ such that
\begin{gather}
    T(f,\pi)=\int\curr{\theta}(f,\pi)\,d\eta_0(\theta),\qquad\Mass(T)=\int\Mass(\curr{\theta})\,d\eta_0(\theta),\label{eq:PS1}\\
    (e_0)_\#\eta_0=(\partial T)^-=(\mu-\nu)^+,\qquad(e_1)_\#\eta_0=(\partial T)^+=(\nu-\mu)^+,\label{eq:PS2}
\end{gather}
and that $\eta_0$-a.e.\ $\theta$ is an arc, that is, it has an injective Lipschitz representative.

We claim that $\Mass(\curr{\theta})\ge\ell(\theta)$ for every injective Lipschitz curve $\theta$. First, $\curr{\theta}$ is a metric $1$-current: \cref{C1} is clear, \cref{C2} and \cref{C3} are proved as in \cref{lem:Teta}, and \cref{eq:mass} holds with $\lambda$ equal to the image of $\Lip(\theta)\,\Leb^1\res[0,1]$ under $\theta$. Let $0=t_0<\dots<t_n=1$, let $\delta>0$ be such that $2\delta<t_i-t_{i-1}$ for every $i$, and let
\begin{equation*}
    I_i:=[t_{i-1}+\delta,t_i-\delta],\qquad\pi_i:=d(\theta(t_{i-1}+\delta),\cdot),\qquad f_{i,k}:=\max\{0,1-k\operatorname{dist}(\cdot,\theta(I_i))\}.
\end{equation*}
As $k\to\infty$, the functions $f_{i,k}$ converge pointwise to the indicator function of the compact set $\theta(I_i)$, and $\theta(s)\in\theta(I_i)$ if and only if $s\in I_i$, because $\theta$ is injective. By dominated convergence and by \cref{eq:mass}, where $\Lip(\pi_i)\le1$,
\begin{equation*}
    d\bigl(\theta(t_{i-1}+\delta),\theta(t_i-\delta)\bigr)=\int_{I_i}(\pi_i\circ\theta)'\,ds=\lim_{k\to\infty}\curr{\theta}(f_{i,k},\pi_i)\le\lim_{k\to\infty}\int f_{i,k}\,d\|\curr{\theta}\|=\|\curr{\theta}\|(\theta(I_i)).
\end{equation*}
The sets $\theta(I_i)$ are pairwise disjoint, again because $\theta$ is injective, and hence the sum over $i$ of the left-hand sides is at most $\Mass(\curr{\theta})$. Letting $\delta\to0$, and then taking the supremum over the partitions, we obtain the claim. By \cref{eq:PS1} it follows that $W_1=\Mass(T)\ge\int\ell\,d\eta_0$.

The measure $\eta_0$ transports $(\mu-\nu)^+$ to $(\nu-\mu)^+$, and not $\mu$ to $\nu$ unless the two measures are mutually singular. Let $\mu\wedge\nu:=\mu-(\mu-\nu)^+=\nu-(\nu-\mu)^+$ be the common part of the two measures. It is non-negative. Indeed, by the Hahn decomposition there is a Borel set $P$ such that $(\mu-\nu)^+$ is concentrated on $P$ and $(\nu-\mu)^+(P)=0$, and then $(\mu\wedge\nu)(B)=\mu(B\setminus P)+\nu(B\cap P)$ for every Borel set $B$. Let $c:X\to\Theta(X)$ be the map which associates with $x$ the constant curve at $x$; it is continuous, because $d_\Theta(c(x),c(y))=d(x,y)$. Set $\eta_1:=\eta_0+c_\#(\mu\wedge\nu)$. The addition of a trivial transport of this kind is considered, on manifolds with a Finsler semidistance, in \cite[Section 3.6.4]{Pratelli2005}. Constant curves have length zero and $\curr{c(x)}=0$, so that \cref{eq:PS1} holds with $\eta_1$ in place of $\eta_0$, and $\int\ell\,d\eta_1=\int\ell\,d\eta_0$. By \cref{eq:PS2}, $(e_0)_\#\eta_1=\mu$ and $(e_1)_\#\eta_1=\nu$, and therefore $(e_0,e_1)_\#\eta_1\in\Pi(\mu,\nu)$. Consequently
\begin{equation*}
    W_1=\Mass(T)\ge\int\ell(\theta)\,d\eta_1(\theta)\ge\int d(\theta(0),\theta(1))\,d\eta_1(\theta)\ge W_1.
\end{equation*}
The three inequalities are equalities. The third gives $(e_0,e_1)_\#\eta_1\in\Pi_1(\mu,\nu)$, the second gives $\theta\in G$ for $\eta_1$-a.e.\ $\theta$, and the first gives $\Mass(T)=\int\ell\,d\eta_1$. The set $G$ is closed in $\Theta(X)$, and $R$ is continuous on it by \cref{lem:R}, in the form which holds in $\Theta(X)$. Hence the measure $\eta:=R_\#\eta_1$ is well defined on $\Geo(X)$. Since $R(\theta)$ has the same end-points as $\theta$, we have $(e_0,e_1)_\#\eta=(e_0,e_1)_\#\eta_1$, and $\eta\in\G(\mu,\nu)$. Since $R(\theta)$ also has the same current as $\theta$,
\begin{equation*}
    T(f,\pi)=\int\curr{R(\theta)}(f,\pi)\,d\eta_1(\theta)=\int\curr{\sigma}(f,\pi)\,d\eta(\sigma)=T_\eta(f,\pi)
\end{equation*}
for all $(f,\pi)\in\Lip_b(X)\times\Lip(X)$.
\end{proof}

\section{Rays and the cocycle formula}\label{sec:rays}

In this section $u:X\to\R$ is a $1$-Lipschitz function, and the arrows, the targets and the sets $A_\pm=A_\pm(u)$ are defined by \cref{eq:arrow,eq:Apm}. The measures $\mu$ and $\nu$ play no role until \cref{prop:formula}. We use the following elementary facts.
\begin{enumerate}[label=(R\arabic*), ref=(R\arabic*)]
    \item\label{R1} The set $\{(x,y):x\to y\}$ is closed, because $u$ and $d$ are continuous. Moreover $x\to x$ for every $x$.
    \item\label{R2} If $x\to y$ and $y\to z$, then $x\to z$ and $d(x,z)=d(x,y)+d(y,z)$. Indeed
    \begin{equation*}
        d(x,y)+d(y,z)=u(x)-u(z)\le d(x,z)\le d(x,y)+d(y,z).
    \end{equation*}
    \item\label{R3} If $x\to y$ and $d(x,z)+d(z,y)=d(x,y)$, then $x\to z$ and $z\to y$. Indeed $u(x)-u(z)\le d(x,z)$ and $u(z)-u(y)\le d(z,y)$, and the sums of the two sides coincide. For the points $z$ of a geodesic from $x$ to $y$ see also \cite[Lemma 3.1]{Cavalletti2014}, where this is called a standard fact.
    \item\label{R4} If $y_1,y_2$ are targets of $x$, then $u(y_1)-u(y_2)=d(x,y_2)-d(x,y_1)$, and in particular $|u(y_1)-u(y_2)|=|d(x,y_1)-d(x,y_2)|$. Hence $y_1$ and $y_2$ are aligned if and only if $y_1\to y_2$ or $y_2\to y_1$. More precisely, if they are aligned and $d(x,y_1)\le d(x,y_2)$, then $y_1\to y_2$.
\end{enumerate}

\begin{remark}\label{rem:sameA}
In \cite[Section 3A]{CavallettiMondino2020} the transport set is $\mathcal T_u:=\{x: x\to y\text{ or }y\to x\text{ for some }y\ne x\}$, and $A_+$ is the set of the $x\in\mathcal T_u$ which have two targets $y_1,y_2$ such that neither $y_1\to y_2$ nor $y_2\to y_1$. By \cref{R4} this is the set $A_+(u)$ in \cref{eq:Apm}, because two targets of $x$ which are not aligned are both different from $x$, and hence belong to $\mathcal T_u$ together with $x$.
\end{remark}

Two targets $y_1,y_2$ of $x$ which are not aligned are different from $x$ because, if $y_1=x$, then $d(y_1,y_2)=d(x,y_2)=|d(x,y_1)-d(x,y_2)|$. Since $-u$ reverses the arrows, we have $\mathcal T_{-u}=\mathcal T_u$, and by \cref{rem:sameA}, applied to $-u$, the set denoted by $A_-$ in \cite[Section 3A]{CavallettiMondino2020} is $A_+(-u)=A_-(u)$. In particular $A_+(u)\cup A_-(u)\subset\mathcal T_u$.

We now prove the description of $A_+$ and $A_-$ given in the introduction: $x\in A_+$ if and only if two different transport rays start from $x$, and $x\in A_-$ if and only if two different transport rays end at $x$. The transport rays of $u$ are defined as in the introduction. Among the curves which differ by a translation of the parameter we choose the one whose domain has minimum $0$. Thus we consider the curves $\theta:I\to X$, where $I\ne\{0\}$ is an interval, possibly unbounded, with $\min I=0$, such that $\theta(0)=x$, and $\theta(s)\to\theta(t)$ and $d(\theta(s),\theta(t))=t-s$ for all $s\le t$ in $I$. The rays which start from $x$ are the curves of this type which have no proper extension of the same type. Every curve of this type can be extended to such a ray, by Zorn's lemma: the elements of a chain of extensions have a common extension to the union of their domains, and it is of the same type, because any two parameters belong to the domain of one element of the chain.

Let $x\in A_+$, let $y_1,y_2$ be two targets of $x$ which are not aligned, and let $r_i:=d(x,y_i)$, which is positive because $y_i\ne x$. A geodesic from $x$ to $y_i$, parametrised by arc length on $[0,r_i]$, is a curve of the type above, by \cref{R3} used twice. Hence it extends to a ray $\theta_i$ which starts from $x$, and $\theta_i(r_i)=y_i$. If $\theta_1$ and $\theta_2$ were equal, then $d(y_1,y_2)=|r_1-r_2|$, and $y_1,y_2$ would be aligned. Conversely, let $\theta_1\ne\theta_2$ be two rays which start from $x$, with domains $I_1$ and $I_2$. Since both intervals have minimum $0$, one of them contains the other, say $I_1\subset I_2$. If $\theta_1$ and $\theta_2$ coincided on $I_1$, then $\theta_2$ would be a proper extension of $\theta_1$, which is impossible. Hence $\theta_1(s)\ne\theta_2(s)$ for some $s\in I_1$. These two points are targets of $x$ at the same distance $s$ from $x$, so that they are not aligned, and $x\in A_+$. Finally, since $-u$ reverses the arrows, a curve $\theta:I\to X$ is a transport ray of $u$ which ends at $x$ if and only if the curve $s\mapsto\theta(-s)$, defined on $-I$, is a transport ray of $-u$ which starts from $x$. Since $A_-=A_+(-u)$, the statement on $A_-$ follows.

The following fact is known: it is stated in \cite[Section 3A]{CavallettiMondino2020} for proper geodesic spaces, and in \cite[Section 4]{Cavalletti2014} for Kantorovich potentials in the metric measure spaces which satisfy the Riemannian curvature-dimension condition $\mathsf{RCD}^*(K,N)$, with a proof for $A_+$. We include a short proof.

\begin{lemma}\label{lem:borel}
The sets $A_+$ and $A_-$ are countable unions of compact sets.
\end{lemma}

\begin{proof}
Let $o\in X$, and for $k\in\N$ let $C_k$ be the set of the triples $(x,y_1,y_2)$ of points of the closed ball of centre $o$ and radius $k$ such that $x\to y_1$, $x\to y_2$ and $d(y_1,y_2)\ge|d(x,y_1)-d(x,y_2)|+\frac1k$. By \cref{R1} and since $X$ is proper, $C_k$ is compact, and hence so is its projection on the first factor. This projection is contained in $A_+$. Conversely, let $x\in A_+$, and let $y_1,y_2$ be targets of $x$ which are not aligned. By the triangle inequality $d(y_1,y_2)>|d(x,y_1)-d(x,y_2)|$, so that $(x,y_1,y_2)\in C_k$ if $k$ is large enough. Thus $A_+$ is the union over $k$ of the projections of the sets $C_k$ on the first factor. For $A_-$ replace $u$ with $-u$.
\end{proof}

For $x\in X$ let $S(x):=\{d(x,y): x\to y\}\subset[0,\infty)$. The next lemma overlaps with known descriptions of the transport rays. In proper geodesic spaces, for the points of $\mathcal T_u$ which do not belong to $A_+\cup A_-$, see \cite[Section 3A]{CavallettiMondino2020}, where the result is attributed to \cite{Cavalletti2014}; see Lemma 5.1 there, for $\mathsf{RCD}^*(K,N)$ spaces. The first assertion of \cref{lem:rays}\cref{ray3} is also observed in \cite[Section 3A]{CavallettiMondino2020}. For the interior points of the rays see \cite[Lemma 3.6]{BianchiniCavalletti2013} in non-branching spaces, and, outside a set which is negligible for a reference measure, \cite[Lemma 3.5]{Berry1} (preprint) in proper geodesic spaces, under an assumption of essential uniqueness of the rays. Here we only follow the rays forward, and the lemma holds at every $x\notin A_+$, even if $x$ is an end-point of a ray or belongs to $A_-$. We stress that it contains no hypothesis on $X$ besides properness and the existence of geodesics.

\begin{lemma}\label{lem:rays}
Let $x\notin A_+$.
\begin{enumerate}[label=(\roman*), ref=(\roman*)]
    \item\label{ray1} For every $s\in S(x)$ there is exactly one target $g(x,s)$ of $x$ at distance $s$ from $x$. The set $S(x)$ is a closed interval which contains $0$, and $d(g(x,s),g(x,t))=|s-t|$ and $g(x,s)\to g(x,t)$ for all $s\le t$ in $S(x)$.
    \item\label{ray2} If $x\to y$, there is exactly one geodesic from $x$ to $y$, namely $\sigma(t)=g(x,t\,d(x,y))$.
    \item\label{ray3} If $x\to y$, then $y\notin A_+$. Moreover, setting $r:=d(x,y)$,
    \begin{equation*}
        S(y)=\{s-r: s\in S(x),\ s\ge r\},\qquad g(y,s)=g(x,r+s)\quad\text{for }s\in S(y).
    \end{equation*}
\end{enumerate}
\end{lemma}

\begin{proof}
We first note that, if $x\to y$, then there is a geodesic from $x$ to $y$, because $X$ is geodesic (see the lines which precede \cref{lem:R}), and that for every such geodesic $\sigma$ and every $t\in[0,1]$ the point $\sigma(t)$ is a target of $x$ at distance $t\,d(x,y)$. This follows from \cref{R3}, since $d(x,\sigma(t))=t\,d(x,y)$ and $d(\sigma(t),y)=(1-t)\,d(x,y)$.

\ref{ray1} Since $x\notin A_+$, two targets of $x$ at the same distance from $x$ are aligned, hence their distance is zero. This gives the uniqueness of $g(x,s)$. By \cref{R1}, $x\to x$, and therefore $0\in S(x)$. If $s\in S(x)$, the points of a geodesic from $x$ to $g(x,s)$ are targets of $x$, and their distances from $x$ cover $[0,s]$; hence $[0,s]\subset S(x)$, and $S(x)$ is an interval. If $s_k\in S(x)$ and $s_k\to s<\infty$, then the points $g(x,s_k)$ belong to a closed ball, which is compact because $X$ is proper, and by \cref{R1} every limit point is a target of $x$ at distance $s$. Hence $S(x)$ is closed. Finally, let $s\le t$ in $S(x)$. The targets $g(x,s)$ and $g(x,t)$ are aligned, so that $d(g(x,s),g(x,t))=|s-t|$, and $g(x,s)\to g(x,t)$ by \cref{R4}.

\ref{ray2} We have seen that a geodesic from $x$ to $y$ exists. If $\sigma$ is any such geodesic, the point $\sigma(t)$ is a target of $x$ at distance $t\,d(x,y)$, hence it is $g(x,t\,d(x,y))$ by \cref{ray1}.

\ref{ray3} By \cref{R2} every target $z$ of $y$ is a target of $x$, and $d(x,z)=r+d(y,z)$. If $z_1,z_2$ are targets of $y$, they are aligned as targets of $x$, and hence
\begin{equation*}
    d(z_1,z_2)=|d(x,z_1)-d(x,z_2)|=|d(y,z_1)-d(y,z_2)|.
\end{equation*}
Thus $y\notin A_+$, and \cref{ray1} applies to $y$ too. Let $s\in S(y)$ and $z:=g(y,s)$. Since $z$ is a target of $x$ at distance $r+s$, we get $r+s\in S(x)$ and $g(y,s)=z=g(x,r+s)$. This proves the formula for $g(y,\cdot)$ and one of the two inclusions between $S(y)$ and $\{s-r:s\in S(x),\ s\ge r\}$. Conversely, if $s\in S(x)$ and $s\ge r$, then $y=g(x,r)\to g(x,s)$ and $d(y,g(x,s))=s-r$ by \cref{ray1}, so that $s-r\in S(y)$.
\end{proof}

By \cref{lem:rays}\cref{ray1}, if $x\notin A_+$ the targets of $x$ form a curve $g(x,\cdot)$, which is an isometric embedding of the interval $S(x)$; this interval may be reduced to a point, and it may be unbounded. For $f\in\Lip_c(X)$, $\pi\in\Lip(X)$ and $\varphi\in C_c(X)$ we define
\begin{align}
    V_{f,\pi}(x)&:=\int_{S(x)}f(g(x,s))\,\frac{d}{ds}\pi(g(x,s))\,ds,\label{eq:V}\\
    U_\varphi(x)&:=\int_{S(x)}\varphi(g(x,s))\,ds\label{eq:U}
\end{align}
if $x\notin A_+$, and $V_{f,\pi}(x):=U_\varphi(x):=0$ if $x\in A_+$. The derivative in \cref{eq:V} exists for a.e.\ $s\in S(x)$ and its absolute value is at most $\Lip(\pi)$, because the function $s\mapsto\pi(g(x,s))$ is Lipschitz on $S(x)$ with constant $\Lip(\pi)$. Both integrals converge absolutely, as we show at the beginning of the next proof.

\begin{lemma}\label{lem:cocycle}
The functions $V_{f,\pi}$ and $U_\varphi$ are bounded and Borel. If $x\notin A_+$ and $x\to y$, and if $\sigma$ is the geodesic from $x$ to $y$, then
\begin{align}
    V_{f,\pi}(x)-V_{f,\pi}(y)&=\int_0^1f(\sigma(s))\,(\pi\circ\sigma)'(s)\,ds,\label{eq:cocycleV}\\
    U_\varphi(x)-U_\varphi(y)&=\int_0^1\varphi(\sigma(s))\,d(x,y)\,ds.\label{eq:cocycleU}
\end{align}
\end{lemma}

\begin{proof}
\emph{Boundedness.} Let $x\notin A_+$. Since $g(x,\cdot)$ preserves the distances, the set $\{s\in S(x): g(x,s)\in\spt f\}$ has diameter at most $\diam(\spt f)$, which is finite. The integrand in \cref{eq:V} vanishes outside this set. Hence
\begin{equation*}
    \int_{S(x)}\Bigl|f(g(x,s))\,\frac{d}{ds}\pi(g(x,s))\Bigr|\,ds\le\|f\|_\infty\Lip(\pi)\diam(\spt f),
\end{equation*}
where $\|f\|_\infty:=\sup|f|$, and in the same way $\int_{S(x)}|\varphi(g(x,s))|\,ds\le\|\varphi\|_\infty\diam(\spt\varphi)$; the right-hand sides are $0$ if $f=0$ or $\varphi=0$, respectively. These bounds do not depend on $x$, and $V_{f,\pi}=U_\varphi=0$ on $A_+$.

\emph{Measurability.} Let $\mathcal D:=\{(x,s): x\in X\setminus A_+,\ s\in S(x)\}$. If $(x_k,s_k)\in\mathcal D$ converge to $(x,s)$ with $x\notin A_+$, then the points $g(x_k,s_k)$ are bounded, hence relatively compact since $X$ is proper, and by \cref{R1} each of their limit points is a target of $x$ at distance $s$. By \cref{lem:rays}\cref{ray1} we get $s\in S(x)$ and $g(x_k,s_k)\to g(x,s)$. Thus $\mathcal D$ is relatively closed in $(X\setminus A_+)\times[0,\infty)$ and $g$ is continuous on $\mathcal D$. Since $X\setminus A_+$ is Borel by \cref{lem:borel}, $\mathcal D$ is a Borel subset of $X\times[0,\infty)$, and so are the relatively closed subsets of $\mathcal D$. Consequently a function on $X\times[0,\infty)$ is Borel if it is continuous on a relatively closed subset of $\mathcal D$ and vanishes elsewhere. For $k\in\N$ and $(x,s)\in X\times[0,\infty)$ let
\begin{equation*}
    D_k(x,s):=
    \begin{cases}
        k\bigl[\pi(g(x,s+\frac1k))-\pi(g(x,s))\bigr]&\text{if }(x,s)\in\mathcal D\text{ and }s+\frac1k\in S(x),\\
        0&\text{otherwise.}
    \end{cases}
\end{equation*}
The set of the $(x,s)\in\mathcal D$ with $s+\frac1k\in S(x)$ is relatively closed in $\mathcal D$, being the set of the points of $\mathcal D$ which the continuous map $(x,s)\mapsto(x,s+\frac1k)$ sends into $\mathcal D$, and $D_k$ is continuous on it. Hence the functions $D_k$ are Borel. Moreover $|D_k|\le\Lip(\pi)$, and therefore $\limsup_kD_k$ is a bounded Borel function. Let $x\notin A_+$, let $s\in S(x)$ with $s<\sup S(x)$, and assume that the function $\pi(g(x,\cdot))$ is differentiable at $s$. Then $s+\frac1k\in S(x)$ for $k$ large, and $\limsup_kD_k(x,s)$ is the derivative at $s$. This is the case for a.e.\ $s\in S(x)$. Therefore
\begin{equation*}
    V_{f,\pi}(x)=\int_0^\infty F(x,s)\,ds,\qquad F(x,s):=1_{\mathcal D}(x,s)\,f(g(x,s))\,\limsup_{k\to\infty}D_k(x,s),
\end{equation*}
where $F(x,s)$ is understood to be $0$ if $(x,s)\notin\mathcal D$, since $g(x,s)$ is not defined there. With this convention the formula holds for every $x\in X$: if $x\in A_+$, then no point $(x,s)$ belongs to $\mathcal D$, and both sides are $0$. The function $F$ is Borel on $X\times[0,\infty)$, and it is measurable with respect to the product of the Borel $\sigma$-algebras, because $X$ is separable. By Tonelli's theorem, applied to the positive and to the negative part of $F$, the functions $x\mapsto\int_0^\infty F^\pm(x,s)\,ds$ are Borel on $X$. They are finite at every point by the first part of the proof, and their difference is $V_{f,\pi}$, which is therefore Borel. The same argument, without the derivative, applies to $U_\varphi$.

\emph{Cocycle formula.} Let $r:=d(x,y)$. By \cref{lem:rays}\cref{ray3}, $y\notin A_+$, the interval $S(y)$ is the translate by $-r$ of $\{s\in S(x): s\ge r\}$, and $g(y,s)=g(x,r+s)$ for $s\in S(y)$. Hence, for a.e.\ $s\in S(y)$, the derivative of $\pi(g(y,\cdot))$ at $s$ is that of $\pi(g(x,\cdot))$ at $r+s$, and $V_{f,\pi}(y)$ is the integral in \cref{eq:V} restricted to $\{s\in S(x): s\ge r\}$. Since $0$ and $r$ belong to the interval $S(x)$, we have $[0,r]\subset S(x)$. Both integrals converge absolutely, so that
\begin{equation*}
    V_{f,\pi}(x)-V_{f,\pi}(y)=\int_0^rf(g(x,s))\,\frac{d}{ds}\pi(g(x,s))\,ds.
\end{equation*}
If $r=0$, then $y=x$ and $\sigma$ is constant, and both sides of \cref{eq:cocycleV} are $0$. If $r>0$, then $\sigma(t)=g(x,tr)$ by \cref{lem:rays}\cref{ray2}, hence $(\pi\circ\sigma)'(t)$ is $r$ times the derivative of $\pi(g(x,\cdot))$ at $tr$ for a.e.\ $t\in[0,1]$, and the change of variables $s=tr$ gives \cref{eq:cocycleV}. In the same way $U_\varphi(x)-U_\varphi(y)=\int_0^r\varphi(g(x,s))\,ds$, and \cref{eq:cocycleU} follows.
\end{proof}

\begin{proposition}\label{prop:formula}
Let $u$ be a Kantorovich potential for $\mu$ and $\nu$ with $\mu(A_+(u))=0$, and let $V_{f,\pi}$ and $U_\varphi$ be the functions in \cref{eq:V,eq:U}. Then for every $\eta\in\G(\mu,\nu)$, $f\in\Lip_c(X)$, $\pi\in\Lip(X)$ and $\varphi\in C_c(X)$
\begin{equation}\label{eq:formula}
    T_\eta(f,\pi)=\int V_{f,\pi}\,d(\mu-\nu),\qquad\int\varphi\,da_\eta=\int U_\varphi\,d(\mu-\nu).
\end{equation}
\end{proposition}

\begin{proof}
Since $(e_0,e_1)_\#\eta$ is an optimal plan, $(e_0)_\#\eta=\mu$, $(e_1)_\#\eta=\nu$ and $\int\ell\,d\eta=W_1<\infty$, so that \cref{lem:Teta} applies to $\eta$. By \cref{lem:potential}, $\sigma(0)\to\sigma(1)$ for $\eta$-a.e.\ $\sigma$. Moreover $\sigma(0)\notin A_+(u)$ for $\eta$-a.e.\ $\sigma$, because $A_+(u)$ is Borel by \cref{lem:borel} and $\eta(\{\sigma:\sigma(0)\in A_+(u)\})=\mu(A_+(u))=0$. Let $\sigma$ have both properties. By \cref{lem:rays}\cref{ray2}, $\sigma$ is the only geodesic from $\sigma(0)$ to $\sigma(1)$, that is, the one in \cref{lem:cocycle} for $x=\sigma(0)$ and $y=\sigma(1)$. Hence the inner integral in \cref{eq:Teta} is $V_{f,\pi}(\sigma(0))-V_{f,\pi}(\sigma(1))$. We integrate with respect to $\eta$. Since $V_{f,\pi}$ is bounded and Borel on $X$,
\begin{equation*}
    T_\eta(f,\pi)=\int V_{f,\pi}(\sigma(0))\,d\eta(\sigma)-\int V_{f,\pi}(\sigma(1))\,d\eta(\sigma)=\int V_{f,\pi}\,d\mu-\int V_{f,\pi}\,d\nu,
\end{equation*}
which is the first equality. The second one follows in the same way from \cref{eq:aeta,eq:cocycleU}.
\end{proof}

Under the hypothesis of \cref{prop:formula} we also have $\nu(A_+(u))=0$. Indeed, let $\eta\in\G(\mu,\nu)$; we recall that this set is not empty. We have seen that $\sigma(0)\to\sigma(1)$ and $\sigma(0)\notin A_+(u)$ for $\eta$-a.e.\ $\sigma$, and then $\sigma(1)\notin A_+(u)$ by \cref{lem:rays}\cref{ray3}; since $(e_1)_\#\eta=\nu$, the claim follows. Hence the values which we have given to $V_{f,\pi}$ and $U_\varphi$ on $A_+(u)$ play no role in \cref{eq:formula}.

\section{The Beckmann problem}\label{sec:beckmann}

\subsection{\texorpdfstring{Proof of \cref{thm:main}}{Proof of the main theorem}}

\begin{proof}[Proof of \cref{thm:main}]
Let $u$ be a Kantorovich potential which satisfies \cref{eq:H}, where the sets $A_+(u)$ and $A_-(u)$ are Borel by \cref{lem:borel}. We recall that $\G(\mu,\nu)$ is not empty, and that for $\eta\in\G(\mu,\nu)$ we have $\int\ell\,d\eta=W_1<\infty$, so that by \cref{lem:Teta} $T_\eta$ is a metric $1$-current and $a_\eta$ is a finite measure.

Assume first that $\mu(A_+(u))=0$. The right-hand sides of \cref{eq:formula} do not depend on $\eta$. By \cref{lem:determined} the current $T_\eta$ is determined by its values for $f\in\Lip_c(X)$, and hence it is the same for all $\eta\in\G(\mu,\nu)$. The finite measure $a_\eta$ is determined by its values on $C_c(X)$. Indeed, let $K\subset X$ be compact and not empty. For $j\in\N$ the function $\varphi_j:=\max\{0,1-j\operatorname{dist}(\cdot,K)\}$ is continuous, and it vanishes outside a closed bounded set, which is compact because $X$ is proper. Hence $\varphi_j\in C_c(X)$. As $j\to\infty$ these functions decrease to the indicator function of $K$, and therefore $a_\eta(K)=\lim_j\int\varphi_j\,da_\eta$. Every closed set $C$ is the union of the increasing sequence of its intersections with the closed balls of radius $j$ and fixed centre, which are compact, so that also $a_\eta(C)$ is determined. The closed sets are stable under finite intersections and generate the Borel sets, and hence two finite measures which coincide on them are equal. This proves \cref{it:indep}; the last assertion there holds because every optimal plan is of the form $(e_0,e_1)_\#\eta$ with $\eta\in\G(\mu,\nu)$, see \cref{sec:curves}.

Assume now that $\nu(A_-(u))=0$. We exchange the roles of $\mu$ and $\nu$. Since $d$ is symmetric, the map $(x,y)\mapsto(y,x)$ sends $\Pi_1(\mu,\nu)$ onto $\Pi_1(\nu,\mu)$, and the value $W_1$ is the same for the two pairs. The function $-u$ is $1$-Lipschitz and $\int(-u)\,d(\nu-\mu)=W_1$, hence it is a Kantorovich potential for the pair $(\nu,\mu)$, and $\nu(A_+(-u))=\nu(A_-(u))=0$. For $\eta\in\G(\mu,\nu)$ let $\hat\eta$ be its image under the map $\sigma\mapsto\sigma(1-\cdot)$, which is an isometry of $\Geo(X)$ and exchanges the end-points. Then $\hat\eta\in\G(\nu,\mu)$. The change of variables $s\mapsto1-s$ in \cref{eq:aeta,eq:Teta} gives $a_{\hat\eta}=a_\eta$ and $T_{\hat\eta}=-T_\eta$, because $(\pi\circ\sigma(1-\cdot))'(s)=-(\pi\circ\sigma)'(1-s)$ for a.e.\ $s$. By the first part, applied to the pair $(\nu,\mu)$ and to the potential $-u$, the measure $a_{\hat\eta}$ and the current $T_{\hat\eta}$ do not depend on $\hat\eta\in\G(\nu,\mu)$, and \cref{it:indep} follows.

Let $\eta\in\G(\mu,\nu)$. By \cref{prop:value} the current $T_\eta$ is a solution of \cref{eq:BP} with mass measure $a_\eta$. By \cref{prop:representation} every solution is equal to $T_{\eta'}$ for some $\eta'\in\G(\mu,\nu)$, hence to $T_\eta$ by \cref{it:indep}. This proves \cref{it:unique}.
\end{proof}

\begin{proof}[Proof of \cref{rem:common}]
\emph{Sufficiency of \cref{eq:Hcommon}.} Let $u$ be a Kantorovich potential for which \cref{eq:Hcommon} holds, and let $m:=(\mu-\nu)^+(X)=(\nu-\mu)^+(X)$. If $m=0$, then $\mu=\nu$ and $W_1=0$; by \cref{prop:value} the only solution of \cref{eq:BP} is $0$, and $T_\eta=0$ and $a_\eta=0$ for every $\eta\in\G(\mu,\nu)$. Let $m>0$. Then $\mu':=\frac1m(\mu-\nu)^+$ and $\nu':=\frac1m(\nu-\mu)^+$ are probability measures with compact support, and $\nu'-\mu'=\frac1m(\nu-\mu)$. Hence $T$ is a solution of \cref{eq:BP} if and only if $\frac1mT$ is a solution of the same problem for $\mu'$ and $\nu'$, and by \cref{prop:value} the minimum in \cref{eq:MK} for $\mu'$ and $\nu'$ is $\frac1mW_1=\int u\,d(\mu'-\nu')$. Thus $u$ is a Kantorovich potential also for $\mu'$ and $\nu'$, and \cref{eq:Hcommon} is the hypothesis \cref{eq:H} for these measures. By \cref{thm:main} the problem for $\mu'$ and $\nu'$ has a unique solution, and hence so has \cref{eq:BP}. By \cref{prop:value}, for every $\eta\in\G(\mu,\nu)$ the current $T_\eta$ is a solution of \cref{eq:BP} with mass measure $a_\eta$. This proves \cref{it:unique,it:indep}.

In $\R^n$, with the Euclidean distance, the common part of the two measures is removed in the same way in the proof of \cite[Theorem 7.3]{Ambrosio2003}. For costs which are strictly concave functions $[0,\infty)\to[0,\infty)$ of the Euclidean distance there are uniqueness theorems for the optimal plan whose hypotheses on $\mu$ and $\nu$ concern only the measures $(\mu-\nu)^+$ and $(\nu-\mu)^+$, see \cite[Theorem 1.4]{GangboMcCann1996} and, if the function is also of class $C^1$ on $(0,\infty)$ and vanishes at $0$, \cite[Theorem 3.27]{Santambrogio2015}. For such costs the common part of $\mu$ and $\nu$ is left at rest by every optimal plan, see \cite[Theorem 2.3, Proposition 2.9, Corollary 2.10 and Lemma 5.1]{GangboMcCann1996} and, if the function vanishes at $0$, \cite[Theorem 3.25]{Santambrogio2015}. For the distance it may be moved, and the optimal plan is in general not unique; \cref{rem:common} concerns $a_\eta$ and $T_\eta$, and not the plan.

\emph{The hypothesis \cref{eq:Hcommon} is strictly weaker than \cref{eq:H}.} Let $X=\R^2$ with the Euclidean distance, let $p:=(0,0)$ and $q:=(10,0)$, and let $B(z,r)$ be the closed ball of centre $z$ and radius $r$. Let $\mu$ be the sum of $\frac14(\delta_p+\delta_q)$ and of two measures of mass $\frac14$, proportional to the Lebesgue measure on $B(p,1)$ and on $B(q,2)\setminus B(q,1)$. Let $\nu$ be the sum of $\frac14(\delta_p+\delta_q)$ and of two measures of mass $\frac14$, proportional to the Lebesgue measure on $B(p,2)\setminus B(p,1)$ and on $B(q,1)$. We set $\tau(p):=p$, $\tau(q):=q$ and, for every unit vector $e$,
\begin{equation*}
    \tau(p+re):=p+\sqrt{1+3r^2}\,e\quad(0<r\le1),\qquad\tau(q+re):=q+\sqrt{(r^2-1)/3}\,e\quad(1<r\le2).
\end{equation*}
We have $\tau_\#\mu=\nu$. Indeed $\tau$ preserves the directions from $p$ and from $q$. For $0<r\le1$ it maps $\{0<|x-p|\le r\}$ onto $\{1<|x-p|\le\sqrt{1+3r^2}\}$, and the measures of these two sets, with respect to $\mu$ and to $\nu$, respectively, are both equal to $\frac14r^2$. For $1<r\le2$ it maps $\{1<|x-q|\le r\}$ onto $\{0<|x-q|\le\sqrt{(r^2-1)/3}\}$, and the two measures are both equal to $\frac1{12}(r^2-1)$. If we intersect these sets with a sector of vertex $p$ or $q$, with a fixed first side, the two measures are multiplied by the same factor. The images obtained in this way are stable under finite intersections, and they generate the Borel sets of $B(p,2)\setminus B(p,1)$ and of $B(q,1)\setminus\{q\}$. The function
\begin{equation*}
    u(x):=\max\{0,2-|x-p|\}-\max\{0,2-|x-q|\}
\end{equation*}
is $1$-Lipschitz. Indeed both terms are, and they vanish outside $B(p,2)$ and $B(q,2)$, respectively. If one of the two terms vanishes both at $x$ and at $y$, then $|u(x)-u(y)|\le|x-y|$. Otherwise one of the two points belongs to $B(p,2)$ and the other to $B(q,2)$, and $|u(x)-u(y)|\le4<6\le|x-y|$. On $B(p,1)$ the map $\tau$ moves the points $x\ne p$ away from $p$, along half-lines on which $u=2-|x-p|$ as long as $|x-p|\le2$. On $B(q,2)\setminus B(q,1)$ it moves them towards $q$, along segments on which $u=|x-q|-2$. Hence $u(x)-u(\tau(x))=|x-\tau(x)|$ for $\mu$-a.e.\ $x$, and
\begin{equation*}
    W_1\le\int|x-\tau(x)|\,d\mu(x)=\int u\,d(\mu-\nu)\le W_1,
\end{equation*}
where the last inequality follows by integrating $u(x)-u(y)\le|x-y|$ with respect to an optimal plan. Therefore $\gamma:=(\mathrm{id}\times\tau)_\#\mu$ is an optimal plan and $u$ is a Kantorovich potential.

Let now $v$ be any Kantorovich potential, and let the arrows and the targets be those of $v$. By \cref{lem:potential} and \cref{R1}, $x\to y$ for every $(x,y)\in\spt\gamma$. This set is closed, and it contains the points $(x,\tau(x))$ with $0<|x-p|\le1$ or $1<|x-q|\le2$, because the restriction of $\tau$ to each of these two sets is continuous and $\mu$ charges all the neighbourhoods of their points. Letting $r\to0$ and $r\to1$ in the two formulas for $\tau$, we find $p\to p+e$ and $q+e\to q$ for every unit vector $e$. The targets $p+e$ and $p-e$ of $p$ are not aligned, since their distance is $2$ and both have distance $1$ from $p$; hence $p\in A_+(v)$, and in the same way $q\in A_+(-v)=A_-(v)$. Therefore $\mu(A_+(v))\ge\frac14$ and $\nu(A_-(v))\ge\frac14$, and \cref{eq:H} does not hold for $v$.

On the other hand $(\mu-\nu)^+$ and $(\nu-\mu)^+$ are absolutely continuous, because the atoms cancel, and $A_+(v)$ and $A_-(v)$ are Lebesgue negligible. Indeed, let $v$ be differentiable at $x$, let $y\ne x$ be a target of $x$, and let $e:=(y-x)/|y-x|$. By \cref{R3}, $v(x+se)=v(x)-s$ for $0\le s\le|y-x|$, so that $\nabla v(x)\cdot e=-1$, and since $|\nabla v(x)|\le1$ we get $e=-\nabla v(x)$. Thus the targets of $x$ belong to a half-line starting from $x$, they are aligned, and $x\notin A_+(v)$. By Rademacher's theorem $A_+(v)$ is negligible, and the same holds for $A_-(v)=A_+(-v)$. Hence \cref{eq:Hcommon} holds for $v$, with both alternatives.
\end{proof}

\subsection{The Monge--Kantorovich system}

In $\R^n$, with the Euclidean distance, let the vector measures be considered on a compact convex domain $\Omega$ containing $\spt\mu\cup\spt\nu$, and let $\diver w=\mu-\nu$ mean that $\int\nabla\varphi\cdot dw=\int\varphi\,d(\nu-\mu)$ for every $\varphi\in C^1(\Omega)$. Then the solutions of the Beckmann problem are the measures $w=-a\nabla u$ with $\diver w=\mu-\nu$, where $u$ is a Kantorovich potential and $a$ is a non-negative finite measure on $\Omega$ such that $u$ is differentiable and $|\nabla u|=1$ at $a$-a.e.\ point. That every solution has this form follows from \cite[Theorem 4.13 and Lemma 3.6]{Santambrogio2015}. Indeed, let $w$ be a solution and let $u$ be any Kantorovich potential. By the first of these results there is an optimal plan $\gamma$ such that
\begin{equation*}
    \int\Psi\cdot dw=\int\int_0^1\Psi((1-t)x+ty)\cdot(y-x)\,dt\,d\gamma(x,y)
\end{equation*}
for every continuous $\Psi:\Omega\to\R^n$. By \cref{lem:potential}, $u(x)-u(y)=|x-y|$ for $\gamma$-a.e.\ $(x,y)$, and if in addition $x\ne y$, then by the second result $u$ is differentiable at the points $z=(1-t)x+ty$ with $0<t<1$, and $\nabla u(z)=(x-y)/|x-y|$. Hence $w=-a\nabla u$, where $a$ is the transport density of $\gamma$, that is, $\int\varphi\,da=\int\int_0^1\varphi((1-t)x+ty)\,|x-y|\,dt\,d\gamma(x,y)$.

The converse follows by regularising $u$; with the tangential gradient of $u$ with respect to $a$ in place of $\nabla u$ it is contained in \cite[Theorem 5.1]{Ambrosio2003}. Let $u$ be a Kantorovich potential, let $a$ and $w=-a\nabla u$ satisfy the conditions above, let $\rho\ge0$ be a smooth function on $\R^n$ with support in the unit ball and integral $1$, and let $u_\eps(x):=\int u(x-\eps y)\rho(y)\,dy$. These functions are smooth and $1$-Lipschitz, and they converge to $u$ uniformly as $\eps\to0$. If $u$ is differentiable at $x$, then, since the integral of $\nabla\rho$ is $0$ and $u$ is $1$-Lipschitz, by dominated convergence
\begin{equation*}
    \nabla u_\eps(x)=\int\frac{u(x-\eps y)-u(x)}\eps\,\nabla\rho(y)\,dy\to-\int(\nabla u(x)\cdot y)\,\nabla\rho(y)\,dy=\nabla u(x).
\end{equation*}
Therefore, using $u_\eps$ in the definition of $\diver w=\mu-\nu$ and letting $\eps\to0$,
\begin{equation*}
    |w|(\Omega)=\int|\nabla u|^2\,da=-\int\nabla u\cdot dw=\int u\,d(\mu-\nu)=W_1,
\end{equation*}
which is the minimum of the problem by \cite[Theorem 4.6]{Santambrogio2015}. Hence $w$ is a solution.

In $\Hn$ the vector transport densities associated with the optimal plans are written in the same way by means of the horizontal gradient, see \cite[Proposition 4.2]{CircelliClop2025}. For currents no gradient is needed: the relation between $T$ and $u$ is expressed by $T(\cdot,u)=-\|T\|$, that is, by \cref{eq:MKsystem}.

\begin{proposition}\label{prop:MKsystem}
Let $T$ be a metric $1$-current with $\partial T=\nu-\mu$.
\begin{enumerate}[label=(\roman*), ref=(\roman*)]
    \item\label{mk1} If $T$ is a solution of \cref{eq:BP}, then for every Kantorovich potential $u$
    \begin{equation}\label{eq:MKsystem}
        T(f,u)=-\int f\,d\|T\|\qquad\text{for all }f\in\Lip_b(X).
    \end{equation}
    \item\label{mk2} Conversely, if \cref{eq:MKsystem} holds for some $1$-Lipschitz function $u$, then $T$ is a solution of \cref{eq:BP} and $u$ is a Kantorovich potential.
\end{enumerate}
\end{proposition}

\begin{proof}
Let $u$ be $1$-Lipschitz and let $u_N:=\max\{-N,\min\{u,N\}\}$ for $N\in\N$. Then $u_N\to u$ pointwise and $\Lip(u_N)\le1$, so that $T(1,u_N)\to T(1,u)$ by \cref{C2}. The function $u$ is bounded on the compact set $\spt\mu\cup\spt\nu$. If $N$ is large, $u_N=u$ on this set, and since $u_N\in\Lip_b(X)$ we get $T(1,u_N)=\int u\,d(\nu-\mu)$ by \cref{eq:boundary}. Therefore
\begin{equation}\label{eq:T1u}
    T(1,u)=-\int u\,d(\mu-\nu).
\end{equation}

\ref{mk1} By \cref{eq:T1u} and \cref{prop:value}, $T(1,u)=-W_1=-\Mass(T)$. Let $f\in\Lip_b(X)$ with $0\le f\le1$. By \cref{eq:mass}, $T(f,u)\ge-\int f\,d\|T\|$ and $T(1-f,u)\ge-\int(1-f)\,d\|T\|$. The sum of the left-hand sides is $T(1,u)=-\|T\|(X)$, which is the sum of the right-hand sides and is finite. Hence both inequalities are equalities. Every function in $\Lip_b(X)$ is a linear combination of $1$ and of a function in $\Lip_b(X)$ with values in $[0,1]$: if $f$ is not constant, then $(f-\inf f)/(\sup f-\inf f)$ is such a function. Since both sides of \cref{eq:MKsystem} are linear in $f$, \cref{eq:MKsystem} follows.

\ref{mk2} Taking $f=1$ in \cref{eq:MKsystem} and using \cref{eq:T1u} we get $\Mass(T)=\int u\,d(\mu-\nu)$. Since $u$ is $1$-Lipschitz, the right-hand side is at most $W_1$, as one sees by integrating $u(x)-u(y)\le d(x,y)$ with respect to an optimal plan, while $\Mass(T)\ge W_1$ by \cref{prop:value}. Hence $\Mass(T)=W_1=\int u\,d(\mu-\nu)$, that is, $T$ is a solution of \cref{eq:BP} and $u$ is a Kantorovich potential.
\end{proof}

In $\R^n$ statements of this type are contained in \cite[Sections 3 and 4]{BouchitteButtazzo2001} and \cite[Theorem 5.1]{Ambrosio2003}. In the latter \cref{eq:MKsystem} is replaced by $w=-a\nabla_au$ and $|\nabla_au|=1$ $a$-a.e., where $\nabla_au$ is the tangential gradient of $u$ with respect to the measure $a$. On complete connected sub-Riemannian manifolds, every solution among the horizontal vector measures which has a density with respect to a smooth positive measure satisfies $w=-|w|\nabla_Hu$ almost everywhere for every Kantorovich potential $u$, where $\nabla_Hu$ is the horizontal gradient, see the recent preprint \cite[Theorem A(3)]{BerryU10}.

If \cref{eq:H} holds for at least one Kantorovich potential, \cref{thm:main} and \cref{prop:MKsystem} show that the system consisting of $\partial T=\nu-\mu$ and \cref{eq:MKsystem}, in the unknowns $T$ and $u$, where $T$ is a metric $1$-current and $u$ is a $1$-Lipschitz function on $X$, determines $T$ uniquely. The function $u$ is in general not unique, even up to additive constants: if $X=\R$, $\mu=\delta_0$ and $\nu=\delta_1$, one can take $u(x)=-x$ and $u(x)=-\min\{\max\{x,0\},1\}$. In this example \cref{eq:H} holds, because $A_+(u)=\emptyset$ if $u(x)=-x$.

\subsection{The Lagrangian formulation}

We consider the problem
\begin{equation}\label{eq:LP}
    \min\Bigl\{\int\ell(\theta)\,dQ(\theta): Q\in\Prob(C([0,1];X)),\ (e_0)_\#Q=\mu,\ (e_1)_\#Q=\nu\Bigr\}.
\end{equation}
Here $e_t(\theta):=\theta(t)$ for $\theta\in C([0,1];X)$, and the integral is well defined, with values in $[0,\infty]$, because $\ell$ is lower semicontinuous. The measures $Q$ which satisfy the constraints are called \emph{admissible}.

In $\Hn$ this formulation is studied in \cite[Theorem 4.7]{CircelliClop2025}, where it is also observed, after the proof, that the theorem does not depend on the ambient space and holds in Polish metric spaces, for measures with finite first moment. For geodesic spaces the value of the minimum and the characterisation of the solutions in \cref{prop:lagrangian} are therefore already contained in that theorem and in this observation; here we add the relation with $\G(\mu,\nu)$ and with the currents. If the space is not geodesic, the minimum in \cref{eq:LP} may be different from $W_1$: in $[0,1]$ with the distance $|x-y|^{1/2}$, a space considered in \cite[Remark A.3]{PaoliniStepanov2012}, every non-constant continuous curve has infinite length. Indeed, a curve which joins two points $x$ and $y$ passes at increasing times through the points which divide the interval between them into $k$ equal parts, so that its length is at least $k(|x-y|/k)^{1/2}=(k|x-y|)^{1/2}$ for every $k\in\N$.

The comparison between the length of the curves and the cost of the plan, on which the proof is based, is also in \cite[Appendix A]{PaoliniStepanov2012}, together with the equality, in complete separable geodesic spaces, between $W_1$ and the minimum of $\int\ell\,dQ$ among the measures with the given marginals on the Lipschitz curves, considered up to reparametrisation. On manifolds with a Finsler semidistance the problem for measures on Lipschitz paths is considered in \cite[Section 3.1]{Pratelli2005}, where it is shown that its infimum is that of the Kantorovich problem and that the minimisers are concentrated on geodesics. Let $G\subset C([0,1];X)$ and $R$ be as in \cref{lem:R}.

\begin{proposition}\label{prop:lagrangian}
The minimum in \cref{eq:LP} is attained and equals $W_1$. An admissible $Q$ is a solution if and only if $(e_0,e_1)_\#Q\in\Pi_1(\mu,\nu)$ and $\ell(\theta)=d(\theta(0),\theta(1))$ for $Q$-a.e.\ $\theta$. In this case $R_\#Q\in\G(\mu,\nu)$, and if \cref{eq:H} holds for at least one Kantorovich potential, then $T_{R_\#Q}$ is the unique solution of \cref{eq:BP}.
\end{proposition}

\begin{proof}
If $Q$ is admissible, then
\begin{equation*}
    \int\ell(\theta)\,dQ(\theta)\ge\int d(\theta(0),\theta(1))\,dQ(\theta)\ge W_1,
\end{equation*}
because $\ell(\theta)\ge d(\theta(0),\theta(1))$ for every $\theta$, and $(e_0,e_1)_\#Q\in\Pi(\mu,\nu)$. The second integral is finite, since $d$ is bounded on $\spt\mu\times\spt\nu$, where $(e_0,e_1)_\#Q$ is concentrated. Hence the first inequality is an equality if and only if $\ell(\theta)=d(\theta(0),\theta(1))$ for $Q$-a.e.\ $\theta$, and the second one if and only if $(e_0,e_1)_\#Q\in\Pi_1(\mu,\nu)$. Thus equality holds in both places if and only if $Q$ satisfies the two conditions in the statement. The elements of $\G(\mu,\nu)$, which is not empty, are admissible if we regard them as measures on $C([0,1];X)$ concentrated on the closed subset $\Geo(X)$, and they satisfy the two conditions. Therefore the minimum is attained and equals $W_1$, and the solutions are the admissible $Q$ for which equality holds in both places.

If $Q$ is a solution, it is concentrated on the closed set $G$, on which $R$ is defined and continuous. Hence $R_\#Q$ is a probability measure on $\Geo(X)$, and $R_\#Q\in\G(\mu,\nu)$ because $(e_0,e_1)_\#Q\in\Pi_1(\mu,\nu)$ and $R$ does not change the end-points. The last statement is \cref{thm:main}\cref{it:unique}, applied with $\eta=R_\#Q$.
\end{proof}

\section{The hypothesis on the branching set}\label{sec:hypothesis}

\subsection{Spaces with the measure contraction property}\label{sec:hypMCP}

Let $\m$ be a Radon measure on $X$ with $\spt\m=X$. We refer to \cite[Section 2A, Definitions 2.1 and 2.2]{CavallettiMondino2020} for the definitions of \emph{essentially non-branching} metric measure space, a notion introduced by Rajala and Sturm \cite{RajalaSturm2014}, and of the \emph{measure contraction property} $\MCP(K,N)$, with $K\in\R$ and $1<N<\infty$. The latter was introduced independently by Ohta \cite{Ohta2007} and by Sturm \cite{Sturm2006b}, and we use the formulation of Ohta reported there, where the distortion coefficient in \cite[formula (2-5)]{CavallettiMondino2020} has to be raised to the power $N$: in this way one obtains the coefficient of \cite[Definition 2.1, formula (2.1)]{Ohta2007}. The exponent agrees with formula (2-6) of \cite{CavallettiMondino2020}, which is part of a condition equivalent to $\MCP(K,N)$ in essentially non-branching spaces. We say that $\mu$ is absolutely continuous if $\mu\ll\m$.

\begin{corollary}\label{cor:MCP}
Let $(X,d,\m)$ be essentially non-branching and satisfy $\MCP(K,N)$ for some $K\in\R$ and $1<N<\infty$. If $\mu\ll\m$ or $\nu\ll\m$, then \cref{eq:H} holds for every Kantorovich potential, and the conclusions of \cref{thm:main} hold.
\end{corollary}

\begin{proof}
By \cite[Lemma 3.5]{CavallettiMondino2020}, for every $1$-Lipschitz function $u$ the set $\mathcal T_u\cap(A_+(u)\cup A_-(u))$ is $\m$-negligible. Here we use that the two sets considered there are $A_+(u)$ and $A_-(u)$, see \cref{rem:sameA} and the lines which follow it, where we have also seen that both are contained in $\mathcal T_u$. Hence $\m(A_+(u))=\m(A_-(u))=0$. Therefore $\mu(A_+(u))=0$ if $\mu\ll\m$, and $\nu(A_-(u))=0$ if $\nu\ll\m$, so that \cref{eq:H} holds for every Kantorovich potential $u$. Since a Kantorovich potential exists by \cref{lem:potential}, \cref{thm:main} applies.
\end{proof}

On complete connected non-branching sub-Riemannian manifolds, endowed with a smooth positive measure, which satisfy $\MCP(K,N)$ with $K\le0$, if $\mu$ is absolutely continuous, the independence of the transport density and of the corresponding vector measure from the optimal plan is in the recent preprint \cite[Theorems 4.1 and 6.7 and Remark 6.9(a)]{BerryU1}, and the uniqueness of the solution of the Beckmann problem among the horizontal vector measures is, for $K=0$, in \cite[Corollary B]{BerryU10}. The uniqueness of the transport density in essentially non-branching spaces which satisfy $\MCP(0,N)$, for two absolutely continuous measures, is discussed in \cite[Remark 6.9(b)]{BerryU1}.

Examples of spaces which satisfy the assumptions of \cref{cor:MCP} are listed in \cite[Remark 1.4]{CavallettiMondino2020}. Among them there are the finite-dimensional $\mathsf{RCD}(K,N)$ spaces, and in particular the complete connected Riemannian manifolds with Ricci curvature bounded from below, endowed with the Riemannian volume; the complete finite-dimensional Alexandrov spaces with curvature bounded from below, endowed with the Hausdorff measure of the same dimension (see also \cite[Proposition 2.8]{Ohta2007}); and the Heisenberg groups $\Hn$, endowed with the sub-Riemannian distance and the Lebesgue measure, which satisfy $\MCP(0,2n+3)$ but no curvature-dimension condition $\mathsf{CD}(K,N)$, see \cite[Main Theorem]{Juillet2009}.

The measure contraction property is not necessary for the conclusion. For instance, let $X=\R$ with the Euclidean distance, and let $\m=e^{-x^2}\Leb^1$. Let $u$ be a $1$-Lipschitz function on $\R$ and let $x\in A_+(u)$. Two targets of $x$ which are not aligned are different from $x$, and they do not lie on the same side of $x$; hence $x$ has two targets $y_1<x<y_2$, and by \cref{R3} $u(z)=u(x)-|z-x|$ for every $z\in[y_1,y_2]$. Thus there is an open interval with rational end-points in which $x$ is the only maximum point of $u$. Since there are only countably many such intervals, $A_+(u)$ is at most countable, and so is $A_-(u)=A_+(-u)$. In particular both sets are $\m$-negligible, and the conclusions of \cref{cor:MCP} hold if $\mu\ll\m$ or $\nu\ll\m$, with the same proof. However, $\MCP(K,N)$ fails for every $K\in\R$ and $1<N<\infty$. Indeed the distortion coefficients are non-decreasing in $K$, so that it is enough to consider $K<0$. Let $\lambda:=\sqrt{-K/(N-1)}$. If $\MCP(K,N)$ held, then by \cite[Lemma 2.13]{CavallettiMondino2020} the inequality (2-9) there would hold for a density which coincides $\Leb^1$-a.e.\ with $e^{-x^2}$, and hence, by continuity, for $e^{-x^2}$ itself. This inequality is \cref{eq:MCPdensity} below, with $\R$ and $e^{-x^2}$ in place of $I_\alpha$ and $h_\alpha$. With $x_0=0$, $x_1=R$ and $t=\frac12$ this means that, for every $R>0$,
\begin{equation*}
    e^{-R^2/4}\ge\Bigl(\frac{\sinh(\lambda R/2)}{\sinh(\lambda R)}\Bigr)^{N-1}=\bigl(2\cosh(\lambda R/2)\bigr)^{-(N-1)}\ge2^{-(N-1)}e^{-(N-1)\lambda R/2},
\end{equation*}
which is false if $R$ is large. More generally, on complete ideal sub-Riemannian manifolds, with no assumption on the curvature, the sets $A_\pm(u)$ have volume zero for every $1$-Lipschitz function $u$, see \cite[Lemma 6.1(b), Theorem 6.2 and Corollary 6.3]{Berry1} (preprint).

\subsection{A covering lemma}

In $\R^n$ and in $\Hn$ the set $A_+(u)$ is small in a stronger sense, which allows us to consider measures that are not absolutely continuous. A \emph{Lipschitz graph} in $\R^m$, $m\ge1$, is a set of the form $\{y+\phi(y)e: y\in e^\perp\}$, where $e\in\R^m$ is a unit vector and $\phi:e^\perp\to\R$ is a Lipschitz function with respect to the Euclidean distance. If $m=1$, then $e^\perp=\{0\}$, and the Lipschitz graphs are the points. A Lipschitz graph is a closed set, because it consists of the points $x\in\R^m$ such that $x\cdot e=\phi(x-(x\cdot e)e)$. It is the image of $e^\perp$ under the Lipschitz map $y\mapsto y+\phi(y)e$; therefore it is $\sigma$-finite with respect to the Hausdorff measure of dimension $m-1$, and hence it is Lebesgue negligible.

The next lemma isolates the argument which is used by Berry for sub-Riemannian distances, in particular on step-two manifolds, see \cite[Theorem 4.1 and Lemma 4.3]{Berry4} (preprint); there the function is $1$-Lipschitz for the sub-Riemannian distance, and the error term may be linear in some directions, modulo which the two slopes are then compared. As observed in \cite[Remark 4.4]{Berry4}, when the error is quadratic, adding the two inequalities is the classical argument for the singular set of a convex or semiconvex function, see the proof of \cite[Proposition 2.2]{AlbertiAmbrosioCannarsa1992}; here $u$ is an arbitrary function, and the inequalities are required only at the points of $A$. For convex functions the covering of the singular set is proved, in a more precise form and with a different argument, in \cite[Theorem 1]{Zajicek1979}; for the rectifiability of the singular set of semiconvex functions see \cite[Theorem 4.1]{AlbertiAmbrosioCannarsa1992}.

\begin{lemma}\label{lem:cone}
Let $u:\R^m\to\R$ be a function, and let $A$ be the set of the points $x\in\R^m$ for which there are two different vectors $p_1,p_2\in\R^m$ and two numbers $C,r>0$ such that
\begin{equation}\label{eq:twoslopes}
    u(x+h)\le u(x)+p_i\cdot h+C|h|^2\qquad\text{for all }|h|<r\text{ and }i=1,2.
\end{equation}
Then $A$ is contained in a countable union of Lipschitz graphs.
\end{lemma}

The lemma can also be deduced from a theorem of Zaj{\'\i}{\v{c}}ek on monotone operators, \cite[Theorem 1]{Zajicek1978a}. For $k\in\N$ and an open ball of radius $1/(2k)$, consider the multivalued map which sends a point $x$ of the ball to the vectors $2kx-p$, where $p$ is such that $u(x+h)\le u(x)+p\cdot h+k|h|^2$ for all $|h|<1/k$. This map is monotone, as one sees by adding the inequalities at two points of the ball. For every $k$ the space $\R^m$ is covered by countably many of these balls, and if $k$ is large, depending on $x\in A$, the maps corresponding to the balls which contain $x$ have more than one value at $x$. If $u$ is Lipschitz with respect to the Euclidean distance, the lemma also follows from \cite[Lemma 2]{Zajicek1983}. We give a direct proof.

\begin{proof}
For $k\in\N$ and $q_1,q_2\in\mathbb{Q}^m$ with $q:=q_1-q_2\ne0$, let $E=E(k,q_1,q_2)$ be the set of the $x\in A$ for which \cref{eq:twoslopes} holds with $C=k$, $r=1/k$ and two vectors $p_i=p_i(x)$ such that $|p_i(x)-q_i|\le|q|/8$ for $i=1,2$. There are only countably many such sets, and they cover $A$. Indeed, let $x\in A$, and let $p_1,p_2,C,r$ be as in the statement. If $k\ge\max\{C,1/r\}$, then \cref{eq:twoslopes} holds also with $k$ and $1/k$ in place of $C$ and $r$. Since $\mathbb{Q}^m$ is dense, there are $q_1,q_2\in\mathbb{Q}^m$ such that $|p_i-q_i|\le|p_1-p_2|/16$ for $i=1,2$. Then $|q|\ge\frac78|p_1-p_2|>0$, and hence $|p_i-q_i|\le\frac1{14}|q|\le|q|/8$, so that $x\in E(k,q_1,q_2)$.

Let $\delta:=\min\{1/k,|q|/(8k)\}$, and let $x$ and $x+h$ be two points of $E$ with $|h|<\delta$. We use \cref{eq:twoslopes} at the point $x$ with $i=1$ and increment $h$, and at the point $x+h$ with $i=2$ and increment $-h$; this is possible because $|h|<1/k$. Adding the two inequalities, the values of $u$ cancel. Since
\begin{equation*}
    p_1(x)-p_2(x+h)=q+\bigl(p_1(x)-q_1\bigr)-\bigl(p_2(x+h)-q_2\bigr)
\end{equation*}
and $2k|h|\le|q|/4$, we get
\begin{equation*}
    0\le\bigl(p_1(x)-p_2(x+h)\bigr)\cdot h+2k|h|^2\le q\cdot h+\frac{|q|}4|h|+\frac{|q|}4|h|,
\end{equation*}
that is, $-q\cdot h\le\frac12|q||h|$. Exchanging the two points we also get $q\cdot h\le\frac12|q||h|$. Thus, setting $e:=q/|q|$ and denoting by $P$ the orthogonal projection on $e^\perp$, we have $|e\cdot h|\le\frac12|h|$. Since $|h|^2=(e\cdot h)^2+|Ph|^2$, it follows that $|e\cdot h|\le\frac1{\sqrt3}|Ph|$. Two points of an open ball of radius $\delta/2$ have distance less than $\delta$. Hence, if the intersection of $E$ with such a ball is not empty, then $P$ is injective on it, and it is the graph over a subset of $e^\perp$ of a function with Lipschitz constant $1/\sqrt3$. Such a function has a Lipschitz extension to $e^\perp$. Since $\R^m$ is covered by countably many open balls of radius $\delta/2$, the proof is complete.
\end{proof}

\subsection{Euclidean spaces}

\begin{proposition}\label{prop:Rn}
Let $u:\R^n\to\R$ be $1$-Lipschitz with respect to the Euclidean distance. Then $A_+(u)$ and $A_-(u)$ are contained in countable unions of Lipschitz graphs.
\end{proposition}

The proposition is essentially known. It is contained in \cite[Theorem 4.1]{Berry4} (preprint), applied to $\R^n$ with the Euclidean metric. If $u$ is the distance from a non-empty closed set $K$, then $A_+(u)$ is the set of the points which have more than one nearest point in $K$, and coverings of this set were proved by Erd\H{o}s \cite[Theorem 1]{Erdos1946}, with surfaces of finite measure of dimension $n-1$, and by Zaj{\'\i}{\v{c}}ek \cite[Theorem 1]{Zajicek1978b}, with Lipschitz graphs; a simpler proof is given in \cite[Theorem 1]{Zajicek1983}. It is based on a covering lemma for Lipschitz functions, \cite[Lemma 2]{Zajicek1983}, which is attributed there essentially to Konjagin. The proposition can also be deduced from that lemma: if the $j$-th coordinates of the vectors $p_1$ and $p_2$ in the proof below are different, then the sum of the upper directional derivatives of $u$ at $x$ along the $j$-th coordinate vector and along its opposite is negative. That $A_+(u)$ is Lebesgue negligible also follows from \cite[Corollary 3.8]{Santambrogio2015}, applied to the restrictions of $u$ to closed balls. We give a short direct proof, which follows the scheme of \cite{Berry4}; the one for the Heisenberg group is modelled on it.

\begin{proof}
Since $-u$ is $1$-Lipschitz and $A_-(u)=A_+(-u)$, it is enough to consider $A_+(u)$. Let $x\in A_+(u)$, and let $y_1,y_2$ be two targets of $x$ which are not aligned. Both are different from $x$, see \cref{rem:sameA}, and hence $r:=\min\{|x-y_1|,|x-y_2|\}$ is positive. The point $z_i:=x+r\frac{y_i-x}{|y_i-x|}$ belongs to the segment from $x$ to $y_i$. Hence it is a target of $x$ by \cref{R3}, that is, $u(x)=u(z_i)+r$. Moreover $z_1\ne z_2$: otherwise $y_1$ and $y_2$ would belong to the same half-line starting from $x$ and would be aligned. Let $p_i:=(x-z_i)/r$, so that $p_1\ne p_2$ and $|p_i|=1$. For every $h\in\R^n$
\begin{equation*}
    |x+h-z_i|^2=|rp_i+h|^2=r^2+2r\,p_i\cdot h+|h|^2.
\end{equation*}
For $a\ge0$ we have $\sqrt a\le r+\frac{a-r^2}{2r}$, because the right-hand side minus the left-hand side is $\frac{(\sqrt a-r)^2}{2r}$. Therefore, for every $h\in\R^n$,
\begin{equation*}
    u(x+h)\le u(z_i)+|x+h-z_i|\le u(z_i)+r+p_i\cdot h+\frac{|h|^2}{2r}=u(x)+p_i\cdot h+\frac{|h|^2}{2r}.
\end{equation*}
Hence \cref{eq:twoslopes} holds at $x$ with $C=1/(2r)$ and with any radius, and $x$ belongs to the set $A$ of \cref{lem:cone} with $m=n$.
\end{proof}

\begin{corollary}\label{cor:Rn}
Let $X=\R^n$ with the Euclidean distance. If $\mu(E)=0$ for every Lipschitz graph $E$, or $\nu(E)=0$ for every Lipschitz graph $E$, then \cref{eq:H} holds for every Kantorovich potential, and the conclusions of \cref{thm:main} hold.
\end{corollary}

\begin{proof}
Let $u$ be a Kantorovich potential. It is $1$-Lipschitz on $\R^n$, and the sets $A_+(u)$ and $A_-(u)$ are Borel by \cref{lem:borel}. By \cref{prop:Rn} there are Lipschitz graphs $E_j$ and $E_j'$, $j\in\N$, such that $A_+(u)\subset\bigcup_jE_j$ and $A_-(u)\subset\bigcup_jE_j'$. If $\mu$ vanishes on every Lipschitz graph, then $\mu(A_+(u))\le\sum_j\mu(E_j)=0$; if $\nu$ does, then $\nu(A_-(u))\le\sum_j\nu(E_j')=0$. In both cases \cref{eq:H} holds for $u$. Since a Kantorovich potential exists by \cref{lem:potential}, \cref{thm:main} applies.
\end{proof}

If $n=1$, the hypothesis means that $\mu$ or $\nu$ has no atoms. In general the hypothesis on $\mu$ is satisfied if $\mu$ does not charge the Borel sets which are $\sigma$-finite with respect to the Hausdorff measure $\mathcal H^{n-1}$ of dimension $n-1$, because every Lipschitz graph is a set of this type; the same holds for $\nu$. In particular it is satisfied if $\mu\ll\Leb^n$, but also by some singular measures. For instance, let $\mu$ be the product of a probability measure without atoms on $[0,1]$ and of $\Leb^{n-1}\res[0,1]^{n-1}$ (if $n=1$, let $\mu$ be the first factor). If the first factor is singular, as the Cantor measure is, then $\mu$ is singular. Let $B$ be a Borel set which is $\sigma$-finite with respect to $\mathcal H^{n-1}$. The sections $B\cap(\{t\}\times\R^{n-1})$, $t\in\R$, are pairwise disjoint, so that at most countably many of them have positive $\mathcal H^{n-1}$ measure. Since the first factor has no atoms, $\mu(B)=0$ by Fubini's theorem.

Hypotheses of this type are well known for strictly convex costs. Let the cost be a strictly convex function of $x-y$, which is of class $C^{1,1}_{\mathrm{loc}}$ and satisfies suitable conditions at infinity. If $\mu$ vanishes on the Borel sets which can be covered by countably many Lipschitz submanifolds of dimension $n-1$, then there is a unique optimal plan, and it is induced by a map, see \cite[Theorem 1.2]{GangboMcCann1996}. See also \cite[Section 8]{AmbrosioPratelli2003}, where the existence of an optimal map is recalled for measures which vanish on the Borel sets of finite $\mathcal H^{n-1}$ measure, and \cite[Section 1.3.1]{Santambrogio2015} for the quadratic cost. For the Euclidean distance, conditions of this type do not imply the existence of an optimal map, already in $\R^2$, see \cite[Theorem 8.1]{AmbrosioPratelli2003} and \cite[Section 3.1.4]{Santambrogio2015}; \cref{cor:Rn} concerns the transport current, and not the optimal plans. For vector measures in $\R^n$ the corollary can also be obtained by the argument of \cite[Theorems 4.13 and 4.14 and Corollary 4.15]{Santambrogio2015}. The last two results are stated for $\mu\ll\Leb^n$, but an inspection of the proof shows that it is enough that the set of the points which belong to more than one transport ray is $\mu$-negligible, and by \cref{prop:Rn} this is true if $\mu$ vanishes on every Lipschitz graph. If $\nu$ does, one exchanges the two measures.

\subsection{The Heisenberg group}\label{sec:hypHn}

Let $n\ge1$. The Heisenberg group $\Hn$ is $\R^{2n+1}$ with the group law
\begin{equation*}
    x\cdot y=\Bigl(x_1+y_1,\dots,x_{2n}+y_{2n},\,x_{2n+1}+y_{2n+1}+\frac12\sum_{j=1}^n(x_jy_{n+j}-x_{n+j}y_j)\Bigr).
\end{equation*}
The horizontal bundle $H\Hn$ is spanned by the left-invariant vector fields
\begin{equation}\label{eq:Xj}
    X_j=\partial_{x_j}-\frac{x_{n+j}}2\partial_{x_{2n+1}},\qquad X_{n+j}=\partial_{x_{n+j}}+\frac{x_j}2\partial_{x_{2n+1}},\qquad j=1,\dots,n,
\end{equation}
and $|\cdot|_H$ is the norm on the fibres which makes them orthonormal. An absolutely continuous curve $\sigma$ in $\R^{2n+1}$ is \emph{horizontal} if $\dot\sigma(t)\in H_{\sigma(t)}\Hn$ for a.e.\ $t$; its length is $\ell_H(\sigma):=\int_0^1|\dot\sigma(t)|_H\,dt$, and $d$ denotes the corresponding sub-Riemannian distance.

The distance $d$ is left-invariant. By \cref{eq:Xj}, a curve $\sigma$ is horizontal if and only if $\dot\sigma_{2n+1}=\frac12\sum_{j=1}^n(\sigma_j\dot\sigma_{n+j}-\sigma_{n+j}\dot\sigma_j)$ almost everywhere, and then $|\dot\sigma|_H=|(\dot\sigma_1,\dots,\dot\sigma_{2n})|$. Hence, if $\sigma$ is a horizontal curve from $0$ to $x$, then $|(x_1,\dots,x_{2n})|\le\ell_H(\sigma)$ and $|x_{2n+1}|\le\frac14\ell_H(\sigma)^2$. Conversely $d(0,x)\le|(x_1,\dots,x_{2n})|+2\sqrt{\pi|x_{2n+1}|}$, as one sees by following first the segment from $0$ to $(x_1,\dots,x_{2n},0)$, which is horizontal, and then the left translate by this point of a horizontal curve from $0$ to $(0,\dots,0,x_{2n+1})$ whose projection on $\R^{2n}$ is a circle of area $|x_{2n+1}|$. Hence $d$ induces the Euclidean topology and its closed balls are compact, and by the Ascoli--Arzel\`a theorem any two points are joined by a geodesic, which is the limit of a minimising sequence of horizontal curves with constant speed. Thus the space $(\Hn,d)$ is proper and geodesic, see also \cite[Section 2.1]{CircelliClop2025} and \cite[Section 3.2]{DePascaleRigot2011}.

We denote by $L:=\{x: x_1=\dots=x_{2n}=0\}$ the centre of $\Hn$, and we use the following facts.
\begin{enumerate}[label=(H\arabic*), ref=(H\arabic*)]
    \item\label{H1} $(\Hn,d)$ is non-branching: two geodesics, defined on two intervals of $\R$ and parametrised with constant speed, which coincide on a non-trivial interval coincide on the intersection of their intervals of definition, see \cite[Proposition 3.3]{DePascaleRigot2011}. If $x\ne y$ and $x^{-1}\cdot y\in L$, there are infinitely many geodesics from $x$ to $y$, see \cite[Theorem 2.1]{CircelliClop2025} and \cite[Theorem 3.2]{DePascaleRigot2011}.
    \item\label{H2} For $y\in\Hn$ the function $d_y:=d(\cdot,y)$ is of class $C^\infty$ in the Euclidean sense on $\Hn\setminus(y\cdot L)$, see \cite[Lemma 3.4]{CircelliClop2025} and \cite[Lemma 3.4]{DePascaleRigot2011}.
    \item\label{H3} If $x\notin(y\cdot L)\cup(y'\cdot L)$, $d(x,y)=d(x,y')$ and the Euclidean gradients of $d_y$ and $d_{y'}$ at $x$ coincide, then $y=y'$, see \cite[Lemma 3.4(ii)]{DePascaleRigot2011}.
\end{enumerate}
The coordinates used in \cite{DePascaleRigot2011} differ from ours by a linear change of variables, which does not affect these statements. Indeed the map $(x_1,\dots,x_{2n+1})\mapsto(x_1,\dots,x_{2n},-4x_{2n+1})$ is an isomorphism onto the group considered there, and it maps the fields \cref{eq:Xj} to the horizontal fields used there. There the distance is defined by means of horizontal curves of class $C^1$; this gives the same value, because by the formulas of \cite[Theorem 2.1]{CircelliClop2025} the geodesics are smooth. Hence the map is an isometry, it maps $y\cdot L$ to the corresponding set, and the Euclidean gradients of the distance functions are transformed by a fixed invertible matrix.

The reason for \cref{H2,H3} is the following. If $x^{-1}\cdot y\notin L$, the geodesic from $x$ to $y$ is unique, and it is determined by the components $\chi\in\R^{2n}\setminus\{0\}$ of its initial velocity with respect to the fields $X_j$ and by the angle $\theta\in(-2\pi,2\pi)$, counted in each plane $(x_j,x_{n+j})$ from the $x_j$-axis towards the $x_{n+j}$-axis, by which its projection on $\R^{2n}$ turns, see \cite[Theorem 2.1]{CircelliClop2025}. The map which associates with $(\chi,\theta)$ the end-point of the geodesic from $0$ is a $C^\infty$ diffeomorphism onto $\Hn\setminus L$; a detailed proof is in \cite[Proposition 1.7]{Juillet2009}, in the coordinates of \cite{DePascaleRigot2011}. Since $d(x,y)=|\chi|$ and $d$ is left-invariant, this gives \cref{H2}. By the formulas in the proof of \cite[Lemma 3.4]{DePascaleRigot2011}, applied to the geodesic from $y$ to $x$, which is the previous one run backwards, we have $X_jd_y(x)=-\chi_j/|\chi|$ for $j=1,\dots,2n$, and $\partial_{x_{2n+1}}d_y(x)=-\theta/|\chi|$. Hence the distance and the gradient determine $\chi$ and $\theta$, and therefore $y$.

\begin{proposition}\label{prop:Hn}
Let $u:\Hn\to\R$ be $1$-Lipschitz with respect to $d$. Then $A_+(u)$ and $A_-(u)$ are contained in countable unions of Lipschitz graphs of $\R^{2n+1}$.
\end{proposition}

The proposition is contained in \cite[Theorem 4.1]{Berry4} (preprint), which holds on every complete connected sub-Riemannian manifold and concerns the points from which two transport rays start that do not coincide on the common part of their domains and have no Goh adjoint, that is, no abnormal lift which annihilates the horizontal fields and their brackets. If $x\in A_+(u)$, the geodesics from $x$ to two targets which are not aligned, parametrised by arc length, do not coincide on the common part of their domains. In $\Hn$ the horizontal fields and their brackets span the tangent space at every point, hence no ray has a Goh adjoint, see \cite[Lemma 2.1]{Berry4}. The proof below follows the scheme of \cite{Berry4}, with \cref{H2,H3} in place of the analysis of the end-point map. Since that paper is a preprint, and in $\Hn$ the proof is short, we give it in full. That $A_+(u)$ and $A_-(u)$ are Lebesgue negligible also follows from the proof of \cref{cor:MCP}.

That $A_+(u)$ and $A_-(u)$ are contained in countable unions of locally Lipschitz hypersurfaces can also be deduced from results of Figalli and Rifford, although it is not stated there: for every non-empty compact set $K\subset\Hn$ the function $x\mapsto\min_{y\in K}(u(y)+d(x,y))$ is locally semiconcave on $\Hn\setminus K$, it coincides with $u$ at the points which have a target in $K$, and it is not differentiable at the points of $\Hn\setminus K$ which have two targets in $K$ that are not aligned, see \cite[Propositions 4.1 and 5.5, Theorems 5.9 and A.4]{FigalliRifford2010}. Here it is enough to let $K$ vary among the non-empty sets of the form $\{y\in\Hn: d(y,0)\le k,\ d(y,q)\ge1/k\}$ with $k\in\N$ and $q\in\mathbb{Q}^{2n+1}$, which are countably many: given two targets of $x$ different from $x$, if $k$ is large and $d(x,q)<1/k$, then this set contains the two targets and does not contain $x$.

\begin{proof}
Since $-u$ is $1$-Lipschitz and $A_-(u)=A_+(-u)$, it is enough to consider $A_+(u)$. Let $x\in A_+(u)$, and let $y_1,y_2$ be two targets of $x$ which are not aligned. Both are different from $x$, see \cref{rem:sameA}, and hence $r_1:=\min\{d(x,y_1),d(x,y_2)\}$ is positive. In this proof the geodesics are parametrised by arc length. Let $\sigma_i:[0,d(x,y_i)]\to\Hn$ be a geodesic from $x$ to $y_i$, and let $z_i(r):=\sigma_i(r)$ for $0<r\le r_1$. By \cref{R3} this point is a target of $x$, that is, $u(x)=u(z_i(r))+r$. We recall that a curve parametrised by arc length is a geodesic if its length is the distance of its end-points, see the lines which precede \cref{lem:R}.

First, $z_1(r_1)\ne z_2(r_1)$. Indeed one of these points is an end-point, say $z_1(r_1)=y_1$. If it coincided with $z_2(r_1)$, then $y_1\to y_2$ by \cref{R3}, and $y_1,y_2$ would be aligned by \cref{R4}. Then also $z_1(r)\ne z_2(r)$ for every $0<r<r_1$. Indeed, if these points coincided for some $r$, the curve which follows $\sigma_1$ on $[0,r]$ and $\sigma_2$ on $[r,d(x,y_2)]$ would have length $d(x,y_2)$, and hence it would be a geodesic. It coincides with $\sigma_2$ on $[r,d(x,y_2)]$, which is a non-trivial interval because $r<r_1$, and by \cref{H1} it coincides with $\sigma_2$. Thus $\sigma_1$ and $\sigma_2$ coincide on $[0,r]$, and by \cref{H1} on $[0,r_1]$, which contradicts $z_1(r_1)\ne z_2(r_1)$.

We fix $r\in(0,r_1)$ and write $z_i:=z_i(r)$. Then $x^{-1}\cdot z_i\notin L$. Otherwise, since $z_i\ne x$, by \cref{H1} there would be a geodesic from $x$ to $z_i$ different from the restriction of $\sigma_i$ to $[0,r]$. Followed by the arc of $\sigma_i$ from $z_i$ to $y_i$, which is not trivial, it would be a geodesic from $x$ to $y_i$ different from $\sigma_i$, which coincides with $\sigma_i$ on a non-trivial interval, in contradiction with \cref{H1}. Since $L$ is a subgroup, it follows that $x\notin z_i\cdot L$. The sets $z_1\cdot L$ and $z_2\cdot L$ are closed, hence there is $r_0>0$ such that the closed Euclidean ball of centre $x$ and radius $r_0$ does not meet them, and by \cref{H2} the functions $d_{z_1}$ and $d_{z_2}$ are smooth in a neighbourhood of this ball. Let $p_i$ be the Euclidean gradient of $d_{z_i}$ at $x$. By Taylor's formula there is $C>0$ such that, for $|h|<r_0$ and $i=1,2$,
\begin{equation*}
    u(x+h)\le u(z_i)+d_{z_i}(x+h)\le u(z_i)+d(x,z_i)+p_i\cdot h+C|h|^2=u(x)+p_i\cdot h+C|h|^2.
\end{equation*}
Since $x\notin(z_1\cdot L)\cup(z_2\cdot L)$, $d(x,z_1)=d(x,z_2)=r$ and $z_1\ne z_2$, by \cref{H3} we have $p_1\ne p_2$. Hence \cref{eq:twoslopes} holds at $x$ with $r_0$ in place of $r$, and $x$ belongs to the set $A$ of \cref{lem:cone} with $m=2n+1$. We recall that in \cref{lem:cone} no regularity of $u$ is required; in general $u$ is not Lipschitz with respect to the Euclidean distance.
\end{proof}

\begin{corollary}\label{cor:Hn}
Let $X=\Hn$. If $\mu(E)=0$ for every Lipschitz graph $E$ of $\R^{2n+1}$, or $\nu(E)=0$ for every Lipschitz graph $E$ of $\R^{2n+1}$, then \cref{eq:H} holds for every Kantorovich potential, and the conclusions of \cref{thm:main} hold. This is the case if $\mu\ll\Leb^{2n+1}$ or $\nu\ll\Leb^{2n+1}$.
\end{corollary}

\begin{proof}
The space $(\Hn,d)$ is proper and geodesic. Since $d$ induces the Euclidean topology, the Borel sets and the compact sets are the same for $d$ and for the Euclidean distance; in particular Lipschitz graphs of $\R^{2n+1}$, which are closed, are Borel sets of $\Hn$. Let $u$ be a Kantorovich potential. The sets $A_+(u)$ and $A_-(u)$ are Borel by \cref{lem:borel}, and by \cref{prop:Hn} there are Lipschitz graphs $E_j$ and $E_j'$ of $\R^{2n+1}$, $j\in\N$, such that $A_+(u)\subset\bigcup_jE_j$ and $A_-(u)\subset\bigcup_jE_j'$. If $\mu$ vanishes on every Lipschitz graph, then $\mu(A_+(u))\le\sum_j\mu(E_j)=0$; if $\nu$ does, then $\nu(A_-(u))\le\sum_j\nu(E_j')=0$. In both cases \cref{eq:H} holds for $u$. Since a Kantorovich potential exists by \cref{lem:potential}, \cref{thm:main} applies. Finally, Lipschitz graphs are $\Leb^{2n+1}$-negligible. Hence the hypothesis on $\mu$ is satisfied if $\mu\ll\Leb^{2n+1}$, and the one on $\nu$ is satisfied if $\nu\ll\Leb^{2n+1}$.
\end{proof}

If $\mu\ll\Leb^{2n+1}$ or $\nu\ll\Leb^{2n+1}$, the conclusion is also contained in \cref{cor:MCP}, because $\Hn$ with the Lebesgue measure is non-branching by \cref{H1} and satisfies $\MCP(0,2n+3)$, see \cite[Main Theorem]{Juillet2009}. The proof given here does not use the measure contraction property, and the hypothesis is satisfied also by some singular measures, for instance by those described after \cref{cor:Rn}, with $2n+1$ in place of $n$.

Hypotheses of this type are known also in sub-Riemannian geometry, for the cost $d^2$. In $\Hn$, if $\mu$ vanishes on the Borel sets which are contained in a countable union of locally Lipschitz hypersurfaces, then there is a unique optimal transport map from $\mu$ to $\nu$ for this cost, up to $\mu$-negligible sets, see \cite[Theorems 3.3 and A.4 and Proposition 4.1]{FigalliRifford2010}. These results apply because the horizontal distribution of $\Hn$ is fat: if $Y$ is a smooth horizontal vector field and $Y(x)\ne0$, then the vectors $X_j(x)$ and $[Y,X_j](x)$, $j=1,\dots,2n$, span $\R^{2n+1}$. For the cost $d$, if $\mu\ll\Leb^{2n+1}$, it is known that every optimal plan is concentrated on the pairs of points which are joined by a unique geodesic, see \cite[Lemma 4.1]{DePascaleRigot2011}; the same holds if $\nu\ll\Leb^{2n+1}$, see \cite[Lemma 2.3]{CircelliClop2025} and \cite[Proposition 2.2]{CircelliCitti2026}. Hence in both cases the transport density of a given optimal plan does not depend on the choice of the geodesics, see \cite[Section 4.1]{CircelliClop2025} and \cite[Section 3]{CircelliCitti2026}. It does not depend on the optimal plan either, see the preprint \cite[Corollary 4.2(a)]{BerryU1} if $\mu\ll\Leb^{2n+1}$; the case $\nu\ll\Leb^{2n+1}$ follows by exchanging the two measures.

\subsection{Examples}\label{sec:examples}

The first example is taken from \cite[Examples 1.5 and 5.1, and p.~40]{Ambrosio2003}, where it shows that the transport density need not be unique when neither of the two measures is absolutely continuous. Here it shows that some hypothesis is needed in \cref{thm:main}.

\begin{example}\label{ex:square}
Let $X=\R^2$ with the Euclidean distance, and let
\begin{equation*}
    \mu=\tfrac12\bigl(\delta_{(0,0)}+\delta_{(1,1)}\bigr),\qquad\nu=\tfrac12\bigl(\delta_{(1,0)}+\delta_{(0,1)}\bigr).
\end{equation*}
Every point of $\spt\mu$ has distance $1$ from every point of $\spt\nu$, so that all the plans are optimal and $W_1=1$. The plans which move the mass along the two horizontal sides and along the two vertical sides of the square give two solutions of \cref{eq:BP} whose mass measures are concentrated on different sets. Indeed, by \cref{prop:value} both plans give solutions, and by \cref{eq:aeta} the mass measures are $\frac12\mathcal H^1\res([0,1]\times\{0,1\})$ and $\frac12\mathcal H^1\res(\{0,1\}\times[0,1])$, respectively. These two measures are mutually singular, because the horizontal and the vertical sides have only the four vertices in common. By \cref{thm:main}, $\mu(A_+(u))>0$ and $\nu(A_-(u))>0$ for every Kantorovich potential $u$, since otherwise the solution would be unique.

This can also be seen directly. The plan $\mu\otimes\nu$ is optimal and gives mass $\frac14$ to each pair in $\spt\mu\times\spt\nu$. Hence, by \cref{lem:potential}, both points of $\spt\nu$ are targets of both points of $\spt\mu$. They are not aligned, because their distance is $\sqrt2$, while both have distance $1$ from each point of $\spt\mu$. Thus $\mu(A_+(u))=1$. In the same way, with respect to $-u$ both points of $\spt\mu$ are targets of both points of $\spt\nu$, and they are not aligned, so that $\nu(A_-(u))=1$.
\end{example}

Uniqueness can fail also for measures without atoms. In $\R^2$, with the Euclidean distance, let $\mu$ be the uniform probability measure on the two segments $\{\pm(t,t):1\le t\le2\}$, and let $\nu$ be the one on the two segments $\{\pm(t,-t):1\le t\le2\}$. Let $u(x):=\min\{|x_1|,|x_2|\}$ if $x_1x_2\ge0$ and $u(x):=-\min\{|x_1|,|x_2|\}$ if $x_1x_2<0$. This function is $1$-Lipschitz, because it is so on each closed quadrant and it vanishes on the axes: if $x$ and $y$ do not belong to the same closed quadrant, and $x'$ and $y'$ are the first and the last point of the segment from $x$ to $y$ which belong to the axes, then $|u(x)-u(y)|\le|x-x'|+|y'-y|\le|x-y|$. The maps $(x_1,x_2)\mapsto(-x_1,x_2)$ and $(x_1,x_2)\mapsto(x_1,-x_2)$ both transport $\mu$ to $\nu$. If $x=\pm(t,t)\in\spt\mu$ and $y$ is one of the two images of $x$, then $u(x)-u(y)=t-(-t)=2t=|x-y|$. Integrating with respect to $\mu$, we see that the cost of both maps is $\int u\,d(\mu-\nu)$, which is at most $W_1$ because $u$ is $1$-Lipschitz. Hence both maps are optimal, and $u$ is a Kantorovich potential. By \cref{prop:value} the currents $T$ and $T'$ given by the first and by the second map, with the mass moved along segments, are solutions of \cref{eq:BP}. We have $T(f,x_2)=0$ for every $f\in\Lip_b(\R^2)$, because $x_2$ is constant along the horizontal segments. Let now $f(x):=\max\{0,\min\{x_1,1\}\}$. This function is equal to $1$ on the vertical segments from $(t,t)$ to $(t,-t)$, along which $x_2$ decreases by $2t$, and to $0$ on those from $-(t,t)$ to $-(t,-t)$, so that $T'(f,x_2)=-\frac12\int_1^22t\,dt=-\frac32$. Thus \cref{eq:BP} has more than one solution. Multiplying both measures by $\Leb^{n-2}\res[0,1]^{n-2}$ we obtain an example in $\R^n$, $n\ge3$, with the same proof, where $u$, $f$ and the two maps involve only the first two coordinates. These measures are absolutely continuous with respect to the Hausdorff measure of dimension $n-1$ restricted to two hyperplanes. Hence they do not charge the Borel sets which are $\sigma$-finite with respect to the Hausdorff measure of dimension $s$, for every $s<n-1$, because these sets are $\mathcal H^{n-1}$-negligible; in \cref{cor:Rn}, if $n\ge2$, this is not enough.

In the next example both measures are absolutely continuous with respect to the Lebesgue measure. The space is $\R^2$ with the norm $|v|_\infty:=\max\{|v_1|,|v_2|\}$. It is proper, because this norm is equivalent to the Euclidean one, and geodesic, because the segments are geodesics. In this space geodesics branch: for instance, the curves $t\mapsto(2t,0)$ and $t\mapsto(2t,\max\{0,2t-1\})$ are geodesics, since the distance of the points corresponding to $s,t\in[0,1]$ is $2|s-t|$ for both, and they coincide on $[0,\frac12]$ and are different on $(\frac12,1]$.

It was already observed in \cite[p.~37]{Ambrosio2003} that, for the cost $\|x-y\|$ with a norm which is not strictly convex, the ``transport rays'' (the quotation marks are in the original; the transport rays defined in \cref{sec:intro} are curves for every norm) need not be one-dimensional; see also \cite[p.~126]{AmbrosioPratelli2003}, where it is observed that in this case a Kantorovich potential gives, on the points to which an optimal plan sends the mass at a given point, even less information than for a strictly convex norm. In \cite[Section 4.4]{Pratelli2005} it is observed that, if the cost depends only on the horizontal component of the displacement, a homogeneous vertical block can be translated horizontally in many optimal ways, even with intersecting rays. For a norm on $\R^2$ which is not strictly convex, non-uniqueness is known also for the least gradient problem on the unit disc $B$ with some smooth boundary data, see \cite[Proposition 5.6]{Gorny2020}; since the rotation of the gradients by $\pi/2$ maps its minimisers to solutions of the Beckmann problem for vector measures on $\overline B$ and for the rotated norm, see \cite[Theorem 2.2, Remark 2.5 and the lines which follow it]{Gorny2023}, the solutions of the latter problem are not unique either, for some data on $\partial B$ which are absolutely continuous with respect to the length, and hence singular with respect to $\Leb^2$.

\begin{example}\label{ex:linfty}
Let $X=\R^2$ with the distance induced by $|\cdot|_\infty$, and let $\mu$ and $\nu$ be the Lebesgue measure restricted to $[0,1]^2$ and to $[3,4]\times[0,1]$. The function $u(x)=-x_1$ is $1$-Lipschitz and $\int u\,d(\mu-\nu)=3$, while the translation by $(3,0)$ transports $\mu$ to $\nu$ with cost $3$. Hence $3=\int u\,d(\mu-\nu)\le W_1\le3$, that is, $W_1=3$ and $u$ is a Kantorovich potential.

Let $b(t):=\max\{0,\min\{t,1,4-t\}\}$, let $\phi\in C_c^\infty((1,3)\times(0,1))$ be such that $|\partial_1\phi|\le1+\partial_2\phi$, and consider the bounded vector field with compact support
\begin{equation*}
    w_\phi(x):=\bigl(b(x_1),0\bigr)1_{[0,1]}(x_2)+\bigl(\partial_2\phi(x),-\partial_1\phi(x)\bigr).
\end{equation*}
For $f\in\Lip_b(X)$ and $\pi\in\Lip(X)$ we set
\begin{equation*}
    T_\phi(f,\pi):=\int_{\R^2}f\,w_\phi\cdot\nabla\pi\,dx,
\end{equation*}
where $\nabla\pi$ exists almost everywhere by Rademacher's theorem. If $\pi$ is $1$-Lipschitz for $|\cdot|_\infty$, then $|\nabla\pi\cdot v|\le|v|_\infty$ for every $v\in\R^2$ at almost every point, and taking $v=(\pm1,\pm1)$ we get $|\partial_1\pi|+|\partial_2\pi|\le1$ almost everywhere. Hence $|w_\phi\cdot\nabla\pi|\le\Lip(\pi)\,|w_\phi|_\infty$ almost everywhere for every $\pi\in\Lip(X)$, and $T_\phi$ satisfies \cref{eq:mass} with $\lambda=|w_\phi|_\infty\,dx$. The properties \cref{C1,C3} are clear; for the second one, note that $\nabla\pi=0$ on every open set on which $\pi$ is constant. Property \cref{C2} holds because $f\,w_\phi\in L^1(\R^2)$, and $\nabla\pi_k\to\nabla\pi$ weakly* in $L^\infty(\R^2)$ if $\pi_k\to\pi$ pointwise with bounded Lipschitz constants. Indeed the gradients $\nabla\pi_k$ are uniformly bounded, and for $\psi\in C_c^\infty(\R^2)$ and $i=1,2$ we have $\int\psi\,\partial_i\pi_k\,dx=-\int\pi_k\,\partial_i\psi\,dx\to-\int\pi\,\partial_i\psi\,dx=\int\psi\,\partial_i\pi\,dx$ by dominated convergence, since the functions $\pi_k$, which converge at $0$ and have bounded Lipschitz constants, are uniformly bounded on $\spt\psi$; moreover $C_c^\infty(\R^2)$ is dense in $L^1(\R^2)$. Thus $T_\phi$ is a metric $1$-current.

Let $f\in\Lip_b(X)$. Since $f$ is Lipschitz on every line, we can integrate by parts, in the first of the two integrals below only with respect to $x_1$. Using $b'=1$ on $(0,1)$, $b'=-1$ on $(3,4)$ and $b'=0$ elsewhere, and $\partial_1\partial_2\phi=\partial_2\partial_1\phi$, we find
\begin{equation*}
    T_\phi(1,f)=\int_0^1\!\!\int_\R b(x_1)\,\partial_1f\,dx_1\,dx_2+\int(\partial_2\phi\,\partial_1f-\partial_1\phi\,\partial_2f)\,dx=\int f\,d(\nu-\mu).
\end{equation*}
On $(1,3)\times(0,1)$ we have $|w_\phi|_\infty=\max\{1+\partial_2\phi,|\partial_1\phi|\}=1+\partial_2\phi$, while elsewhere $|w_\phi(x)|_\infty=b(x_1)1_{[0,1]}(x_2)$. Moreover $\int\partial_2\phi\,dx=0$, because $\phi$ has compact support. Therefore
\begin{equation*}
    \Mass(T_\phi)\le\int|w_\phi|_\infty\,dx=\int_0^4b(t)\,dt=3=W_1,
\end{equation*}
and $T_\phi$ is a solution of \cref{eq:BP} by \cref{prop:value}.

If $\phi\ne0$, then $\partial_1\phi$ is not identically zero, because $\phi$ has compact support, and the choice $\pi(x)=x_2$ gives $T_\phi(f,\pi)=-\int f\,\partial_1\phi\,dx\ne0=T_0(f,\pi)$ for a suitable $f$, for instance $f=\partial_1\phi$. The same computation with $\phi-\phi'$ in place of $\phi$ shows that $T_\phi\ne T_{\phi'}$ if $\phi'\ne\phi$ is another function as above. Any function of $C_c^\infty((1,3)\times(0,1))$ can be taken as $\phi$, after multiplication by any sufficiently small constant, because its partial derivatives are bounded. Hence \cref{eq:BP} has infinitely many solutions, although $\mu$ and $\nu$ are absolutely continuous with bounded densities. By \cref{thm:main}, $\mu(A_+(u))>0$ and $\nu(A_-(u))>0$ for every Kantorovich potential $u$.

This can also be seen directly. If $x\in\spt\mu$ and $y\in\spt\nu$, then $y_1-x_1\ge2>|x_2-y_2|$, so that $|x-y|_\infty=y_1-x_1$. Hence the cost of every plan $\gamma$ is $\int(y_1-x_1)\,d\gamma(x,y)=3$, and all the plans are optimal. Let $u$ be a Kantorovich potential. By \cref{lem:potential}, applied to $\mu\otimes\nu$, and by continuity, every point of $\spt\nu$ is a target of every point $x\in\spt\mu$. The targets $(3,0)$ and $(3,1)$ are not aligned, because their distance is $1$, while both have distance $3-x_1$ from $x$. Hence $\mu(A_+(u))=1$. In the same way, with respect to $-u$ the points $(0,0)$ and $(0,1)$ are targets of every $y\in\spt\nu$ which are not aligned, because their distance is $1$, while both have distance $y_1$ from $y$. Hence $\nu(A_-(u))=1$.
\end{example}

\begin{remark}\label{rem:mcp02}
In \cref{cor:MCP} the assumption that the space is essentially non-branching cannot be dropped. Indeed $\R^2$ with the distance of \cref{ex:linfty} and the Lebesgue measure $\Leb^2$ satisfies $\MCP(0,2)$, and the measures $\mu$ and $\nu$ of \cref{ex:linfty} are absolutely continuous with respect to $\Leb^2$; however, \cref{eq:H} fails for every Kantorovich potential, and \cref{eq:BP} has infinitely many solutions. In particular, by \cref{cor:MCP} this space is not essentially non-branching.

The property $\MCP(0,2)$ is known: the space satisfies the curvature-dimension condition $\mathsf{CD}(0,2)$, see \cite[p.~45 and Theorem 1.1]{Rajala2016}, where the result is attributed to Cordero-Erausquin, Sturm and Villani, and this condition implies $\MCP(0,2)$ without any assumption on branching, see \cite[Theorem 1.4]{Rajala2012}. It is also known that the space is not essentially non-branching, see \cite[Section 4.2]{Magnabosco2026}. We give a direct proof of $\MCP(0,2)$.

Let $o\in\R^2$, let $A$ be a Borel set with $0<\Leb^2(A)<\infty$ such that $\mu_0:=\Leb^2\res A/\Leb^2(A)$ has finite second moment, and let $\Pi$ be the image of $\mu_0$ under the map which associates with $x$ the segment $t\mapsto(1-t)x+to$. This map is continuous, and segments are geodesics, so that $\Pi\in\Prob(\Geo(\R^2))$. Moreover $(e_0,e_1)_\#\Pi$ is the only plan between $\mu_0$ and $\delta_o$, and hence it is optimal for the cost $d^2$, as the definition requires. For $t<1$ the measure $(e_t)_\#\Pi$ has density $(1-t)^{-2}/\Leb^2(A)$ on the image of $A$ under the homothety of centre $o$ and ratio $1-t$, and it vanishes elsewhere. Hence $(1-t)^2(e_t)_\#\Pi\le\Leb^2/\Leb^2(A)$, which is the inequality required by $\MCP(0,2)$, because for $K=0$ and $N=2$ the distortion coefficient, raised to the power $N$, is $(1-t)^2$; for $t=1$ the left-hand side is zero.
\end{remark}

The hypothesis \cref{eq:H} depends on the potential, as the next example shows. This is why in \cref{thm:main} it is required for at least one Kantorovich potential, and not for all of them.

\begin{example}\label{ex:potential}
Let $X=\R^2$ with the distance induced by $|\cdot|_\infty$, and let $\mu=\delta_{(0,0)}$ and $\nu=\delta_{(1,1)}$, so that $W_1=1$. Both $u_1(x)=-x_1$ and $u_2(x)=-\frac12(x_1+x_2)$ are Kantorovich potentials: they are $1$-Lipschitz, because $|v_1|\le|v|_\infty$ and $\frac12(|v_1|+|v_2|)\le|v|_\infty$ for every $v\in\R^2$, and they are equal to $0$ at $(0,0)$ and to $-1$ at $(1,1)$.

Since $u_1(x)-u_1(x+(s,t))=s$, the targets of $x$ with respect to $u_1$ are the points $x+(s,t)$ with $|t|\le s$. The targets $x+(1,1)$ and $x+(1,-1)$ are not aligned, because their distance is $2$, while both have distance $1$ from $x$. Hence $A_+(u_1)=X$. The targets of $x$ with respect to $-u_1$ are the points $x-(s,t)$ with $|t|\le s$, and in the same way $A_-(u_1)=X$. Therefore $\mu(A_+(u_1))=\nu(A_-(u_1))=1$, and \cref{eq:H} fails for $u_1$.

The targets of $x$ with respect to $u_2$ are the points $x+(s,t)$ with $\frac12(s+t)=\max\{|s|,|t|\}$, that is, with $s=t\ge0$, because $\frac12(s+t)\le\frac12(|s|+|t|)\le\max\{|s|,|t|\}$. Any two of them are aligned. The targets of $x$ with respect to $-u_2$ are the points $x-(s,s)$ with $s\ge0$, and they are aligned too. Hence $A_+(u_2)=A_-(u_2)=\emptyset$, and \cref{eq:H} holds for $u_2$. By \cref{thm:main} the current associated with the segment from $(0,0)$ to $(1,1)$ is the unique solution of \cref{eq:BP}.

This can also be seen directly. There is only one plan between $\mu$ and $\nu$. If $\sigma=(\sigma_1,\sigma_2)$ is a geodesic from $(0,0)$ to $(1,1)$, then $\max\{|\sigma_1(t)|,|\sigma_2(t)|\}=t$ and $\max\{|1-\sigma_1(t)|,|1-\sigma_2(t)|\}=1-t$, and hence $\sigma_1(t)=\sigma_2(t)=t$, so that the segment is the only geodesic. Thus $\G(\mu,\nu)$ has only one element, and the claim follows from \cref{prop:value,prop:representation}.
\end{example}

\begin{example}\label{ex:tripod}
The hypothesis \cref{eq:H} may hold in spaces with branching geodesics. Let $X$ be the tripod, that is, the union of three segments of length $1$ which have a common end-point and are otherwise pairwise disjoint; the distance between two points is the length of the shortest path in $X$ which joins them. This space is compact. If $r$ is the distance of a point $z$ from the shortest path which joins $x$ and $y$, then $d(x,z)+d(z,y)=d(x,y)+2r$, because the shortest paths from $x$ to $z$ and from $z$ to $y$ cover the one from $x$ to $y$ once, and the one from $z$ to it twice. Hence $d(x,z)+d(z,y)=d(x,y)$ if and only if $z$ belongs to the shortest path from $x$ to $y$. It follows that any two points $x,y$ are joined by exactly one geodesic, namely the shortest path with constant speed: if $\sigma$ is a geodesic from $x$ to $y$, then $\sigma(t)$ is the point of the shortest path at distance $t\,d(x,y)$ from $x$.

Let $a,b,c$ be the tips of $X$. The geodesics from $a$ to $b$ and from $a$ to $c$ coincide on $[0,\frac12]$ and are different on $(\frac12,1]$. Let $\mu=\frac12(\delta_a+\delta_b)$ and $\nu=\delta_c$. The only plan between $\mu$ and $\nu$ has cost $2$, so that $W_1=2$. The function $u=d(\cdot,c)$ is $1$-Lipschitz, with $u(a)=u(b)=2$ and $u(c)=0$, and hence it is a Kantorovich potential. A point $y$ is a target of $x$ if and only if $d(x,y)+d(y,c)=d(x,c)$, that is, if and only if $y$ belongs to the geodesic from $x$ to $c$. Any two targets of $x$ are therefore aligned. Hence $A_+(u)=\emptyset$, and \cref{eq:H} holds. On the other hand $a\to c$ and $b\to c$, while $d(a,b)=2$ and $d(a,c)=d(b,c)=2$. Hence $c\in A_-(u)$ and $\nu(A_-(u))=1$, so that only the first condition in \cref{eq:H} is satisfied.
\end{example}

Finally, \cref{eq:H} is not necessary for uniqueness.

\begin{example}\label{ex:star}
Let $X$ be the star with four branches, that is, the union of four segments of length $1$ which have a common end-point $o$ and are otherwise pairwise disjoint. As in the previous example, the distance between two points is the length of the shortest path in $X$ which joins them; the space is compact, and any two points are joined by exactly one geodesic, by the same argument. Let $a,b,c,e$ be the tips of $X$, and let $\mu=\frac12(\delta_a+\delta_b)$ and $\nu=\frac12(\delta_c+\delta_e)$. The distance between two different tips is $2$, so that all the plans are optimal and $W_1=2$. Let $u$ be a Kantorovich potential. The plan $\mu\otimes\nu$ is optimal and gives mass $\frac14$ to each of the pairs $(a,c)$, $(a,e)$, $(b,c)$ and $(b,e)$. Hence, by \cref{lem:potential}, both $c$ and $e$ are targets of $a$ and of $b$. They are not aligned, because $d(c,e)=2$, while $c$ and $e$ have the same distance from $a$ and the same distance from $b$. Hence $a,b\in A_+(u)$. In the same way $c,e\in A_-(u)$, because $d(a,b)=2$, while $a$ and $b$ have the same distance from $c$ and the same distance from $e$. Therefore $\mu(A_+(u))=\nu(A_-(u))=1$, and \cref{eq:H} fails, for every Kantorovich potential $u$.

Nevertheless \cref{eq:BP} has a unique solution. For $f\in\Lip_b(X)$ and $\pi\in\Lip(X)$ let $F:X\to\R$ be the function whose value at the point of a branch at distance $s$ from $o$ is the integral of $f\,\pi'$ over $[0,s]$, where on that branch $f$ and $\pi$ are regarded as functions of the distance from $o$. Then $F(o)=0$, the function $F$ is Lipschitz with constant $\|f\|_\infty\Lip(\pi)$, because the shortest path between two points of different branches passes through $o$, and $F'=f\,\pi'$ almost everywhere on each branch. Every geodesic $\sigma$ of $X$ satisfies $(F\circ\sigma)'=(f\circ\sigma)(\pi\circ\sigma)'$ almost everywhere. This is clear if $\sigma$ is constant. Otherwise $\sigma$ runs through at most two branches, and on each of them the distance of $\sigma(t)$ from $o$ is an affine function of $t$ with non-zero slope. Hence for a.e.\ $t$ the functions $\pi$ and $F$ are differentiable along the branch at the point $\sigma(t)$, with $F'=f\,\pi'$ there, and the claim follows from the chain rule. By \cref{prop:representation} every solution of \cref{eq:BP} is of the form $T_\eta$ with $\eta\in\G(\mu,\nu)$, and, since $F\circ\sigma$ is Lipschitz for every geodesic $\sigma$ and $F$ is bounded,
\begin{equation*}
    T_\eta(f,\pi)=\int\bigl[F(\sigma(1))-F(\sigma(0))\bigr]d\eta(\sigma)=\int F\,d(\nu-\mu)
\end{equation*}
does not depend on $\eta$. Hence there is at most one solution, and there is one by \cref{prop:value}. The proof of the uniqueness does not use the choice of $\mu$ and $\nu$: on this space \cref{eq:BP} has a unique solution for every pair of probability measures.
\end{example}

\section{\texorpdfstring{Applications in spaces with $\MCP(K,N)$}{Applications in spaces with the measure contraction property}}\label{sec:mcp}

In this section $\m$ is a Radon measure on $X$ with $\spt\m=X$, and we assume that
\begin{equation}\label{eq:assMCP}
    (X,d,\m)\text{ is essentially non-branching and satisfies }\MCP(K,N),\ K\in\R,\ 1<N<\infty.
\end{equation}
We collect some applications to absolutely continuous measures. Only the proof of \cref{thm:density} uses \cref{thm:main}; \cref{thm:secondary,lem:contraction,prop:stability} rest on the structure of the rays described in \cref{sec:rays} and on the disintegration recalled below. In the Heisenberg group, in $\R^n$ and on manifolds several of these results are known, in part with other proofs, and we give the references at each statement. The proofs below are short, because the main difficulty is contained in the disintegration theorem of Cavalletti and Mondino, which we now recall.

\subsection{Disintegration along rays}\label{sec:disint}

Let $u$ be a $1$-Lipschitz function, let $A_\pm=A_\pm(u)$, let $\mathcal T_u$ be the transport set of \cref{rem:sameA}, and let $\mathcal T_u^{nb}:=\mathcal T_u\setminus(A_+\cup A_-)$. By \cref{R1}, and since $X$ is proper, $\mathcal T_u$ is a countable union of compact sets, namely of the projections on the first factor of the sets
\begin{equation*}
    \bigl\{(x,y): d(o,x)\le k,\ d(o,y)\le k,\ d(x,y)\ge\tfrac1k,\ x\to y\text{ or }y\to x\bigr\},\qquad k\in\N,
\end{equation*}
where $o\in X$ is fixed. Hence $\mathcal T_u$ is a Borel set, and by \cref{lem:borel} so is $\mathcal T_u^{nb}$. By \cite[Section 3A, Theorem 3.4, Lemma 3.5, formula (3-10) and Theorem 3.6]{CavallettiMondino2020} and, for the inequality \cref{eq:MCPdensity}, by \cite[Lemma 2.13 and formula (2-9)]{CavallettiMondino2020} the following facts hold. In \cref{D2}, \cref{D3} and \cref{D4} we assume that $\m(\mathcal T_u)>0$; otherwise $\mathcal T_u$ is $\m$-negligible, and these three facts are not needed.
\begin{enumerate}[label=(D\arabic*), ref=(D\arabic*)]
    \item\label{D1} $\m(\mathcal T_u\setminus\mathcal T_u^{nb})=0$. On $\mathcal T_u^{nb}$ the relation ``$x\to y$ or $y\to x$'' is an equivalence relation. We denote by $X_\alpha$, $\alpha\in Q$, its classes; the set of indices $Q$ is a suitable subset of $\mathcal T_u^{nb}$ which contains exactly one point of each class.
    \item\label{D2} There are a probability measure $\mathfrak q$ on $Q$ and Radon measures $\m_\alpha$, $\alpha\in Q$, such that $\m_\alpha$ is concentrated on $X_\alpha$ for $\mathfrak q$-a.e.\ $\alpha$ and, for every Borel set $B\subset\mathcal T_u^{nb}$, the function $\alpha\mapsto\m_\alpha(B)$ is $\mathfrak q$-measurable and $\m(B)=\int_Q\m_\alpha(B)\,d\mathfrak q(\alpha)$.
    \item\label{D3} For $\mathfrak q$-a.e.\ $\alpha$ the function $-u$ is an isometry between the closure $\overline X_\alpha$ and a closed interval $I_\alpha\subset\R$, $\overline X_\alpha$ is the set of the points $y$ such that $x\to y$ or $y\to x$ for one, and hence for every, $x\in X_\alpha$, and $X_\alpha$ contains all the points of $\overline X_\alpha$ except at most the end-points.
    \item\label{D4} For $\mathfrak q$-a.e.\ $\alpha$, if we identify $\overline X_\alpha$ with $I_\alpha$ by means of $-u$, then $\m_\alpha=h_\alpha\Leb^1$, where $h_\alpha:I_\alpha\to[0,\infty)$ is a Borel function which satisfies
    \begin{equation}\label{eq:MCPdensity}
        h_\alpha\bigl((1-t)x_0+tx_1\bigr)\ge\sigma^{(1-t)}_{K,N-1}(|x_1-x_0|)^{N-1}\,h_\alpha(x_0)\qquad\text{for all }x_0,x_1\in I_\alpha,\ t\in[0,1].
    \end{equation}
\end{enumerate}
In \cite{CavallettiMondino2020} it is not specified that the isometry in \cref{D3} is $-u$, nor that every point of $X_\alpha$ gives the same set. These two facts follow from \cref{sec:rays}, for every $\alpha\in Q$. For $x\in\mathcal T_u^{nb}$ let $\mathcal R(x)$ be the set of the points $y\in X$ such that $x\to y$ or $y\to x$, and let $y,z\in\mathcal R(x)$. Then $y\to z$ or $z\to y$. If $y\to x\to z$ or $z\to x\to y$, this is \cref{R2}. If $x\to y$ and $x\to z$, the two targets are aligned because $x\notin A_+$, and the claim is \cref{R4}. If $y\to x$ and $z\to x$, we use in the same way that $x\notin A_-$, with $-u$ in place of $u$. In particular the relation in \cref{D1} is transitive. Moreover, if $x$ and $x'$ belong to the same class and $y\in\mathcal R(x)$, then $x'\in\mathcal R(x)$ too, so that $y\in\mathcal R(x')$; hence $\mathcal R(x)=\mathcal R(x')$ by symmetry. Finally $d(y,z)=|u(y)-u(z)|$ for all $y,z\in\mathcal R(x)$, and by \cref{lem:rays}\cref{ray1}, applied to $u$ and to $-u$, the image of $\mathcal R(x)$ under $-u$ is the union of two closed intervals which contain $-u(x)$. Thus $-u$ is an isometry between $\mathcal R(x)$ and a closed interval.

The distortion coefficients in \cref{eq:MCPdensity} are defined as follows, for $s\in[0,1]$ and $\theta\ge0$. If $K=0$ or $\theta=0$, then $\sigma^{(s)}_{K,N-1}(\theta)=s$. If $K\ne0$ and $\theta>0$, let $\lambda:=\sqrt{|K|/(N-1)}$; then
\begin{equation*}
    \sigma^{(s)}_{K,N-1}(\theta)=
    \begin{cases}
        \dfrac{\sinh(s\theta\lambda)}{\sinh(\theta\lambda)}&\text{if }K<0,\\[2ex]
        \dfrac{\sin(s\theta\lambda)}{\sin(\theta\lambda)}&\text{if }K>0\text{ and }\theta\lambda<\pi,\\[2ex]
        +\infty&\text{if }K>0\text{ and }\theta\lambda\ge\pi.
    \end{cases}
\end{equation*}
In \cref{eq:MCPdensity} we use the convention $0\cdot\infty=0$. If $K\ge0$ or $\theta=0$, then $\sigma^{(s)}_{K,N-1}(\theta)\ge s$, with equality for $K=0$, because the sine is concave on $[0,\pi]$ and vanishes at $0$. For $K<0$ the estimate that we need is \cite[Remark 2.3]{CavallettiMondino2017}, with $N-1$ in place of $N$. Its proof is short. The function $r\mapsto(1-e^{-2r})/(2r)=\int_0^1e^{-2rv}\,dv$ is decreasing on $(0,\infty)$; hence for $a>0$ and $s\in(0,1]$
\begin{equation*}
    \frac{\sinh(sa)}{\sinh(a)}=e^{-(1-s)a}\,\frac{1-e^{-2sa}}{1-e^{-2a}}\ge s\,e^{-(1-s)a}.
\end{equation*}
We set $K^-:=\max\{-K,0\}$ and
\begin{equation*}
    \Lambda:=\sqrt{(N-1)K^-}.
\end{equation*}
If $K<0$, then $(N-1)\lambda=\Lambda$, and for $\theta>0$ we can take $a=\theta\lambda$ and $s=1-t$ in the previous estimate; if $K\ge0$ or $\theta=0$, then $\theta\Lambda=0$. Therefore in all cases, for $t\in[0,1)$ and $\theta\ge0$,
\begin{equation}\label{eq:sigmabound}
    \sigma^{(1-t)}_{K,N-1}(\theta)^{N-1}\ge(1-t)^{N-1}e^{-t\theta\Lambda}.
\end{equation}

\subsection{The secondary variational problem}\label{sec:secondary}

In general there are many optimal plans. A natural way to select one is to minimise a strictly convex function of the distance among them. We consider the problem
\begin{equation}\label{eq:secondary}
    \min_{\gamma\in\Pi_1(\mu,\nu)}\int d(x,y)^2\,d\gamma(x,y),
\end{equation}
and we denote by $\Pi_2(\mu,\nu)$ the set of its solutions. It is not empty. Indeed all the plans are concentrated on the compact set $\spt\mu\times\spt\nu$, on which $d$ is continuous and bounded. Hence $\Pi(\mu,\nu)$ is compact for the weak convergence, and $\int d\,d\gamma$ and $\int d^2\,d\gamma$ depend continuously on $\gamma\in\Pi(\mu,\nu)$. The set $\Pi_1(\mu,\nu)$ of the minimum points of the first integral is therefore compact and not empty, and the second integral has a minimum on it. A plan $\gamma$ is \emph{induced by a map} if $\gamma=(\mathrm{id}\times T)_\#\mu$ for some Borel map $T:X\to X$.

In $\R^n$, for $\mu$ absolutely continuous and for a class of regular and uniformly convex norms, it was proved in \cite[Theorem 7.2]{AmbrosioPratelli2003} that the secondary problem has a unique solution, and that this solution is induced by a map. On compact manifolds with a Finsler distance, and in particular on compact Riemannian manifolds, the same is proved in \cite[Theorem 3]{BernardBuffoni2006} for $\mu$ absolutely continuous. For the Euclidean norm on $\R^n$ see also \cite[Theorem 3.18]{Santambrogio2015}, where the map is moreover non-decreasing on every transport ray. For two absolutely continuous measures and for uniformly convex and smooth norms, the uniqueness of the optimal map which is monotone along the rays is proved in \cite[Theorem 1.2]{FeldmanMcCann2002a}. On complete connected Riemannian manifolds, for $\mu$ absolutely continuous, it is proved in \cite[Theorem 1.1]{Figalli2007} that the functional $\int\sqrt{1+d^2}\,d\gamma$ has a unique minimiser among the optimal plans, and that this minimiser is induced by a map, while the uniqueness of the monotone optimal map is extended to this setting in \cite[Theorem 28]{FeldmanMcCann2002b}, again for two absolutely continuous measures. In the Heisenberg group the solutions of the secondary problem are monotone along the rays, see \cite[Lemma 4.3]{DePascaleRigot2011}. If $\mu$ is absolutely continuous, some of them are induced by maps, see \cite[Theorem 8.1]{DePascaleRigot2011}. In $\Hn$, with $\m=\Leb^{2n+1}$, \cref{thm:secondary} is also stated in the manuscript \cite[Theorem 1.1]{CircelliHn} by the author of the present paper.

On complete connected sub-Riemannian manifolds endowed with a smooth positive measure, which include the complete connected Riemannian ones, and for $\mu$ absolutely continuous, the recent preprint \cite[Corollary 4.3]{BerryU1} considers the secondary problem with $\varphi(d)$ in place of $d^2$, where $\varphi:\R\to\R$ is any strictly convex function. It is assumed there that one Kantorovich potential satisfies (NE) and (RU) of \cref{rem:rays}, that the conditional measures on its rays of every finite absolutely continuous measure are absolutely continuous with respect to the arclength, and that the exceptional set is empty or $\nu$ charges neither the ends nor the interior points which belong to the exceptional set. Then there is exactly one solution, and it is induced by a map which is monotone along the rays. These hypotheses are satisfied for every $\nu$, for instance, on complete Riemannian manifolds and in $\Hn$, which are ideal structures, see \cite[Section 2]{Berry1} and \cite[Section 2 and Corollary 4.2(a)]{BerryU1}, and, by \cite[Theorem 6.7 and Remark 6.9(a)]{BerryU1}, on complete non-branching sub-Riemannian manifolds which satisfy $\MCP(K,N)$ with $K\le0$. By \cite[Remark 6.9(b)]{BerryU1} they are satisfied also in essentially non-branching spaces which satisfy $\MCP(0,N)$, if both $\mu$ and $\nu$ are absolutely continuous.

In non-branching spaces with the measure contraction property the existence of optimal maps, obtained by gluing monotone maps on the rays, is in \cite[Theorem 6.2 and Corollary 9.6]{BianchiniCavalletti2013}, and in $\mathsf{RCD}^*(K,N)$ spaces in \cite[Theorem 7.3]{Cavalletti2014}.

\begin{theorem}\label{thm:secondary}
Assume \cref{eq:assMCP}. If $\mu\ll\m$ or $\nu\ll\m$, then the problem \cref{eq:secondary} has a unique solution. If $\mu\ll\m$, this solution is induced by a map.
\end{theorem}

\begin{proof}
We follow \cite{AmbrosioPratelli2003}: the cost $\beta$ below is the one of Remark 7.1 there, the monotonicity on a single ray and the countability of the points with more than one image are the one-dimensional arguments in the proof of Theorem 5.2, and the uniqueness is deduced as in the proof of Theorem 7.2. The scheme of Steps 1--3, in which the points with more than one image are countable on every ray and hence negligible, is the one of \cite[Section 5]{BernardBuffoni2006} and \cite[Section 3]{Figalli2007}; here the disintegration along the rays replaces their use of Fubini's theorem. In the Heisenberg group the cost $\beta$ and the monotonicity are already in the proof of \cite[Lemma 4.3]{DePascaleRigot2011}.

\emph{Step 1: monotonicity.} Let $u$ be a Kantorovich potential, which exists by \cref{lem:potential}, and let $\gamma\in\Pi_2(\mu,\nu)$. Let $\beta(x,y):=d(x,y)^2$ if $x\to y$, and $\beta(x,y):=+\infty$ otherwise. By \cref{R1} the sets $\{\beta\le c\}$, $c\in\R$, are closed, that is, $\beta$ is lower semicontinuous. If $\gamma'\in\Pi(\mu,\nu)$ and $\int\beta\,d\gamma'<\infty$, then $x\to y$ for $\gamma'$-a.e.\ $(x,y)$, and $\gamma'\in\Pi_1(\mu,\nu)$ by \cref{lem:potential}. Conversely, by the same lemma, $\int\beta\,d\gamma'=\int d^2\,d\gamma'<\infty$ for every $\gamma'\in\Pi_1(\mu,\nu)$. Hence $\gamma$ minimises $\int\beta\,d\gamma'$ among all $\gamma'\in\Pi(\mu,\nu)$, and the minimum is finite. Since $X$ is proper, it is locally compact and separable. We can therefore apply the necessity part of \cite[Theorem 3.2]{AmbrosioPratelli2003}, which holds for lower semicontinuous costs with values in $[0,+\infty]$: $\gamma$ is concentrated on a $\beta$-cyclically monotone Borel set. We intersect this set with the closed set $(\spt\mu\times\spt\nu)\cap\{(x,y):x\to y\}$, on which $\gamma$ is concentrated by \cref{lem:potential}. By inner regularity there are compact subsets $\Gamma_1\subset\Gamma_2\subset\dots$ of the intersection such that the set $\Gamma:=\bigcup_j\Gamma_j$ satisfies $\gamma(\Gamma)=1$. By the cyclical monotonicity for two pairs of points,
\begin{equation}\label{eq:Gamma}
    \Gamma\subset(\spt\mu\times\spt\nu)\cap\{(x,y):x\to y\}\quad\text{and}\quad\beta(x,y)+\beta(x',y')\le\beta(x,y')+\beta(x',y)
\end{equation}
for all $(x,y),(x',y')\in\Gamma$. We claim that
\begin{equation}\label{eq:monotone}
    (x,y),(x',y')\in\Gamma,\quad x'\notin A_+,\quad x'\to x,\quad x'\ne x\qquad\Longrightarrow\qquad d(x',y')\le d(x',y).
\end{equation}
By \cref{R2} $y$ is a target of $x'$ and $d(x',y)=r+d(x,y)$, where $r:=d(x',x)>0$. Also $x$ and $y'$ are targets of $x'$, and they are aligned since $x'\notin A_+$. By \cref{R4} either $y'\to x$ or $x\to y'$. In the first case, by \cref{R2}, $d(x',y')\le d(x',x)\le d(x',y)$. In the second case $d(x',y')=r+d(x,y')$ by \cref{R2}, and all the terms in \cref{eq:Gamma} are finite. With $b:=d(x,y)$ and $b':=d(x,y')$ we get
\begin{equation*}
    b^2+(r+b')^2\le b'^2+(r+b)^2,
\end{equation*}
that is, $rb'\le rb$. Since $r>0$ we have $b'\le b$, and \cref{eq:monotone} follows.

\emph{Step 2: the points with more than one image.} Let $P$ be the projection of $\Gamma$ on the first factor and let $M$ be the set of the $x\in P$ such that $\Gamma_x:=\{y:(x,y)\in\Gamma\}$ has at least two elements. Both sets are countable unions of compact sets: $P$ is the union of the projections of the sets $\Gamma_j$, and, since these sets are increasing, $M$ is the union over $j,k\in\N$ of the projections on the first factor of the compact sets $\{(x,y,y'):(x,y),(x,y')\in\Gamma_j,\ d(y,y')\ge\frac1k\}$. If $x\in M$, at least one element of $\Gamma_x$ is a target of $x$ different from $x$. Hence $M\subset\mathcal T_u$.

We show that $M\cap X_\alpha$ is at most countable for every $\alpha\in Q$. Let $x\in M\cap X_\alpha$. Since $x\notin A_+$, two different elements of $\Gamma_x$ have different distances from $x$ by \cref{lem:rays}\cref{ray1}, and hence different values of $-u$. Moreover $\Gamma_x\subset\spt\nu$, so that $u$ is bounded on $\Gamma_x$. Thus $J_x:=(\inf_{\Gamma_x}(-u),\sup_{\Gamma_x}(-u))$ is a non-empty bounded open interval. Let $x'\in M\cap X_\alpha$ be another point. Exchanging $x$ and $x'$ if necessary, we may assume that $x'\to x$; we also have $x'\notin A_+$. The elements of $\Gamma_x$ are targets of $x'$ by \cref{R2}, and so are those of $\Gamma_{x'}$, while $-u(z)=-u(x')+d(x',z)$ for every target $z$ of $x'$. Hence \cref{eq:monotone} gives $\sup_{\Gamma_{x'}}(-u)\le\inf_{\Gamma_x}(-u)$, and the intervals $J_x$ and $J_{x'}$ are disjoint. The claim follows, because a family of pairwise disjoint non-empty open intervals is at most countable.

\emph{Step 3: conclusion if $\mu\ll\m$.} We first show that $\m(M)=0$. By \cref{D1} the set $M\setminus\mathcal T_u^{nb}\subset\mathcal T_u\setminus\mathcal T_u^{nb}$ is $\m$-negligible, and there is nothing else to prove if $\m(\mathcal T_u)=0$. Otherwise, for $\mathfrak q$-a.e.\ $\alpha$ the measure $\m_\alpha$ is concentrated on $X_\alpha$ and has no atoms by \cref{D2,D4}, hence $\m_\alpha(M)=\m_\alpha(M\cap X_\alpha)=0$ by Step 2. The set $M\cap\mathcal T_u^{nb}=M\setminus(A_+\cup A_-)$ is Borel by \cref{lem:borel}. By \cref{D2} we get $\m(M\cap\mathcal T_u^{nb})=0$, and therefore $\m(M)=0$ and $\mu(M)=0$. Moreover $A_+\cup A_-\subset\mathcal T_u$ by \cref{rem:sameA} applied to $u$ and $-u$, so that $A_+\cup A_-=\mathcal T_u\setminus\mathcal T_u^{nb}$ and $\mu(A_+\cup A_-)=0$ by \cref{D1}. Let
\begin{equation}\label{eq:E}
    E:=P\setminus(M\cup A_+\cup A_-),
\end{equation}
and for $x\in E$ let $T(x)$ be the unique element of $\Gamma_x$. The set $E$ is Borel by \cref{lem:borel}, and $\mu(E)=1$, because $\mu(P)\ge\gamma(\Gamma)=1$. The map $T:E\to\spt\nu$ is Borel, because for every closed set $C$ the set $\{x\in E:T(x)\in C\}$ is the intersection of $E$ with the projection of $\Gamma\cap(X\times C)$, which is a countable union of compact sets. We extend $T$ to a Borel map on $X$ which is constant on $X\setminus E$. Since $\gamma(E\times X)=\mu(E)=1$, the plan $\gamma$ is concentrated on $\Gamma\cap(E\times X)$, where $y=T(x)$. Hence $\gamma=(\mathrm{id}\times T)_\#\mu$.

We have proved that every element of $\Pi_2(\mu,\nu)$ is induced by a map. Let $\gamma_1,\gamma_2\in\Pi_2(\mu,\nu)$ be induced by $T_1$ and $T_2$. The set $\Pi_2(\mu,\nu)$ is convex, hence $\gamma_0:=\frac12(\gamma_1+\gamma_2)$ is also induced by a map; in particular it is concentrated on the graph of a Borel map $T_0$. Since $\gamma_i\le2\gamma_0$, both $\gamma_1$ and $\gamma_2$ are concentrated on the same graph. Hence $T_1=T_0=T_2$ $\mu$-a.e., and $\gamma_1=\gamma_2$. Since $\Pi_2(\mu,\nu)$ is not empty, it has exactly one element.

\emph{Step 4: conclusion if $\nu\ll\m$.} The map $(x,y)\mapsto(y,x)$ transforms $\Pi(\mu,\nu)$ into $\Pi(\nu,\mu)$ and preserves the integrals of $d$ and $d^2$. Hence it transforms $\Pi_2(\mu,\nu)$ into $\Pi_2(\nu,\mu)$, which has exactly one element by Step 3 applied to the pair $(\nu,\mu)$.
\end{proof}

If $\mu\ll\m$, the map $T$ obtained in Step 3 is monotone along the rays in the following sense: if $x$ and $x'$ belong to the set $E$ in \cref{eq:E}, which satisfies $\mu(E)=1$, and if $x'\to x$ and $x'\ne x$, then $d(x',T(x'))\le d(x',T(x))$. This is \cref{eq:monotone}, because $x'\notin A_+$ and the pairs $(x,T(x))$ and $(x',T(x'))$ belong to $\Gamma$.

If only $\nu\ll\m$, Steps 3 and 4 of the proof show that the solution of \cref{eq:secondary} is of the form $(T\times\mathrm{id})_\#\nu$ for some Borel map $T:X\to X$, that is, it is induced by a map from $\nu$ to $\mu$. In general it is not induced by a map from $\mu$ to $\nu$, for instance if $\mu$ is a Dirac mass and $\nu\ll\m$ is not a Dirac mass. Indeed, if $\mu=\delta_x$, a plan induced by a map $T$ from $\mu$ to $\nu$ exists only if $\nu=T_\#\delta_x=\delta_{T(x)}$.

The assumption that the space is essentially non-branching cannot be dropped in \cref{thm:secondary}. In \cref{ex:linfty}, where $\mu$ and $\nu$ are absolutely continuous, the maps $x\mapsto(x_1+3,x_2)$ and $x\mapsto(x_1+3,1-x_2)$ transport $\mu$ to $\nu$, and they move every point of $\spt\mu$ by the distance $3=W_1$; hence they induce two different optimal plans, for which $\int d^2\,d\gamma=9$. Since $\int d^2\,d\gamma\ge\bigl(\int d\,d\gamma\bigr)^2=9$ for every $\gamma\in\Pi_1(\mu,\nu)$, both plans are solutions of \cref{eq:secondary}, and the space satisfies $\MCP(0,2)$ by \cref{rem:mcp02}.

\subsection{Absolute continuity and summability of the transport density}\label{sec:density}

Assume \cref{eq:assMCP} and $\mu\ll\m$, let $\gamma$ be the solution of \cref{eq:secondary}, let $u$ be a Kantorovich potential, and let $\Gamma$, $E$ and $T:E\to\spt\nu$ be as in the proof of \cref{thm:secondary}. The set $\Gamma$ is not determined by $\gamma$ and $u$; what follows holds for every choice of it in that proof. We recall that $E$ and $T$ are Borel, that $\mu(E)=1$ and $\gamma=(\mathrm{id}\times T)_\#\mu$, and that $x\notin A_+$ and $x\to T(x)$ for every $x\in E$. By \cref{lem:rays}\cref{ray1,ray2} there is exactly one geodesic from $x\in E$ to $T(x)$, and its point at distance $t\,d(x,T(x))$ from $x$ is $g\bigl(x,t\,d(x,T(x))\bigr)$, for every $t\in[0,1]$. This point is a Borel function of $(t,x)\in[0,1]\times E$, because $T$ is Borel and $g$ is continuous on the set $\mathcal D$ in the proof of \cref{lem:cocycle}, to which the pairs $\bigl(x,t\,d(x,T(x))\bigr)$ belong. We now estimate the image of $\mu$ under these maps, which is well defined because $\mu(E)=1$.

\begin{lemma}\label{lem:contraction}
Assume \cref{eq:assMCP} and $\mu\ll\m$. Let $\gamma$ be the solution of \cref{eq:secondary}, let $u$ be a Kantorovich potential, and let $\Gamma$, $E$ and $T:E\to\spt\nu$ be as in the proof of \cref{thm:secondary}. For $x\in E$ and $t\in[0,1]$ let
\begin{equation*}
    T_t(x):=g\bigl(x,t\,d(x,T(x))\bigr)
\end{equation*}
be the point at distance $t\,d(x,T(x))$ from $x$ on the unique geodesic from $x$ to $T(x)$. Set $\mu_t:=(T_t)_\#\mu$ and
\begin{equation*}
    D:=\max\{d(x,y): x\in\spt\mu,\ y\in\spt\nu\},
\end{equation*}
and recall that $\Lambda=\sqrt{(N-1)\max\{-K,0\}}$. Then for every $t\in[0,1)$
\begin{equation}\label{eq:contraction}
    (T_t)_\#(\m\res E)\le C_t\,\m,\qquad C_t:=(1-t)^{-N}e^{tD\Lambda}.
\end{equation}
In particular $\mu_t\ll\m$. If $\mu$ has a density in $L^p(\m)$ with $1\le p\le\infty$, then so does $\mu_t$, and
\begin{equation}\label{eq:mutLp}
    \|\mu_t\|_{L^p(\m)}\le C_t^{1-1/p}\,\|\mu\|_{L^p(\m)}.
\end{equation}
\end{lemma}

\begin{proof}
\emph{Step 1: reduction to the rays.} Since $T_0(x)=x$ for every $x\in E$ and $C_0=1$, we may assume $t>0$. Let $B\subset X$ be a Borel set, and recall that $\mathcal T_u$ and $\mathcal T_u^{nb}$ are Borel sets, see \cref{sec:disint}. A point $x\in E\setminus\mathcal T_u$ has no target different from $x$, so that $T(x)=x$ and $T_t(x)=x$. Hence
\begin{equation*}
    \m\bigl((E\setminus\mathcal T_u)\cap T_t^{-1}(B)\bigr)\le\m(B\setminus\mathcal T_u).
\end{equation*}
The set $E\cap\mathcal T_u$ is contained in $\mathcal T_u^{nb}$, by \cref{eq:E}. Since $C_t\ge1$ and the sets $B\setminus\mathcal T_u$ and $B\cap\mathcal T_u^{nb}$ are disjoint, \cref{eq:contraction} follows if we show that
\begin{equation*}
    \m\bigl(E\cap\mathcal T_u\cap T_t^{-1}(B)\bigr)\le C_t\,\m(B\cap\mathcal T_u^{nb}).
\end{equation*}
This is trivial if $\m(\mathcal T_u)=0$. Otherwise we apply \cref{D2} to the two sets in this inequality, which are Borel subsets of $\mathcal T_u^{nb}$. Therefore it is enough to prove that for $\mathfrak q$-a.e.\ $\alpha$ the map $T_t$ sends $E_\alpha:=E\cap X_\alpha$ into $X_\alpha$, and that
\begin{equation}\label{eq:contractionalpha}
    \int_{E_\alpha}\psi(T_t(x))\,d\m_\alpha(x)\le C_t\int_{X_\alpha}\psi\,d\m_\alpha\qquad\text{for every Borel function }\psi\ge0;
\end{equation}
we use this inequality with $\psi=1_B$.

\emph{Step 2: the estimate on a ray.} Let $\alpha$ be such that $\m_\alpha$ is concentrated on $X_\alpha$ and \cref{D3,D4} hold, and identify $\overline X_\alpha$ with $I_\alpha$ by means of $-u$, so that $x\to y$ if and only if $x\le y$ for $x,y\in\overline X_\alpha$. By \cref{D3} the sets $X_\alpha$ and $E_\alpha$ are Borel. Let $x\in E_\alpha$. The points $T(x)$ and $T_t(x)$ are targets of $x$, and their distances from $x$ are $d(x,T(x))$ and $t\,d(x,T(x))$. Hence they belong to $\overline X_\alpha$ by \cref{D3}, and we have $T(x)\ge x$ and $T_t(x)=(1-t)x+tT(x)$. If $T(x)=x$, then $T_t(x)=x\in X_\alpha$; if $T(x)\ne x$, then $T_t(x)$ is an interior point of $I_\alpha$, and it belongs to $X_\alpha$ by \cref{D3}.

Let $x'<x$ be two points of $E_\alpha$. Then $x'\to x$, and $T(x)$ is a target of $x'$ by \cref{R2}. Since $x'\notin A_+$ and the pairs $(x,T(x))$ and $(x',T(x'))$ belong to $\Gamma$, \cref{eq:monotone} gives
\begin{equation*}
    T(x')=x'+d(x',T(x'))\le x'+d(x',T(x))=T(x),
\end{equation*}
that is, $T$ is non-decreasing on $E_\alpha$. Hence
\begin{equation*}
    T_t(x)-T_t(x')\ge(1-t)(x-x')\qquad\text{for all }x'\le x\text{ in }E_\alpha.
\end{equation*}
Therefore $T_t$ is injective on $E_\alpha$, and its inverse, which is defined on $T_t(E_\alpha)$, is Lipschitz with constant $(1-t)^{-1}$. If $B\subset I_\alpha$ is a Borel set, this inverse maps $T_t(E_\alpha)\cap B$ onto $E_\alpha\cap T_t^{-1}(B)$. A Lipschitz map with constant $(1-t)^{-1}$ increases the outer Lebesgue measure of a set at most by the factor $(1-t)^{-1}$. It follows that $\Leb^1(E_\alpha\cap T_t^{-1}(B))\le(1-t)^{-1}\Leb^1(B)$, and hence that
\begin{equation*}
    \int_{E_\alpha}F(T_t(x))\,dx\le(1-t)^{-1}\int_{I_\alpha}F\,dx
\end{equation*}
for every Borel function $F\ge0$ on $I_\alpha$. On the other hand, let $x\in E_\alpha$. We have $d(x,T(x))\le D$, because $x\in\spt\mu$ and $T(x)\in\spt\nu$. Hence, by \cref{eq:MCPdensity} with $x_0=x$ and $x_1=T(x)$, and by \cref{eq:sigmabound},
\begin{equation*}
    h_\alpha(x)\le(1-t)^{-(N-1)}e^{tD\Lambda}\,h_\alpha(T_t(x));
\end{equation*}
if the coefficient in \cref{eq:MCPdensity} is $+\infty$, then $h_\alpha(x)=0$, because $h_\alpha$ has finite values. Since $h_\alpha$ is Borel, we can take $F=\psi h_\alpha$, and we obtain
\begin{equation*}
    \int_{E_\alpha}\psi(T_t(x))h_\alpha(x)\,dx\le(1-t)^{-(N-1)}e^{tD\Lambda}\int_{E_\alpha}(\psi h_\alpha)(T_t(x))\,dx\le C_t\int_{I_\alpha}\psi h_\alpha\,dx,
\end{equation*}
which is \cref{eq:contractionalpha}, because $\m_\alpha=h_\alpha\Leb^1$ is concentrated on $X_\alpha$. This proves \cref{eq:contraction}.

\emph{Step 3: the density of $\mu_t$.} Let $\rho$ be the density of $\mu$, and recall that $\mu(E)=1$. If $\m(B)=0$, then $\m(E\cap T_t^{-1}(B))=0$ by \cref{eq:contraction}, and hence $\mu_t(B)=\mu(E\cap T_t^{-1}(B))=0$. This gives $\mu_t\ll\m$. Let $\rho\in L^p(\m)$. If $p=1$, both norms in \cref{eq:mutLp} are equal to $1$. If $p>1$, let $p'$ be the conjugate exponent and let $\psi\ge0$ be a Borel function. By H\"older's inequality and \cref{eq:contraction}
\begin{equation*}
    \int\psi\,d\mu_t=\int_E(\psi\circ T_t)\,\rho\,d\m\le\|\rho\|_{L^p(\m)}\Bigl(\int_E(\psi\circ T_t)^{p'}d\m\Bigr)^{1/p'}\le C_t^{1/p'}\|\rho\|_{L^p(\m)}\|\psi\|_{L^{p'}(\m)}.
\end{equation*}
The measure $\m$ is $\sigma$-finite, because it is finite on the closed balls, which are compact. Since $1/p'=1-1/p$, \cref{eq:mutLp} follows by duality.
\end{proof}

Estimates of this type are known in several cases. In $\R^n$, that is, for $K=0$ and $N=n\ge2$, \cref{eq:mutLp} is contained in the proof of \cite[Theorem 5]{Santambrogio2009}. In $\Hn$, for $\mu$ with a density in $L^p$ and without assumptions on $\nu$, \cref{eq:mutLp} with $K=0$ and $N=2n+3$ is \cite[Proposition 3.4]{CircelliCitti2026}, for one suitable solution of \cref{eq:secondary}. Under the same assumptions on $\mu$ and $\nu$, and for the unique solution of \cref{eq:secondary}, this estimate is also stated, with the same constant, in the manuscript \cite[Proposition 7.3]{CircelliHn} by the author of the present paper. For $p=\infty$, for $\nu$ with finite support and for $\eps>0$, the same estimate in $\Hn$ is proved in \cite[Proposition 5.7]{DePascaleRigot2011} for another interpolation, namely for the image of the minimiser of $\int(d+\eps d^2)\,d\gamma$ in $\Pi(\mu,\nu)$ under the map which sends $(x,y)$ to the point at distance $t\,d(x,y)$ from $x$ on the geodesic from $x$ to $y$. This geodesic is unique for almost every $(x,y)$ with respect to the minimiser. On complete connected non-branching sub-Riemannian manifolds, endowed with a smooth positive measure, which satisfy $\MCP(0,N)$, and in particular in $\Hn$, \cref{eq:mutLp} is contained in the recent preprint \cite[Theorems 6.4 and 6.7, Corollary 6.10]{BerryU1}. Remark 6.9 there discusses the case $K<0$, with constants which are not made explicit in general, and essentially non-branching spaces satisfying $\MCP(0,N)$, if both $\mu$ and $\nu$ are absolutely continuous. For the cost $d^2$, in the spaces which satisfy \cref{eq:assMCP}, the estimate for $p=\infty$ has the same form, with the diameter of $\spt\mu\cup\spt\nu$ in place of $D$, see \cite[Theorem 1.1]{CavallettiMondino2017}. For the distance cost, in essentially non-branching spaces satisfying $\mathsf{CD}(K,N)$ (equivalently, see the introduction of \cite{CavallettiGigliSantarcangelo2021}, the condition $\mathsf{CD}^1(K,N)$ considered there), with $\m(X)=1$ and for absolutely continuous $\mu$ and $\nu$, a related estimate for interpolations constructed along the rays is \cite[(3.10)]{CavallettiGigliSantarcangelo2021}.

We stress that \cref{eq:contraction} concerns the interpolation associated with the solution of the secondary problem. For a general optimal plan, the analogous measure is the image of the plan under the map which sends $(x,y)$ to the point at distance $t\,d(x,y)$ from $x$ on the geodesic from $x$ to $y$, which is unique for almost every $(x,y)$ with respect to the plan, by \cref{lem:potential} and \cref{lem:rays}\cref{ray2}, because $\mu(A_+)=0$. This measure may be singular, even in $\R^n$, as the following example of \cite[Remark 4]{Santambrogio2009} shows, to which we add the verification of the optimality. The map $(x_1,x_2)\mapsto(-x_1,x_2)$ transports the Lebesgue measure $\mu$ on $[-2,-1]\times[0,1]$ to the Lebesgue measure $\nu$ on $[1,2]\times[0,1]$, and it is optimal, because its cost is $3=\int u\,d(\mu-\nu)\le W_1$, where $u(x)=-x_1$ is $1$-Lipschitz; for $t=\frac12$ the image is concentrated on the segment $\{0\}\times[0,1]$. The transport density instead, if one of the measures is absolutely continuous, is the same for all the optimal plans and for all the choices of the geodesics, by \cref{cor:MCP}, and this gives the next result.

\begin{theorem}\label{thm:density}
Assume \cref{eq:assMCP}, let $\eta\in\G(\mu,\nu)$, let $D=\max\{d(x,y): x\in\spt\mu,\ y\in\spt\nu\}$, as in \cref{lem:contraction}, and let $\Lambda$ be as in \cref{sec:disint}. For $1\le p\le\infty$ let $\kappa:=N(1-\frac1p)$ and $\omega:=D\Lambda(1-\frac1p)$.
\begin{enumerate}[label=(\roman*), ref=(\roman*)]
    \item\label{dens1} If $\mu\ll\m$ or $\nu\ll\m$, then $a_\eta\ll\m$.
    \item\label{dens2} If $p<\frac N{N-1}$ and $\mu$ has a density in $L^p(\m)$, then so does $a_\eta$, and
    \begin{equation*}
        \|a_\eta\|_{L^p(\m)}\le\frac{e^{\omega}D}{1-\kappa}\,\|\mu\|_{L^p(\m)}.
    \end{equation*}
    The same holds with $\nu$ in place of $\mu$.
    \item\label{dens3} If $\mu$ and $\nu$ have densities in $L^p(\m)$, then so does $a_\eta$, and
    \begin{equation*}
        \|a_\eta\|_{L^p(\m)}\le2^{\kappa-1}e^{\omega/2}D\,\bigl(\|\mu\|_{L^p(\m)}+\|\nu\|_{L^p(\m)}\bigr).
    \end{equation*}
\end{enumerate}
In each case the unique solution of the Beckmann problem \cref{eq:BP} has the mass measure $a_\eta$, and hence the same regularity.
\end{theorem}

\begin{proof}
In each case $\mu\ll\m$ or $\nu\ll\m$. Hence the conclusions of \cref{thm:main} hold, by \cref{cor:MCP}. In particular $a_\eta$ is the same for all $\eta\in\G(\mu,\nu)$, and it is enough to prove \cref{dens1}, \cref{dens2} and \cref{dens3} for one of them. By \cref{thm:secondary} the problem \cref{eq:secondary} has a unique solution $\gamma$, and by \cref{sec:curves} there is $\eta\in\G(\mu,\nu)$ with $(e_0,e_1)_\#\eta=\gamma$. We fix this $\eta$ and set $\mu_t:=(e_t)_\#\eta$ for $t\in[0,1]$. The map $(\sigma,t)\mapsto\sigma(t)$ is continuous on $\Geo(X)\times[0,1]$, and $d(\sigma(0),\sigma(1))\le D$ for $\eta$-a.e.\ $\sigma$, because $\gamma$ is concentrated on $\spt\mu\times\spt\nu$. By \cref{eq:aeta} and Fubini's theorem, for every bounded Borel function $\varphi\ge0$
\begin{equation}\label{eq:amut}
    \int\varphi\,da_\eta=\int_0^1\int\varphi(\sigma(t))\,d(\sigma(0),\sigma(1))\,d\eta(\sigma)\,dt\le D\int_0^1\int\varphi\,d\mu_t\,dt.
\end{equation}
By monotone convergence the inequality between the first and the last term holds for every Borel function $\varphi\ge0$.

\emph{Step 1: the case $\mu\ll\m$.} Let $u$, $E$, $T$ and $T_t$ be as in \cref{lem:contraction}. Since $\gamma=(\mathrm{id}\times T)_\#\mu$ and $\mu(E)=1$, for $\eta$-a.e.\ $\sigma$ we have $\sigma(0)\in E$ and $\sigma(1)=T(\sigma(0))$. Then $\sigma(0)\notin A_+$ and $\sigma(0)\to\sigma(1)$, so that $\sigma(t)=T_t(\sigma(0))$ for every $t\in[0,1]$ by \cref{lem:rays}\cref{ray2}. Since $(e_0)_\#\eta=\mu$, it follows that $\mu_t=(T_t)_\#\mu$, that is, $\mu_t$ is the measure in \cref{lem:contraction}. If $\m(B)=0$, then $\mu_t(B)=0$ for every $t\in[0,1)$, and \cref{eq:amut} with $\varphi=1_B$ gives $a_\eta(B)=0$. Hence $a_\eta\ll\m$.

Assume moreover that $\mu$ has a density in $L^p(\m)$ and that $p<\frac N{N-1}$, that is, $\kappa<1$, and let $p'$ be the conjugate exponent. In \cref{eq:mutLp} we have $C_t^{1-1/p}=(1-t)^{-\kappa}e^{t\omega}$. Therefore, by \cref{eq:amut} and by H\"older's inequality for every fixed $t$, for every Borel function $\psi\ge0$
\begin{align*}
    \int\psi\,da_\eta\le D\int_0^1\int\psi\,d\mu_t\,dt
    &\le D\,\|\mu\|_{L^p(\m)}\|\psi\|_{L^{p'}(\m)}\int_0^1(1-t)^{-\kappa}e^{t\omega}\,dt\\
    &\le\frac{e^{\omega}D}{1-\kappa}\,\|\mu\|_{L^p(\m)}\|\psi\|_{L^{p'}(\m)}.
\end{align*}
Since $a_\eta\ll\m$ and $\m$ is $\sigma$-finite, the estimate in \cref{dens2} follows by duality.

\emph{Step 2: the case $\nu\ll\m$.} Let $u$ be a Kantorovich potential, and let $\hat\eta$ be the image of $\eta$ under $\sigma\mapsto\sigma(1-\cdot)$. As in the proof of \cref{thm:main}, $-u$ is a Kantorovich potential for the pair $(\nu,\mu)$, $\hat\eta\in\G(\nu,\mu)$ and $a_{\hat\eta}=a_\eta$. Moreover $(e_t)_\#\hat\eta=\mu_{1-t}$, and $(e_0,e_1)_\#\hat\eta$ is the image of $\gamma$ under the map $(x,y)\mapsto(y,x)$; hence it is the solution of the secondary problem for $(\nu,\mu)$, as in Step 4 of the proof of \cref{thm:secondary}. The numbers $D$ and $\Lambda$ are the same for the two pairs. Therefore we can apply Step 1 to the pair $(\nu,\mu)$, to the potential $-u$ and to $\hat\eta$, and we obtain \cref{dens1} and \cref{dens2} also in this case. If $\nu$ has a density in $L^p(\m)$ with $1\le p\le\infty$, then \cref{eq:mutLp} for the pair $(\nu,\mu)$, at the time $1-t$, gives
\begin{equation*}
    \|\mu_t\|_{L^p(\m)}\le t^{-\kappa}e^{(1-t)\omega}\,\|\nu\|_{L^p(\m)}\qquad\text{for every }t\in(0,1].
\end{equation*}

\emph{Step 3: both densities in $L^p(\m)$.} In this case \cref{eq:mutLp} and the last estimate hold for the same measures $\mu_t$. We use the first one for $t\le\frac12$ and the second one for $t>\frac12$. Since
\begin{equation*}
    \int_{1/2}^1t^{-\kappa}e^{(1-t)\omega}\,dt=\int_0^{1/2}(1-t)^{-\kappa}e^{t\omega}\,dt\le\tfrac12\,2^{\kappa}e^{\omega/2},
\end{equation*}
by \cref{eq:amut} and H\"older's inequality we obtain, for every Borel function $\psi\ge0$,
\begin{equation*}
    \int\psi\,da_\eta\le2^{\kappa-1}e^{\omega/2}D\,\bigl(\|\mu\|_{L^p(\m)}+\|\nu\|_{L^p(\m)}\bigr)\|\psi\|_{L^{p'}(\m)},
\end{equation*}
where $p'$ is the conjugate exponent. Since $a_\eta\ll\m$ by \cref{dens1}, \cref{dens3} follows by duality. The last statement of the theorem is \cref{thm:main}\cref{it:unique}.
\end{proof}

In $\R^n$ with $n\ge2$, that is, for $K=0$ and $N=n$, the absolute continuity of the transport density and its summability under assumptions on one or on both measures are proved in \cite[Theorems 1, 2 and 5]{Santambrogio2009}, and the proof of \cref{thm:density} follows the interpolation argument used there. Earlier results in $\R^n$ are in \cite[Section 4]{DePascalePratelli2002}: see Theorem 4.11 there for the absolute continuity, if one of the measures is absolutely continuous, Proposition 4.17 for the boundedness of the density, if both measures have bounded densities, and Theorems 4.13 and 4.18 for the summability, with smaller ranges of exponents. For two measures with densities in $L^p$ the summability with the same exponent is \cite[Theorem A]{DePascalePratelli2004}, where the cases $p=1$ and $p=\infty$ are attributed to \cite{DePascalePratelli2002}, and the case $2\le p<\infty$ to \cite{DePascaleEvansPratelli2004}. For a conformal Riemannian cost in $\R^n$, on compact geodesically convex domains and for two measures with densities in $L^p$, see \cite[Proposition 3.2]{Dweik2025}. In $\Hn$, for the density associated with one suitable optimal plan, see \cite[Theorem 3.3 and Proposition 3.5]{CircelliCitti2026} and, for the corresponding vector measure, \cite[Theorem 4.3]{CircelliClop2025}. For every optimal plan in $\Hn$, the estimate in \cref{thm:density}\cref{dens3} with $K=0$ and $N=2n+3$ is also stated, with the same constant, in the manuscript \cite[Theorem 1.4]{CircelliHn} by the author of the present paper; for \cref{dens1} and \cref{dens2} see Remark 7.4 there.

On complete connected non-branching sub-Riemannian manifolds, endowed with a smooth positive measure, which satisfy $\MCP(0,N)$, and in particular in $\Hn$, the statements \cref{dens1}, \cref{dens2} and \cref{dens3} of \cref{thm:density}, for absolutely continuous $\mu$ and for every optimal plan, are in the recent preprint \cite[Theorems 6.4 and 6.7, Corollary 6.10]{BerryU1}. For $K<0$ and for essentially non-branching spaces see Remark 6.9 there, with the restrictions recalled after \cref{lem:contraction}. In non-branching spaces with the measure contraction property the absolute continuity in \cref{thm:density}\cref{dens1}, for $\mu\ll\m$ and integer $N$, is essentially contained in \cite[Propositions 7.4 and 7.5, Corollary 7.6, Theorem 9.5 and Lemma 9.7]{BianchiniCavalletti2013}, where the transport density is not named.

The threshold in \cref{thm:density}\cref{dens2} cannot be improved in the class of the spaces which satisfy \cref{eq:assMCP} with a given integer $N\ge2$, because it is sharp in $\R^N$, see \cite[Example 4.15]{DePascalePratelli2002} and \cite[Remark 9]{Santambrogio2009}. In that example $\mu$ is the restriction of the Lebesgue measure to an annulus and $\nu$ is a Dirac mass at its centre. The same happens on a ball: let $\mu$ be the normalised Lebesgue measure on the unit ball $B$ and let $\nu=\delta_0$. The only transport plan is $\mu\otimes\delta_0$, and it moves the mass along the radii. In polar coordinates, for every bounded Borel function $\varphi$,
\begin{align*}
    \int\varphi\,da_\eta&=\frac1{\Leb^N(B)}\int_{\partial B}\int_0^1r^{N-1}\int_0^r\varphi(se)\,ds\,dr\,d\mathcal H^{N-1}(e)\\
    &=\frac1{\Leb^N(B)}\int_{\partial B}\int_0^1\varphi(se)\,\frac{1-s^N}N\,ds\,d\mathcal H^{N-1}(e),
\end{align*}
so that the transport density at $z\in B$ is
\begin{equation*}
    \frac{1}{N\Leb^N(B)}\,(1-|z|^N)\,|z|^{1-N}.
\end{equation*}
Near the origin its power $p$ is integrable if and only if $p<\frac N{N-1}$, although the density of $\mu$ is bounded.

\subsection{\texorpdfstring{The costs $d+\eps d^2$}{The costs d + eps d2}}

For $\eps>0$ let $\gamma_\eps$ be a minimiser of $\int(d+\eps d^2)\,d\gamma$ among all $\gamma\in\Pi(\mu,\nu)$. It exists, because $\Pi(\mu,\nu)$ is compact for the weak convergence and this functional is continuous on it. We do not need its uniqueness: the next statement holds for every choice of $\gamma_\eps$. In $\R^n$, for $\mu$ absolutely continuous, for the distances induced by a class of regular and uniformly convex norms, and for a class of perturbations of the cost which contains this one, the corresponding optimal maps converge in measure by \cite[Theorem 7.1(ii)]{AmbrosioPratelli2003}. By \cite[Proposition 7.1]{AmbrosioPratelli2003} the limit points of the corresponding plans minimise, among the optimal plans for the distance, the integral of the right derivative of the perturbed cost at $\eps=0$, which is $d^2$ for the cost $d+\eps d^2$. In $\Hn$, for $\mu$ absolutely continuous, the weak convergence of $\gamma_\eps$ to the unique solution of \cref{eq:secondary}, that is, the case $\mu\ll\m$ of \cref{prop:stability}, and the convergence in $\mu$-measure of the corresponding optimal maps are also stated in the manuscript \cite[Lemma 7.1 and Corollary 7.5]{CircelliHn} by the author of the present paper. For approximating problems with the cost $d+\eps d^2$ in which the second marginal is not fixed, and its distance from $\nu$ and the number of its atoms are penalised, see \cite[Lemma 3]{Santambrogio2009} in $\R^n$ and \cite[Lemma 5.2]{DePascaleRigot2011} in $\Hn$.

\begin{proposition}\label{prop:stability}
Assume \cref{eq:assMCP} and let $\mu\ll\m$ or $\nu\ll\m$. Then $\gamma_\eps$ converges weakly, as $\eps\to0$, to the unique solution of \cref{eq:secondary}.
\end{proposition}

\begin{proof}
The argument is an elementary version of the one in the proof of \cite[Proposition 7.1]{AmbrosioPratelli2003}, which is written there in terms of $\Gamma$-convergence. All the plans in $\Pi(\mu,\nu)$ are concentrated on the compact set $\spt\mu\times\spt\nu$, on which $d$ is continuous and bounded. Hence $\Pi(\mu,\nu)$ is compact for the weak convergence, and $\int d\,d\gamma$ and $\int d^2\,d\gamma$ depend continuously on $\gamma\in\Pi(\mu,\nu)$. Let $\eps_k>0$ with $\eps_k\to0$. Up to a subsequence, $\gamma_{\eps_k}$ converges weakly to some $\gamma_0\in\Pi(\mu,\nu)$. Let $\gamma\in\Pi_2(\mu,\nu)$. Since $\int d\,d\gamma=W_1$, the minimality of $\gamma_\eps$ gives, for every $\eps>0$,
\begin{equation*}
    \int d\,d\gamma_\eps+\eps\int d^2\,d\gamma_\eps\le W_1+\eps\int d^2\,d\gamma.
\end{equation*}
Letting $\eps=\eps_k\to0$ we get $\int d\,d\gamma_0\le W_1$, so that $\gamma_0\in\Pi_1(\mu,\nu)$. Moreover $\int d\,d\gamma_\eps\ge W_1$, because $\gamma_\eps\in\Pi(\mu,\nu)$. Hence, dividing by $\eps$, $\int d^2\,d\gamma_\eps\le\int d^2\,d\gamma$ for every $\eps>0$, and in the limit $\int d^2\,d\gamma_0\le\int d^2\,d\gamma$. Since $\gamma_0\in\Pi_1(\mu,\nu)$ and $\gamma$ is a solution of \cref{eq:secondary}, also $\gamma_0\in\Pi_2(\mu,\nu)$, which has exactly one element by \cref{thm:secondary}. Thus every sequence $\eps_k\to0$ has a subsequence along which $\gamma_{\eps_k}$ converges weakly to this element, and therefore the whole family converges as $\eps\to0$.
\end{proof}

\section{Horizontal measures in the Heisenberg group}\label{sec:Hn}

In this section $X=\Hn$, with the notation of \cref{sec:hypHn}. The Beckmann problem in $\Hn$ was introduced in \cite{CircelliClop2025} by means of horizontal measures, and not of currents. A \emph{horizontal measure} is a finite $\R^{2n}$-valued measure $w=(w_1,\dots,w_{2n})$ on $\Hn$, which we identify with $\sum_jw_jX_j$. We denote by $|w|_H$ its total variation with respect to the Euclidean norm of $\R^{2n}$, and by $\|w\|_H:=|w|_H(\Hn)$ its mass. If $w$ has compact support, the condition $\diver_Hw=\mu-\nu$ means
\begin{equation}\label{eq:divH}
    \sum_{j=1}^{2n}\int X_j\varphi\,dw_j=\int\varphi\,d(\nu-\mu)\qquad\text{for all }\varphi\in C^\infty(\Hn).
\end{equation}
Since all the supports are compact, it is equivalent to require this for all $\varphi\in C_c^\infty(\Hn)$. The problem is
\begin{equation}\label{eq:BPH}
    \min\bigl\{\|w\|_H: w\text{ is a horizontal measure with compact support},\ \diver_Hw=\mu-\nu\bigr\}.
\end{equation}
By \cite[Theorem 4.4]{CircelliClop2025} the minimum is attained and it is equal to $W_1$.

Let $\eta\in\G(\mu,\nu)$ and $1\le j\le2n$. The coordinate function $x_j$ is $1$-Lipschitz with respect to $d$, because $|\dot\sigma_j|\le|\dot\sigma|_H$ along every horizontal curve $\sigma$. Hence $T_\eta(\cdot,x_j)$ is defined; it can be evaluated at every $f\in C_c^\infty(\R^{2n+1})$, which is bounded and is Lipschitz with respect to $d$, because the functions $X_if$, $1\le i\le2n$, are bounded. The geodesics of $(\Hn,d)$ are horizontal curves of class $C^1$, see \cite[Theorem 3.2]{DePascaleRigot2011}, so that $\dot\sigma_j(s)$ is a Borel function of $(\sigma,s)\in\Geo(\Hn)\times[0,1]$, and by \cref{eq:Teta} $T_\eta(\cdot,x_j)$ is represented by the finite signed measure
\begin{equation*}
    w^\eta_j(B):=\int\int_0^11_B(\sigma(s))\,\dot\sigma_j(s)\,ds\,d\eta(\sigma),\qquad B\subset\Hn\text{ Borel}.
\end{equation*}
The horizontal measure $w^\eta:=(w^\eta_1,\dots,w^\eta_{2n})$ is a solution of \cref{eq:BPH}. To see this, we first note that $|\dot\sigma(s)|_H=d(\sigma(0),\sigma(1))$ for every geodesic $\sigma$ and every $s$. Indeed, for any two points of $\Hn$ the Euclidean distance of their projections on $\R^{2n}$ is at most their distance $d$, because $|\dot\zeta|_H=|(\dot\zeta_1,\dots,\dot\zeta_{2n})|$ along every horizontal curve $\zeta$. Hence $|\dot\sigma(s)|_H\le d(\sigma(0),\sigma(1))$ for every $s$. The integral of the left-hand side is $\ell_H(\sigma)\ge d(\sigma(0),\sigma(1))$, and the two sides are equal because the left-hand side is continuous in $s$. The geodesics which join $\spt\mu$ to $\spt\nu$ are contained in a closed ball, which is compact, so that $w^\eta$ has compact support. If $\varphi\in C^\infty(\Hn)$, then $(\varphi\circ\sigma)'=\sum_j\dot\sigma_j\,X_j\varphi(\sigma)$ along these curves, and an integration in $s$ and with respect to $\eta$ gives \cref{eq:divH}. Finally $|w^\eta|_H\le a_\eta$, by \cref{eq:aeta} and by the value of $|\dot\sigma|_H$, and hence $\|w^\eta\|_H\le a_\eta(\Hn)=W_1$, see \cref{prop:value}. Since the minimum is $W_1$, equality holds, and $|w^\eta|_H=a_\eta$.

\begin{theorem}\label{thm:Hn}
Let $\mu,\nu$ be probability measures on $\Hn$ with compact support, and assume that \cref{eq:H} holds for at least one Kantorovich potential. Then the problem \cref{eq:BPH} has a unique solution $w$. Its components are given by
\begin{equation}\label{eq:wj}
    \int f\,dw_j=T_\eta(f,x_j),\qquad f\in C_c^\infty(\R^{2n+1}),\quad j=1,\dots,2n,
\end{equation}
where $\eta$ is any element of $\G(\mu,\nu)$. In particular the solution is unique if $\mu$ or $\nu$ does not charge the Lipschitz graphs of $\R^{2n+1}$.
\end{theorem}

In \cite{CircelliClop2025} a solution of \cref{eq:BPH} is constructed from every optimal plan and a measurable selection of geodesics; for this problem, the form of an arbitrary solution and the uniqueness are not considered there. The recent preprint \cite{BerryU10} concerns the same problem on complete connected sub-Riemannian manifolds, for horizontal vector measures which are finite on compact sets, where the divergence is tested with functions in $C_c^\infty$. By Theorem A there the solutions are exactly the measures associated with the geodesic plans whose coupling is optimal, that is, for $\Hn$ and in our notation, the measures $w^\eta$ with $\eta\in\G(\mu,\nu)$. They have compact support, so that the problem in this wider class of competitors has the same solutions as \cref{eq:BPH}. In $\Hn$, Theorem A of \cite{BerryU10} and \cref{thm:main}\cref{it:indep} give another proof of \cref{thm:Hn}. By Corollary B of \cite{BerryU10}, if $\mu$ is absolutely continuous, the solution is unique under hypotheses which in $\Hn$ are satisfied for every $\nu$; the proof uses the independence of the vector measure from the optimal plan, which is part of \cite[Theorem 4.1]{BerryU1}. Since $\mu$ and $\nu$ can be exchanged, this contains the last statement of \cref{thm:Hn} when $\mu\ll\Leb^{2n+1}$ or $\nu\ll\Leb^{2n+1}$. In this case the uniqueness is also stated in the manuscript \cite[Theorem 1.3]{CircelliHn} by the author of the present paper. In \cref{thm:Hn} both measures may be singular.

The proof does not use a comparison between metric currents and horizontal measures, for which we refer to \cite[Theorem 1.1]{FranchiPansu2025} and \cite[Theorem 1.6]{Williams2012}; in the first one the masses are compared up to a multiplicative constant. We regard a horizontal measure as a vector measure in $\R^{2n+1}$ and use the following decomposition, which goes back to Smirnov \cite{Smirnov1993}. Let $\Omega\subset\R^m$ be a closed ball which contains the supports of $\mu$ and $\nu$, and let $\hat w$ be a finite $\R^m$-valued measure on $\Omega$ with $\diver\hat w=\mu-\nu$, that is, $\int\nabla\varphi\cdot d\hat w=\int\varphi\,d(\nu-\mu)$ for all $\varphi\in C^1(\Omega)$. Then by \cite[Theorem 4.10]{Santambrogio2015}, see also \cite[Proposition 1.3]{Santambrogio2014}, there is a probability measure $Q$ on the space of the absolutely continuous curves in $\Omega$, with the uniform distance, such that $(e_0)_\#Q=\mu$, $(e_1)_\#Q=\nu$, $\int\int_0^1|\dot\sigma(t)|\,dt\,dQ(\sigma)<\infty$ and
\begin{equation}\label{eq:smirnov}
    |\hat w_Q|=i_Q\le|\hat w|,\qquad\|\hat w-\hat w_Q\|+\|\hat w_Q\|=\|\hat w\|,
\end{equation}
where $|\cdot|$ and $\|\cdot\|$ are the total variation and the mass with respect to the Euclidean norm, and
\begin{equation*}
    \int\psi\,di_Q:=\int\int_0^1\psi(\sigma(t))\,|\dot\sigma(t)|\,dt\,dQ(\sigma),\qquad\int\Psi\cdot d\hat w_Q:=\int\int_0^1\Psi(\sigma(t))\cdot\dot\sigma(t)\,dt\,dQ(\sigma)
\end{equation*}
for $\psi$ and $\Psi$ continuous on $\Omega$ with values in $\R$ and $\R^m$. Here the curves are extended by constants outside $[0,1]$, and $\dot\sigma(t)$ is the limit of the difference quotients of $\sigma$ at $t$ with rational increments, where it exists, and $0$ elsewhere. Since these quotients are continuous functions of $(\sigma,t)$, $\dot\sigma(t)$ is a Borel function of $(\sigma,t)$; for every $\sigma$ it is the derivative at a.e.\ $t$. The two formulas extend to bounded Borel functions, because $i_Q$ and $\hat w_Q$ are the images of the finite measures $|\dot\sigma(t)|\,dt\,dQ(\sigma)$ and $\dot\sigma(t)\,dt\,dQ(\sigma)$ under the continuous map $(\sigma,t)\mapsto\sigma(t)$.

For the horizontal measures whose horizontal divergence is a finite signed measure, a decomposition into horizontal curves, without information on the end-points, is in \cite[Theorem 5.5]{HuangKlingenberg2026} (preprint). If the support is compact, a decomposition into a divergence-free part and a superposition of horizontal curves, whose initial and final points are distributed as the positive and the negative part of the divergence, is in the recent preprint \cite[Lemma 3.2]{BerryU10}. Steps 1--3 of the proof below are similar to the arguments used there for this lemma and for Theorem A(2).

\begin{proof}[Proof of \cref{thm:Hn}]
The form of the solutions is obtained with the scheme of the proof of \cite[Theorem 4.13]{Santambrogio2015}; the uniqueness then follows from \cref{thm:main}\cref{it:indep}. Here the mass is computed with respect to $|\cdot|_H$, while \cref{eq:smirnov} concerns the Euclidean norm; Steps 1--3 deal with this difference.

Let $w$ be a solution of \cref{eq:BPH}, which exists by \cite[Theorem 4.4]{CircelliClop2025}, so that $\|w\|_H=W_1$. Let $m=2n+1$, let $\Omega$ be a closed Euclidean ball whose interior contains the supports of $w$, $\mu$ and $\nu$, and let $\hat w$ be the $\R^m$-valued measure which represents $\sum_jw_jX_j$ in coordinates. By \cref{eq:Xj} its first $2n$ components are $w_1,\dots,w_{2n}$, and the last one is $\frac12\sum_{j=1}^n(x_jw_{n+j}-x_{n+j}w_j)$. In particular $\hat w$ is finite, because the coordinates are bounded on $\Omega$, and $\int\nabla\varphi\cdot d\hat w=\sum_j\int X_j\varphi\,dw_j$ for $\varphi\in C^1(\Omega)$. By \cref{eq:divH}, after multiplying $\varphi$ by a cut-off function which is equal to $1$ near the supports and approximating the product with smooth functions, uniformly together with the first derivatives, $\diver\hat w=\mu-\nu$. Let $Q$ be the measure in \cref{eq:smirnov}.

Since $w_1,\dots,w_{2n}$ are components of $\hat w$, there are bounded Borel functions $\xi_j$ such that $w_j=\xi_j|\hat w|$ for $j=1,\dots,2n$, and hence $\hat w=\xi|\hat w|$, where $\xi:=\sum_j\xi_jX_j$. Thus $\xi$ is a Borel vector field, $\xi(x)\in H_x\Hn$ for every $x$, and $|\xi|=1$ $|\hat w|$-a.e.; setting $\xi:=0$ on a $|\hat w|$-negligible Borel set, we may assume that $|\xi|\le1$ everywhere. Since the fields $X_j$ are orthonormal for $|\cdot|_H$,
\begin{equation}\label{eq:massH}
    |w|_H=|\xi|_H\,|\hat w|.
\end{equation}

\emph{Step 1: $\hat w_Q=g\hat w$ with $0\le g\le1$.} By \cref{eq:smirnov} there are Borel functions $g$, with $0\le g\le1$, and $\zeta$, with $|\zeta|=1$, such that $\hat w_Q=g\zeta|\hat w|$ and $i_Q=g|\hat w|$. The second relation in \cref{eq:smirnov} reads $\int(|\xi-g\zeta|+g-1)\,d|\hat w|=0$, and the integrand is non-negative $|\hat w|$-a.e., because $|\xi|=1$. Hence $|\xi|=|\xi-g\zeta|+|g\zeta|$ $|\hat w|$-a.e. By the strict convexity of the Euclidean norm, at $|\hat w|$-a.e.\ point where $g>0$ the vector $\xi$ is a positive multiple of $\zeta$, and therefore $\zeta=\xi$. Where $g=0$ both $g\zeta$ and $g\xi$ vanish.

\emph{Step 2: the curves are horizontal.} By Step 1
\begin{equation*}
    \int\int_0^1\xi(\sigma(t))\cdot\dot\sigma(t)\,dt\,dQ(\sigma)=\int\xi\cdot d\hat w_Q=\int g|\xi|^2\,d|\hat w|=i_Q(\Omega)=\int\int_0^1|\dot\sigma(t)|\,dt\,dQ(\sigma).
\end{equation*}
Since $|\xi|\le1$ everywhere and these integrals are finite, for $Q$-a.e.\ $\sigma$ we have $\xi(\sigma(t))\cdot\dot\sigma(t)=|\dot\sigma(t)|$ for a.e.\ $t$, that is,
\begin{equation}\label{eq:tangent}
    \dot\sigma(t)=|\dot\sigma(t)|\,\xi(\sigma(t))\qquad\text{for a.e. }t\in[0,1].
\end{equation}
Therefore $Q$-a.e.\ curve is horizontal, and $|\dot\sigma(t)|_H=|\dot\sigma(t)|\,|\xi(\sigma(t))|_H$ for a.e.\ $t$. Since $|\cdot|_H\le|\cdot|$ on the horizontal fibres, $|\dot\sigma|_H$ is integrable, and
\begin{equation*}
    d(\sigma(t),\sigma(t'))\le\int_t^{t'}|\dot\sigma(\tau)|_H\,d\tau\qquad\text{for }0\le t\le t'\le1.
\end{equation*}
Hence $\sigma$ is absolutely continuous also with respect to $d$.

\emph{Step 3: the sub-Riemannian lengths.} By \cref{eq:tangent}, Step 1 and \cref{eq:massH},
\begin{equation*}
    \int\ell_H(\sigma)\,dQ(\sigma)=\int|\xi|_H\,di_Q=\int g\,|\xi|_H\,d|\hat w|\le\int|\xi|_H\,d|\hat w|=\|w\|_H=W_1.
\end{equation*}
On the other hand $\ell_H(\sigma)\ge d(\sigma(0),\sigma(1))$ for $Q$-a.e.\ $\sigma$, and $(e_0,e_1)_\#Q\in\Pi(\mu,\nu)$, so that $\int\ell_H\,dQ\ge W_1$. Hence all the inequalities are equalities. In particular $(1-g)|\xi|_H=0$ $|\hat w|$-a.e. Since $|\xi|=1$ $|\hat w|$-a.e.\ and $|\cdot|_H$ is a norm on the horizontal fibres, $g=1$ $|\hat w|$-a.e., that is, $\hat w=\hat w_Q$. Moreover $(e_0,e_1)_\#Q\in\Pi_1(\mu,\nu)$ and $\ell_H(\sigma)=d(\sigma(0),\sigma(1))$ for $Q$-a.e.\ $\sigma$.

\emph{Step 4: conclusion.} Let $\ell(\sigma)$ be the length of $\sigma$ in the metric space $(\Hn,d)$. By the last inequality of Step 2, $d(\sigma(0),\sigma(1))\le\ell(\sigma)\le\ell_H(\sigma)$ for $Q$-a.e.\ $\sigma$. Since $d$ induces the Euclidean topology, for curves in the compact set $\Omega$ the uniform convergence is the same for the two distances, and we may regard $Q$ as a measure on $C([0,1];\Hn)$. By Step 3 it is concentrated on the closed set $G$ of \cref{lem:R}, and $\eta:=R_\#Q\in\G(\mu,\nu)$, because $R$ is continuous on $G$ and does not change the end-points.

Let $f\in C_c^\infty(\R^{2n+1})$, which is bounded and is Lipschitz with respect to $d$ because the functions $X_if$, $1\le i\le2n$, are bounded, and let $1\le j\le2n$. We claim that for $Q$-a.e.\ $\sigma$, with $\theta:=R(\sigma)$,
\begin{equation*}
    \int_0^1f(\sigma(t))\,\dot\sigma_j(t)\,dt=\int_0^1f(\theta(\rho))\,(x_j\circ\theta)'(\rho)\,d\rho.
\end{equation*}
If $\ell_H(\sigma)=0$, then $\sigma=\theta$ is constant and both sides vanish. If $\ell_H(\sigma)>0$, then $\sigma=\theta\circ s$, where
\begin{equation*}
    s(t):=\frac{d(\sigma(0),\sigma(t))}{d(\sigma(0),\sigma(1))}=\frac1{\ell_H(\sigma)}\int_0^t|\dot\sigma(\tau)|_H\,d\tau
\end{equation*}
is absolutely continuous, non-decreasing and onto $[0,1]$. The second equality holds because the distances $d(\sigma(0),\sigma(t))$ and $d(\sigma(t),\sigma(1))$ are at most the integrals of $|\dot\sigma|_H$ over $[0,t]$ and $[t,1]$, whose sum is $\ell_H(\sigma)=d(\sigma(0),\sigma(1))$. Let $F(r):=\int_0^rf(\theta(\rho))\,(x_j\circ\theta)'(\rho)\,d\rho$. This function and $x_j\circ\theta$ are Lipschitz, so that $F\circ s$ and $\sigma_j=(x_j\circ\theta)\circ s$ are absolutely continuous. The Lipschitz constant of $x_j\circ\theta$ is at most $\ell_H(\sigma)$, and hence for all $r,r'\in[0,1]$
\begin{equation*}
    \bigl|F(r')-F(r)-f(\theta(r))\bigl(x_j(\theta(r'))-x_j(\theta(r))\bigr)\bigr|\le\ell_H(\sigma)\,|r'-r|\,\max|f\circ\theta-f(\theta(r))|,
\end{equation*}
where the maximum is taken over the interval between $r$ and $r'$. We apply this with $r=s(t)$ and $r'=s(t')$, divide by $t'-t$ and let $t'\to t$. Since $f\circ\theta$ is continuous, we obtain $(F\circ s)'(t)=f(\sigma(t))\,\dot\sigma_j(t)$ at every $t$ at which $s$ and $\sigma_j$ are differentiable, hence for a.e.\ $t$, and the claim follows by integration.

The $j$-th Euclidean component of $\hat w$ is $w_j$. By $\hat w=\hat w_Q$, the claim and $\eta=R_\#Q$,
\begin{equation*}
    \int f\,dw_j=\int\int_0^1f(\sigma(t))\,\dot\sigma_j(t)\,dt\,dQ(\sigma)=\int\int_0^1f(\theta(\rho))\,(x_j\circ\theta)'(\rho)\,d\rho\,d\eta(\theta)=T_\eta(f,x_j).
\end{equation*}
By \cref{thm:main}\cref{it:indep} the right-hand side is the same for all the elements of $\G(\mu,\nu)$, hence it does not depend on the solution $w$. Since the finite signed measures $w_j$ are determined by their values on $C_c^\infty(\R^{2n+1})$, this proves the uniqueness and \cref{eq:wj}. The last statement follows from \cref{cor:Hn}, since a Kantorovich potential exists by \cref{lem:potential}.
\end{proof}

As in \cref{ex:square}, without \cref{eq:H} the solution of \cref{eq:BPH} is in general not unique. In $\Hn$ this can happen even if there is only one optimal plan. Let $\mu=\delta_x$ and $\nu=\delta_y$ with $x\ne y$ and $x^{-1}\cdot y\in L$. By \cref{H1} there are infinitely many geodesics from $x$ to $y$. If $\sigma$ is one of them, then $\delta_\sigma\in\G(\mu,\nu)$, and $w^{\delta_\sigma}$ is a solution. The support of $|w^{\delta_\sigma}|_H=a_{\delta_\sigma}$ is $\sigma([0,1])$, and this set determines $\sigma$, because $\sigma(s)$ is its only point at distance $s\,d(x,y)$ from $x$. Hence different geodesics give different solutions, and by \cref{thm:Hn} the hypothesis \cref{eq:H} does not hold for any Kantorovich potential.

\paragraph*{Use of AI tools.}
The statements, the proofs and the text of this paper were developed and drafted with substantial use of Claude (Anthropic), under the direction of the author.

\bibliographystyle{plain}
\bibliography{references}

\end{document}